\documentclass[11pt,reqno]{amsart}

\usepackage[T1]{fontenc}
\usepackage{lmodern}
\usepackage{microtype}
\DeclareMicrotypeSet*[expansion]{prose}{encoding=T1,family={rm*,sf*}}
\usepackage{amsmath,amssymb}
\usepackage{mathrsfs}
\usepackage{enumitem}
\usepackage{needspace,etoolbox}
\usepackage{booktabs}
\usepackage{xcolor}
\usepackage{tikz}
\usetikzlibrary{arrows.meta}
\usepackage{placeins}
\usepackage{hyperref}

\hypersetup{
colorlinks=true,
linkcolor=blue!55!black,
citecolor=blue!55!black,
urlcolor=blue!55!black,
pdftitle={Continuous multisections of plane cubics},
pdfauthor={Liwen Shi},
pdfsubject={Continuous choices of points on smooth complex plane cubic curves},
pdfkeywords={plane cubic, multisection, configuration space, surface braid group, modular group, torsion point},
pdflang={en}
}

\numberwithin{equation}{section}
\setlist[itemize]{leftmargin=2em}
\setlist[enumerate]{leftmargin=2.4em}
\newtheoremstyle{break}
{\topsep}{\topsep}
{\itshape\setlength{\parindent}{0pt}}
{0pt}{\bfseries}{.}{\newline}{}
\theoremstyle{break}
\newtheorem{theorem}{Theorem}[section]
\newtheorem{proposition}[theorem]{Proposition}
\newtheorem{lemma}[theorem]{Lemma}
\newtheorem*{lemma*}{Lemma}
\newtheorem{corollary}[theorem]{Corollary}
\newtheorem{question}[theorem]{Question}

\BeforeBeginEnvironment{theorem}{\Needspace{4\baselineskip}}
\BeforeBeginEnvironment{proposition}{\Needspace{4\baselineskip}}
\BeforeBeginEnvironment{lemma}{\Needspace{4\baselineskip}}
\BeforeBeginEnvironment{lemma*}{\Needspace{4\baselineskip}}
\BeforeBeginEnvironment{corollary}{\Needspace{4\baselineskip}}
\BeforeBeginEnvironment{question}{\Needspace{4\baselineskip}}

\theoremstyle{definition}

\newtheorem{example}[theorem]{Example}
\newtheorem{remark}[theorem]{Remark}

\newcommand{\C}{\mathbb C}
\newcommand{\R}{\mathbb R}
\newcommand{\Z}{\mathbb Z}
\newcommand{\F}{\mathbb F}
\newcommand{\Pj}{\mathbf P}
\newcommand{\UConf}{\operatorname{UConf}}
\newcommand{\PConf}{\operatorname{PConf}}
\newcommand{\Sym}{\operatorname{Sym}}
\newcommand{\SLtwoZ}{\operatorname{SL}_2(\Z)}
\newcommand{\PGLthree}{\operatorname{PGL}_3(\C)}
\newcommand{\Aut}{\operatorname{Aut}}
\newcommand{\Fix}{\operatorname{Fix}}
\newcommand{\Emb}{\operatorname{Emb}}
\newcommand{\Mod}{\operatorname{Mod}}
\newcommand{\PMod}{\operatorname{PMod}}
\newcommand{\Stab}{\operatorname{Stab}}

\title{Continuous Multisections of Plane Cubics}
\author{Liwen Shi}
\date{}

\begin{document}

\begin{abstract}
The 9 flexes and 27 sextatic points give classical continuous choices of points on smooth plane cubics.
Farb asked which degrees admit such choices and whether every choice is homotopic to an algebro-geometric construction.
We give a complete answer to Farb's question.
\end{abstract}

\maketitle
\thispagestyle{empty}

\section{Introduction}\label{sec:introduction}

Classical algebraic geometry distinguishes 9 flexes and 27 sextatic points on every smooth complex plane cubic \cite{ArtebaniDolgachev,Cayley}.
These constructions give finite sets that vary continuously with the cubic.
They motivate the following topological question of Farb \cite[Question~3.1]{Farb2023}; see also \cite[Question~1.1]{BanerjeeChen}.

\begin{question}[Farb, plane cubic case]\label{ques:farb}
\leavevmode\vspace{-\baselineskip}
\begin{enumerate}[label=\textup{(\roman*)}]
\item For which positive integers $n$ can one continuously choose an unordered set of $n$ distinct points on every smooth cubic curve in $\C\Pj^2$?
\item For such $n$, is every continuous choice homotopic to the ones given by the known algebro-geometric constructions?
\end{enumerate}
\end{question}

This paper gives a complete answer to Question~\ref{ques:farb}.

Let

\[
\mathcal{X}=\Pj\!\left(\Sym^3((\C^3)^\vee)\right)\setminus\Delta
\]

\noindent be the parameter space of smooth plane cubics, where $\Delta$ is the discriminant hypersurface.
The universal plane cubic is the fiber bundle

\[
 \pi:\mathcal C\longrightarrow \mathcal{X},
 \qquad \pi^{-1}(F)=C_F=\{F=0\}\subset\Pj^2.
\]
Each $C_F$ is a genus-1 curve and becomes an elliptic curve after a flex $O$ is chosen as its origin.
A \emph{degree-$n$ multisection} is a continuous section of the bundle with fiber $\UConf_n(C_F)$, the space of $n$ distinct unordered points on $C_F$.
A homotopy of multisections keeps these points distinct at every time.

For each positive integer $m$, the classical torsion stratum is

\[
\Sigma_m(F)=\{x\in C_F:3(x-O)\text{ has exact order }m\},
\qquad
|\Sigma_m(F)|=9J_2(m)
\]

\noindent where $O$ is a chosen flex and $J_2(m)=m^2\prod_{p\mid m}(1-p^{-2})$ is the second Jordan totient function.
The stratum is independent of $O$, since two flexes differ by a 3-torsion point; its elements are the classical points of type $3m$ \cite{Gattazzo,BanerjeeChen}.
In particular, $\Sigma_1$ consists of the flexes and $\Sigma_2$ of the sextatic points.
A \emph{classical torsion multisection} is a disjoint union $\coprod_{m\in I}\Sigma_m$, where $I$ is a nonempty finite set of distinct positive integers.
These are all the algebraic multisections, by McMullen's argument recorded in \cite[Appendix]{BanerjeeChen}.

\subsection{The admissible degrees}
\label{sec:intro-degrees}

We say $n$ is an \emph{admissible degree} if a multisection of degree $n$ exists.
Classical torsion multisections have exactly the positive degrees $n=9d$ with $d\bmod12\in\{0,1,3,4,8,9,11\}$; see Lemma~\ref{lem:classical-torsion-degrees}.

Chen proved that every multisection degree is divisible by $9$ \cite{Chen2018}.
Banerjee and Chen excluded degree $18$ \cite[Theorem~1.6]{BanerjeeChen}.
Yao excluded all degrees congruent to $18$ modulo $36$ \cite[Theorem~1.4]{Yao}, leaving only $45$ and $63$ modulo $108$ open in Question~\ref{ques:farb}\textup{(i)}.

A multisection $\gamma$ is \emph{connected} if the cover $\{(F,x):x\in\gamma(F)\}\to\mathcal{X}$ formed by its chosen points is connected.
Yao proved that a connected multisection has degree $9$, $27$, or a multiple of $36$ \cite[Theorem~1.3]{Yao}.
The following theorem answers Question~\ref{ques:farb}\textup{(i)} and determines which of these degrees occur in the connected case.

\begin{theorem}[Admissible degrees]\label{thm:admissible-degrees}
Let $n$ be a positive integer.
\begin{enumerate}[label=\textup{(\roman*)}]
\item A degree-$n$ multisection exists if and only if $n=9d$ for an integer $d$ satisfying
\begin{equation}\label{eq:residues}
d\pmod{12}\in\{0,1,3,4,8,9,11\}
\end{equation}
Every such degree admits a classical torsion multisection.
\item A connected degree-$n$ multisection exists if and only if $n=9d$ with
\begin{equation*}
d\in\{1,3\}\cup\{d>0:d\equiv0\text{ or }8\pmod{12}\}
\end{equation*}
\end{enumerate}
\end{theorem}

Part~\textup{(i)} follows from Theorem~\ref{thm:orbit-congruences} and Lemma~\ref{lem:classical-torsion-degrees}.
Part~\textup{(ii)} is proved in Section~\ref{sec:connected-spectrum-proof}, following Proposition~\ref{prop:connected-cover-criterion}.

\subsection{Rigidity and flexibility}
\label{sec:intro-rigidity}

To study Question~\ref{ques:farb}\textup{(ii)}, we use the virtual sections of Banerjee and Chen \cite[Section~2]{BanerjeeChen}.

A \emph{degree-$n$ virtual section} is a triple $(\mathcal{Y},p,s)$, where $p:\mathcal{Y}\to \mathcal{X}$ is an $n$-sheeted cover and $s:\mathcal{Y}\to\mathcal C$ is continuous with $\pi\circ s=p$.
Two such triples $(\mathcal{Y},p,s)$ and $(\mathcal{Y}',p',s')$ are homotopic if there is a cover isomorphism $f:\mathcal{Y}\to \mathcal{Y}'$ for which $s$ and $s'\circ f$ are homotopic through maps over $\mathcal{X}$.
A virtual section is \emph{fiberwise injective} if $s$ takes distinct values on each fiber of $p$.

Every multisection $\gamma$ determines a fiberwise injective virtual section $(\mathcal{X}_\gamma,p,s)$ given by

\[
\mathcal{X}_\gamma=\{(F,x):x\in\gamma(F)\},
\qquad
p(F,x)=F,
\qquad
s(F,x)=x
\]

Conversely, if $s$ is fiberwise injective, then $F\mapsto s(p^{-1}(F))$ is a multisection.
A homotopy of multisections induces a homotopy of virtual sections.
Forgetting $s$ leaves the isomorphism class of the cover $p$, which we call the \emph{cover type}.
Thus we have two forgetful maps
\begin{equation}\label{eq:intro-forgetful-maps}
\left\{\begin{gathered}
\text{degree-$n$}\\
\text{multisections}\\
\text{up to homotopy}
\end{gathered}\right\}
\longrightarrow
\left\{\begin{gathered}
\text{degree-$n$}\\
\text{virtual sections}\\
\text{up to homotopy}
\end{gathered}\right\}
\longrightarrow
\left\{\begin{gathered}
\text{$n$-sheeted covers}\\
\text{of $\mathcal{X}$}\\
\text{up to isomorphism}
\end{gathered}\right\}
\end{equation}
For infinitely many degrees, Banerjee and Chen answered Question~\ref{ques:farb}\textup{(ii)} negatively by constructing multisections whose cover types differ from those of all classical torsion multisections \cite[Section~7]{BanerjeeChen}.

In degree $9$, Banerjee and Chen proved that every multisection induces a virtual section homotopic to that of the flexes \cite[Proposition~5.2]{BanerjeeChen}.
Yao proved the analogous result in degree $27$ for the sextatic points \cite[Theorem~1.2]{Yao}.
As Yao explains after Definition~2.1 in \cite{Yao}, points on distinct sheets may coincide during a homotopy of virtual sections.
In each of these two degrees, the first map in \eqref{eq:intro-forgetful-maps} therefore has a one-point image.
Uniqueness up to multisection homotopy also requires injectivity.

In the proof of their degree-$9$ rigidity theorem, Banerjee and Chen invoke a general assertion of injectivity \cite[Theorem~1.4 and Proposition~2.7]{BanerjeeChen}.
Their transversality argument does not rule out collisions, since the collision diagonals have real codimension $2$ (Remark~\ref{rem:virtual-homotopy-transversality}).
Example~\ref{ex:circle-collision} illustrates the failure of injectivity for a trivial torus bundle.
For the universal plane cubic, the following theorems determine when injectivity holds and answer Question~\ref{ques:farb}\textup{(ii)}.

\begin{theorem}[Low-degree rigidity]\label{thm:rigidity-intro}
In each of degrees $9$, $27$, and $36$, there is exactly one multisection homotopy class, represented respectively by the flexes, the sextatic points, and their disjoint union.
These are precisely the admissible degrees in which every multisection is homotopic to a classical torsion multisection.
\end{theorem}

Theorem~\ref{thm:low-rigidity} proves uniqueness in these three degrees.
The remaining cases follow from the next theorem.

We say a virtual-section class or a cover type is \emph{realizable} if it comes from a multisection.

\begin{theorem}[High-degree flexibility]\label{thm:uniform-flexibility}
For every admissible $n>36$, both forgetful maps in \eqref{eq:intro-forgetful-maps} are infinite-to-one on the realizable sets: any realizable cover type comes from infinitely many realizable virtual-section classes, and any realizable virtual-section class comes from infinitely many multisection classes.
Moreover, every virtual-section class on a connected realizable cover type of degree $n>36$ is realizable.
\end{theorem}

We prove Theorem~\ref{thm:uniform-flexibility} in Section~\ref{sec:uniform-flexibility-proof}.
Theorems~\ref{thm:integral-lifting}, \ref{thm:local-to-global}, and~\ref{thm:component-factorization} describe the images and fibers of the two forgetful maps.

\subsection{Counting cover types}
\label{sec:intro-counting}

After answering Question~\ref{ques:farb}, it is natural to ask more quantitative questions about multisections in a given degree.
Although a fixed cover can support infinitely many multisection classes by Theorem~\ref{thm:uniform-flexibility}, only finitely many realizable cover types occur in each degree, so we count realizable cover types here instead.

\begin{theorem}[Cover counts and growth]\label{thm:enumeration-intro}
For $d\geq1$, let $M_d$ denote the number of connected realizable cover types of degree $9d$, and let $N_d$ denote the number of all realizable cover types of degree $9d$.
Set $M_0=N_0=1$ by convention.
The nonzero connected counts for $1\leq d\leq32$ are
\begin{equation*}
\begin{array}{c|rrrrrrr}
d&1&3&8&12&20&24&32\\\hline
M_d&1&1&12&23&540&1858&119\,556
\end{array}
\end{equation*}
The nonzero total counts in the same range are
\begin{equation*}
\begin{aligned}
N_1=N_3=N_4&=1,& N_8=N_9=N_{11}&=12\\
N_{12}&=35,& N_{13}=N_{15}=N_{16}&=23\\
N_{20}=N_{21}=N_{23}&=816,& N_{24}&=2950\\
N_{25}=N_{27}=N_{28}&=2134,& N_{32}&=157\,584
\end{aligned}
\end{equation*}
All unlisted $M_d$ and $N_d$ in this range are zero.
As $d\to\infty$ through either progression $d\equiv0,8\pmod{12}$,
\begin{equation}\label{eq:intro-cover-growth}
\log M_d=\frac d{12}\bigl(\log(9d)-1\bigr)+O(\log d)
\end{equation}
The proportion of realizable cover types admitting a classical torsion representative tends to zero along all admissible degree progressions.
\end{theorem}

The initial values are computed in Examples~\ref{ex:ordinary-counts} ,~\ref{ex:exceptional-counts} and Corollary~\ref{cor:unweighted-component-product}.
The asymptotic assertions are Theorem~\ref{thm:factorial-growth} and Corollary~\ref{cor:classical-sparse}.

\subsection{Proof outline}
\label{sec:intro-roadmap}

We work on a cover $\widetilde{\mathcal{X}}$ of $\mathcal{X}$ by choosing a flex origin and an oriented basis of $H_1(C_F)$ on each $C_F$. 
They induce an affine coordinate that identifies $C_F$ with $T=\R^2/\Z^2$.
The pullback of the universal bundle to $\widetilde{\mathcal{X}}$ is a trivial torus bundle; we call it the \emph{affine model}.
Changing the origin translates by a 3-torsion point, while changing the homology basis acts linearly, giving the affine transition group

\[
G=T[3]\rtimes\SLtwoZ,
\qquad
(t,A)\cdot x=t+Ax
\]

Thus a multisection is a $G$-equivariant map $\widetilde{\mathcal{X}}\to\UConf_n(T)$, and the classical torsion multisections are the constant equivariant configurations.
Lemma~\ref{lem:affine-model} and Proposition~\ref{prop:classical-constant-multisections} establish these descriptions.

We use the decomposition of $G$

\[
\SLtwoZ=C_4*_{C_2}C_6,
\qquad
G=G_4*_{G_2}G_6,
\qquad
G_r=T[3]\rtimes C_r
\]

We study the local version of the problem by replacing $G$ with finite groups $G_r$. For each finite group $G_r$, every local multisection class has a constant equivariant representative by Proposition~\ref{prop:local-realization}.
This local rigidity reduces the problem to finding compatible local configurations and glue them over $G_2$.
Theorem~\ref{thm:local-to-global} proves that local conditions are sufficient.

The limited number of short orbits restricts realizability.
The translations $T[3]$ act freely on a realizable label set $P$, so $n=9d$ and $Q=P/T[3]$ has $d$ elements.
The local conditions descend to $C_r$-equivariant injections $Q\to\overline T=T/T[3]$.
An orbit of length $r$ is \emph{regular}; shorter orbits are \emph{short}.
There are infinitely many regular orbits, but the order-6 action has just one orbit of each short length $1$, $2$, and $3$.
Distinct label orbits must occupy distinct torus orbits, producing the degree obstructions.

The low-degree realizable covers are the flex cover, the sextatic cover, and their union, of degrees $9$, $27$, and $36$.
A connected realizable cover of larger degree is \emph{ordinary} when $d=12k$ and \emph{exceptional} when $d=12k+8$.
For $C_6$, flex, sextatic and exceptional covers use the 1-, 3- and 2-cycle respectively; ordinary covers use only regular cycles.
Consequently, each of these three short-orbit types can occur at most once, while ordinary components can repeat.
Proposition~\ref{prop:connected-cover-criterion} and Theorem~\ref{thm:component-factorization} make these rules precise.

Sections~\ref{sec:setup} and~\ref{sec:extensions} construct the affine model and the section extensions, including central reduction.
Section~\ref{sec:local-realization} proves local realization and degree obstructions; Section~\ref{sec:splittings} describes covers, virtual classes, and braid lifts.
Section~\ref{sec:realization} gives global realization and classification.

Section~\ref{sec:low-degree} proves low-degree rigidity.
Section~\ref{sec:connected} determines connected covers, component restrictions, and the number of independent virtual-section parameters.
Section~\ref{sec:flexibility} obtains high-degree flexibility from abelian linking invariants.
Section~\ref{sec:enumeration} derives exact cover counts, growth, and classical sparsity.
The schematic below summarizes these dependencies.

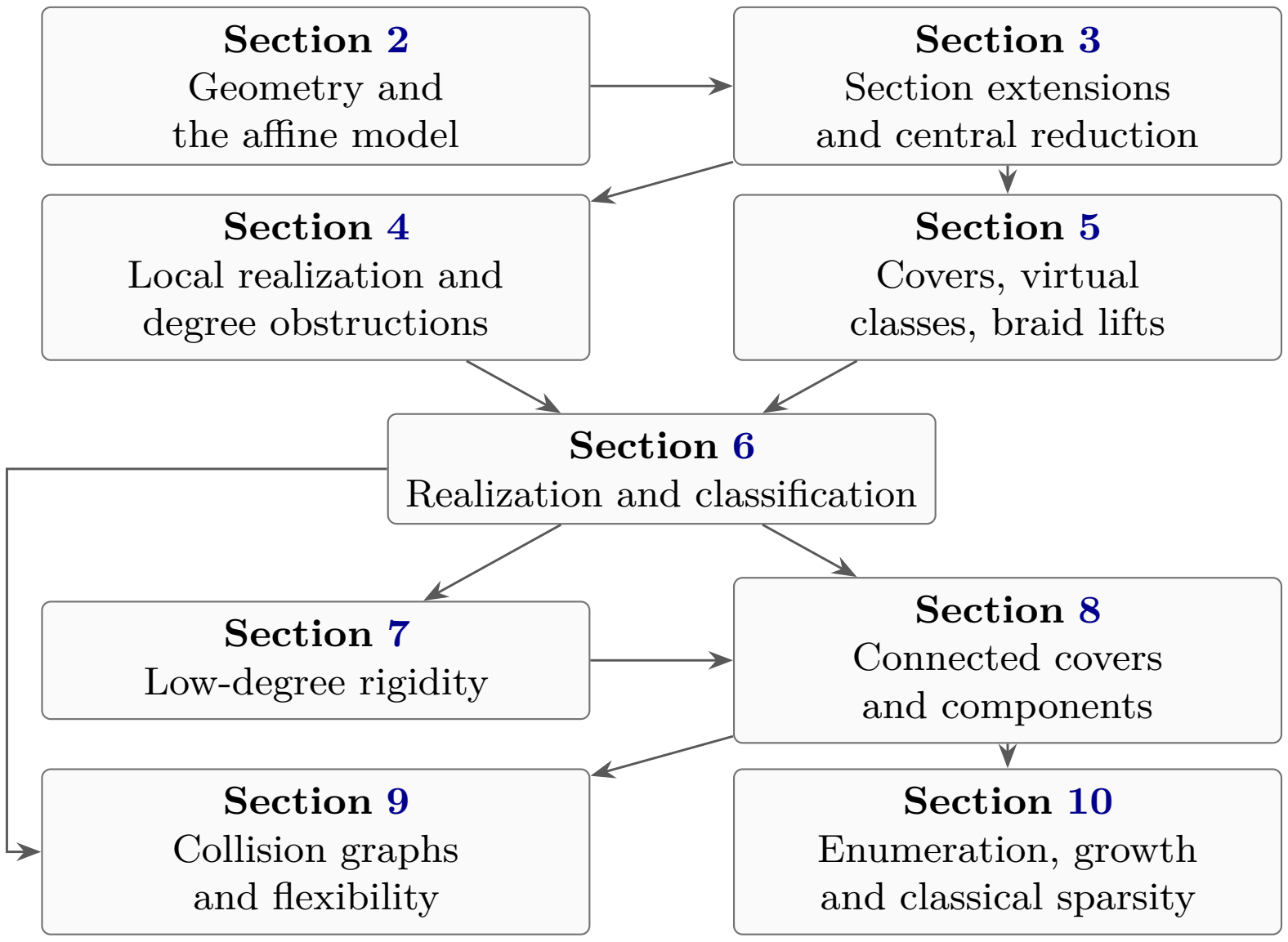
\begin{figure}[!ht]
\centering
\begin{tikzpicture}[
sectionbox/.style={draw=black!55, rounded corners=2pt,
fill=black!2, text width=4.15cm, minimum height=0.86cm,
inner sep=4pt, align=center, font=\footnotesize},
input/.style={-{Stealth[length=2mm]}, draw=black!65, line width=0.55pt}
]
\node[sectionbox] (setup) at (-2.8,0)
{\textbf{Section~\ref{sec:setup}}\\Geometry and the affine model};
\node[sectionbox] (extensions) at (2.8,0)
{\textbf{Section~\ref{sec:extensions}}\\Section extensions and central reduction};
\node[sectionbox] (local) at (-2.8,-1.55)
{\textbf{Section~\ref{sec:local-realization}}\\Local realization and degree obstructions};
\node[sectionbox] (classes) at (2.8,-1.55)
{\textbf{Section~\ref{sec:splittings}}\\Covers, virtual classes, braid lifts};
\node[sectionbox] (realization) at (0,-3.1)
{\textbf{Section~\ref{sec:realization}}\\Realization and classification};
\node[sectionbox] (rigidity) at (-2.8,-4.65)
{\textbf{Section~\ref{sec:low-degree}}\\Low-degree rigidity};
\node[sectionbox] (components) at (2.8,-4.65)
{\textbf{Section~\ref{sec:connected}}\\Connected covers and components};
\node[sectionbox] (flexibility) at (-2.8,-6.2)
{\textbf{Section~\ref{sec:flexibility}}\\Collision graphs and flexibility};
\node[sectionbox] (counts) at (2.8,-6.2)
{\textbf{Section~\ref{sec:enumeration}}\\Enumeration, growth and classical sparsity};
\draw[input] (setup.east) -- (extensions.west);
\draw[input] (extensions) -- (local);
\draw[input] (extensions) -- (classes);
\draw[input] (local) -- (realization);
\draw[input] (classes) -- (realization);
\draw[input] (realization) -- (rigidity);
\draw[input] (realization) -- (components);
\draw[input] (rigidity) -- (components);
\draw[input] (components) -- (flexibility);
\draw[input] (components) -- (counts);
\draw[input] (realization.west) -- (-5.3,-3.1)
|- (flexibility.west);
\end{tikzpicture}
\end{figure}
\FloatBarrier

\noindent\begin{minipage}{\textwidth}
\section*{Acknowledgements}

The author thanks Jinwen Yao and Weiyan Chen for valuable discussions and feedback.

\section*{AI usage disclosure}

GPT-5.6-Sol suggested the affine model and the idea of local rigidity.
The author developed these ideas further with assistance from GPT-5.6-Sol and GPT-6-Astra.
\end{minipage}\par

\section{Geometry and the affine model}\label{sec:setup}

Once we choose a flex as origin and an oriented homology basis, we can identify the cubic with a real torus.
In these coordinates the classical torsion multisections are precisely the constant $G$-equivariant configurations.

\subsection{Configurations and virtual sections}

Fix a flex and an oriented homology basis on a reference fiber to identify it with $T=\R^2/\Z^2$.
We use this basis to identify $H_1(T;\Z)$ with $\Z^2$ throughout.
For a finite label set $P$, let $\Emb(P,T)$ denote the space of injective maps $P\to T$.
The ordered and unordered configuration spaces are

\[
\PConf_P(T)=\Emb(P,T),\qquad
\UConf_n(T)=\PConf_{\{1,\ldots,n\}}(T)/S_n
\]

The corresponding pure and full torus braid groups are

\[
PB_P(T)=\pi_1(\PConf_P(T)),\qquad
B_n(T)=\pi_1(\UConf_n(T))
\]

A pure braid returns each point to its initial position, whereas a full braid may permute the points.
The Fadell--Neuwirth fibration implies that these configuration spaces are aspherical \cite{FadellNeuwirth}.

In a homotopy of virtual sections, two points in a tuple may coincide (Section~\ref{sec:intro-rigidity}).
As the example below shows, two maps to $\Emb(P,T)$ can be homotopic in $T^P$ without being homotopic in $\Emb(P,T)$.

\begin{remark}[Virtual homotopy and transversality]
\label{rem:virtual-homotopy-transversality}
As an open subset of $\Pj^9$, the base $\mathcal{X}$ has real dimension $18$.
Pass to a finite cover of $\mathcal{X}$ that labels the sheets of a virtual section.
A homotopy of virtual sections then assigns a tuple of points to each parameter in the product of this cover with $[0,1]$.
Each pairwise collision diagonal has real codimension $2$, so its transverse inverse image, if nonempty, has dimension
\begin{equation*}
19-2=17
\end{equation*}
Thus transversality alone cannot rule out collisions in the homotopy used in \cite[Proposition~2.7]{BanerjeeChen}.
\end{remark}

\begin{example}[Collisions in a virtual homotopy]
\label{ex:circle-collision}
The trivial torus bundle over $S^1$ admits two degree-2 multisections that are homotopic as virtual sections but not as multisections.

Choose a small circle in a disk in $T$, let $q$ be its center, and choose $p$ on the circle.
The first multisection is the constant pair $\{p,q\}$.
In the second, $q$ stays fixed while $p$ traces the circle once as the parameter runs around $S^1$.
Both covers are trivial.
If collisions are allowed, the loop traced by $p$ contracts in the disk, so the virtual sections are homotopic.
To distinguish the multisections, consider the homeomorphism
\begin{equation*}
\PConf_2(T)\longrightarrow T\times(T\setminus\{0\}),
\qquad (p',q')\longmapsto(q',p'-q')
\end{equation*}
Under this map, the ordered configuration loop of the second multisection is constant in the first coordinate and traces a peripheral loop in the second.
The peripheral loop represents a nontrivial commutator of the two free generators of the fundamental group of the once-punctured torus.
Since the covering $\PConf_2(T)\to\UConf_2(T)$ induces an injection on fundamental groups, the unordered configuration loop cannot be freely homotopic to a constant loop.
\end{example}

\subsection{The affine model}

Changing the flex origin translates the torus by a point of $T[3]$.
Changing the oriented homology basis acts linearly by an element of $\SLtwoZ$.

Transport around loops in $\mathcal{X}$ induces the homological monodromy $\pi_1(\mathcal{X})\to\SLtwoZ$ on $H_1(T;\Z)$.
The kernel contains a canonical central subgroup $\langle\zeta\rangle\cong C_3$, denoted by $Z(K)$ in \cite{BanerjeeChen,DolgachevLibgober}.
Dolgachev and Libgober's computation \cite{DolgachevLibgober}, in the form given by Banerjee and Chen \cite{BanerjeeChen}, identifies the quotient
\begin{equation}\label{eq:central-quotient}
G:=\pi_1(\mathcal{X})/\langle\zeta\rangle
\cong T[3]\rtimes\SLtwoZ
\end{equation}
Here $T[3]\cong\F_3^2$, with $\F_3=\Z/3$, consists of the nine points of order dividing $3$ and acts on $T$ by translations.
The action of $\SLtwoZ$ on $T[3]$ factors through reduction modulo $3$.

Proposition~\ref{prop:central-reduction} and Corollary~\ref{cor:translation-free-labels} recover the restrictions on label monodromy proved in \cite{BanerjeeChen,Chen2018}.

To decompose $G$ as an amalgamated free product, choose the generators
\begin{equation}\label{eq:modular-generators}
A_4=\begin{pmatrix}0&-1\\1&0\end{pmatrix},
\qquad
A_6=\begin{pmatrix}0&-1\\1&1\end{pmatrix},
\qquad A_4^2=A_6^3=-I
\end{equation}
Thus $C_4=\langle A_4\rangle$ and $C_6=\langle A_6\rangle$ meet in $C_2=\langle-I\rangle$.
The classical presentation $\SLtwoZ\cong C_4*_{C_2}C_6$ gives
\begin{equation}\label{eq:amalgam}
G=G_4*_{G_2}G_6,
\qquad G_r:=T[3]\rtimes C_r\quad(r=2,4,6)
\end{equation}
Here $A*_CB$ denotes the free product of $A$ and $B$ with their copies of $C$ identified.
In the amalgam on the right, the two copies of $T[3]$ coincide in $G_2$.
The subgroups $C_4$ and $C_6$ generate $C_4*_{C_2}C_6\cong\SLtwoZ$, whose conjugation action on $T[3]$ is the prescribed modular action.
The universal properties of the semidirect product and the amalgam give mutually inverse maps in \eqref{eq:amalgam}.
Actions of $G_4$ and $G_6$ on the same set therefore define a $G$-action precisely when they agree on the translations and the common involution $-I$.

The group $G=T[3]\rtimes\SLtwoZ$ in \eqref{eq:central-quotient} acts on $T$ by affine automorphisms.
Write $\ell:G\to\SLtwoZ$ for the projection $(t,A)\mapsto A$ onto the linear part.
If $P$ is a finite $G$-set, the induced action on $T^P$ and on $\Emb(P,T)$ is
\begin{equation*}
(\gamma\cdot x)(p)=
t+A\,x(\gamma^{-1}p),
\qquad \gamma=(t,A)
\end{equation*}
A map $x:P\to T$ is fixed by a subgroup $J\leq G$ if and only if it is $J$-equivariant.
We use this equivalence in the proof of local rigidity in Section~\ref{sec:local-realization}.

To trivialize the universal family, we pass to the cover that records a flex and an oriented homology basis.

\begin{lemma}[Affine model of the universal family]
\label{lem:affine-model}
Let \(\widetilde{\mathcal{X}}\to \mathcal{X}\) be the cover of triples \((F,O,\lambda)\), where \(F\) is a cubic, \(O\in C_F\) is a flex, and \(\lambda:\Z^2\xrightarrow{\sim}H_1(C_F;\Z)\) specifies an oriented homology basis.
The period map \(\operatorname{per}:\widetilde{\mathcal{X}}\to\mathbb H\) to the upper half-plane is a trivial principal \(\PGLthree\)-bundle, so there is a noncanonical identification

\[
\widetilde{\mathcal{X}}\cong\PGLthree\times\mathbb H
\]

In particular, \(\pi_1(\widetilde{\mathcal{X}})\cong C_3\) and \(\pi_2(\widetilde{\mathcal{X}})=0\).
The cover \(\widetilde{\mathcal{X}}\) is connected and regular, corresponds to \(\langle\zeta\rangle\le\pi_1(\mathcal{X})\), and has deck group \(G\).
The pullback of \(\mathcal C\) to \(\widetilde{\mathcal{X}}\) is a trivial torus bundle with fiber \(T\), on which the deck group acts by
\begin{equation}\label{eq:geometric-affine-monodromy}
(t,A)\cdot x=t+Ax
\qquad\bigl((t,A)\in T[3]\rtimes\SLtwoZ\bigr)
\end{equation}
\end{lemma}

\begin{proof}
Write \(a=\lambda(e_1)\) and \(b=\lambda(e_2)\).
For any nonzero holomorphic differential \(\omega\) on \(C_F\), the period is

\[
\operatorname{per}(F,O,\lambda)
=\frac{\displaystyle\int_b\omega}{\displaystyle\int_a\omega}
\in\mathbb H
\]

The ratio is independent of \(\omega\) and determines the pointed elliptic curve with its homology basis up to a unique isomorphism.
The action \(h\cdot(F,O,\lambda)=(hF,hO,h_*\lambda)\) of \(\PGLthree\) preserves the period and is free and transitive on each fiber of the period map.
Indeed, the complete linear system \(|3O|\) defines the plane embedding, so an isomorphism preserving the flex origins extends uniquely to a projective transformation \cite[Corollary~4.5]{BonifantMilnor}.
An automorphism preserving the origin and the homology basis is the identity.
The standard Weierstrass models of \(\C/(\Z+\tau\Z)\), with homology basis \(1,\tau\), define a holomorphic section over \(\mathbb H\) and hence a product decomposition.
Since \(\mathbb H\) is contractible, the homotopy groups in the statement follow from \(\pi_1(\PGLthree)\cong C_3\) and \(\pi_2(\PGLthree)=0\).
The $\PGLthree$-orbit map identifies \(\pi_1(\widetilde{\mathcal{X}})\) with \(\langle\zeta\rangle\) in \(\pi_1(\mathcal{X})\) \cite[Remark~3.7]{BanerjeeChen}.

With \(O\) as origin, \(C_F\) is the quotient of its real Lie algebra by the kernel of the exponential map.
The homology basis \(\lambda\) identifies this lattice with \(\Z^2\).
Extending \(\lambda\) over \(\R\) gives an isomorphism of real Lie groups

\[
\psi_{F,O,\lambda}:\R^2/\Z^2\xrightarrow{\sim}(C_F,O)
\]

Locally, we can choose a nonzero holomorphic differential varying continuously with the pointed elliptic curve, so its periods also vary continuously.
Rescaling the differential rescales the periods and the coordinate on the Lie algebra by the same factor, leaving \(\psi_{F,O,\lambda}\) unchanged.
The isomorphisms thus vary continuously and trivialize the family over \(\widetilde{\mathcal{X}}\).

Since any two flexes differ by a 3-torsion point, changing the origin translates the coordinate by an element of \(T[3]\).
Changing the oriented homology basis acts by an element of \(\SLtwoZ\).
With the convention that \(G\) acts on the left, these affine changes of coordinates compose according to

\[
(t,A)(u,B)=(t+Au,AB)
\]

By the monodromy computation in \cite{DolgachevLibgober,BanerjeeChen}, the monodromy on the choices of flex and homology basis is the full affine group \(G\).
Thus \(\widetilde{\mathcal{X}}\) is the claimed regular cover, and the universal family is the quotient

\[
\mathcal C\cong(\widetilde{\mathcal{X}}\times T)/G
\quad\text{over }\widetilde{\mathcal{X}}/G=\mathcal{X}
\]

The cover of flexes and homology bases is intrinsic.
The coordinates, the identification of \(G\) with the semidirect product, and the resulting isomorphisms of based extensions depend on the reference origin and basis.
Changing basepoints conjugates these isomorphisms by elements of the fiber group.
\end{proof}

In this trivialization, degree-\(n\) multisections \(\gamma\) correspond to \(G\)-equivariant maps

\[
f_\gamma:\widetilde{\mathcal{X}}\longrightarrow\UConf_n(T)
\]

\begin{proposition}[Classical multisections as constant configurations]
\label{prop:classical-constant-multisections}
A multisection \(\gamma\) is a classical torsion multisection if and only if \(f_\gamma\) is constant.
The finite orbits of the affine \(G\)-action on \(T\) are exactly

\[
\mathcal O_m=\{x\in T:\operatorname{ord}(3x)=m\},
\qquad m\geq1
\]

For every nonempty finite \(G\)-invariant configuration \(S\), there is a unique nonempty finite set \(I\) of positive integers such that

\[
S=\coprod_{m\in I}\mathcal O_m,
\qquad |S|=9\sum_{m\in I}J_2(m)
\]

The constant configuration \(S\) descends to \(\coprod_{m\in I}\Sigma_m\), and a single orbit \(\mathcal O_m\) gives a connected classical multisection.
A multisection is homotopic to a classical torsion multisection if and only if its equivariant map is equivariantly homotopic to a constant map into \(\UConf_n(T)\).
\end{proposition}

\begin{proof}
A constant map with value \(S\in\UConf_n(T)\) is equivariant exactly when \(gS=S\) for every \(g\in G\).
Such a configuration is a disjoint union of finite \(G\)-orbits.

Suppose \(x=(a,b)\bmod\Z^2\) has finite orbit.
Consider the matrices

\[
U=\begin{pmatrix}1&1\\0&1\end{pmatrix},
\qquad
V=\begin{pmatrix}1&0\\1&1\end{pmatrix}
\]

Since the orbit is finite, there are positive integers \(r,s\) with \(U^r x=x\) and \(V^s x=x\).
Thus \(rb\in\Z\) and \(sa\in\Z\), so \(x\) is torsion.
For \((t,A)\in G\), the identity \(3(t+Ax)=A(3x)\) shows that \(\operatorname{ord}(3x)\) is constant on each torsion orbit.
Conversely, \(\SLtwoZ\) acts transitively on the points of exact order \(m\), which correspond to primitive vectors in \((\Z/m)^2\).
For \(x,y\in\mathcal O_m\), choose \(A\in\SLtwoZ\) with \(A(3x)=3y\).
Then \(t=y-Ax\) lies in \(T[3]\), and \((t,A)\cdot x=y\).
Hence \(\mathcal O_m\) is a single orbit, finite because it is contained in \(T[3m]\).
Multiplication by \(3\) maps \(\mathcal O_m\) onto the \(J_2(m)\) points of exact order \(m\), with nine points in each fiber.

Under \(\psi_{F,O,\lambda}\), the configuration \(\mathcal O_m\) is exactly \(\Sigma_m(F)\).
This proves the characterization and the degree formula.
Since \(\widetilde{\mathcal{X}}\) is connected and \(G\) acts transitively on \(\mathcal O_m\), the cover \((\widetilde{\mathcal{X}}\times\mathcal O_m)/G\) is connected.
The assertion about homotopy classes follows because the trivialization identifies multisection homotopies with equivariant homotopies into \(\UConf_n(T)\).
\end{proof}

\begin{remark}[Global and local constant representatives]
\label{rem:global-local-constant-multisections}
Banerjee and Chen constructed multisections that are not homotopic to any classical torsion multisection \cite[Theorems~1.8 and~1.9]{BanerjeeChen}.
Their classes therefore admit no constant \(G\)-equivariant representative.
For each \(r\in\{2,4,6\}\), however, every local multisection class has a constant \(G_r\)-equivariant representative by Proposition~\ref{prop:local-realization}\textup{(a)}.
\end{remark}

\section{Section extensions and central reduction}
\label{sec:extensions}

We describe homotopy classes of sections by splittings of fundamental group extensions and show how to descend the extensions to $G$.

\subsection{Section bundles and splittings}

Fix a finite cover $p:\mathcal{Y}\to \mathcal{X}$.
When we consider homotopies on a fixed cover, we take the cover isomorphism in the definition of virtual homotopy to be the identity.
We account for cover automorphisms in Section~\ref{sec:realization}.
We define two bundles over $\mathcal{X}$ with fibers
\begin{align}
\operatorname{Virt}_{\mathcal{X}}(\mathcal{Y},\mathcal C)_F
&=C_F^{\,p^{-1}(F)}
\label{eq:fiberwise-product}\\
\operatorname{Multi}_{\mathcal{X}}(\mathcal{Y},\mathcal C)_F
&=\operatorname{Emb}\bigl(p^{-1}(F),C_F\bigr)
\subset\operatorname{Virt}_{\mathcal{X}}(\mathcal{Y},\mathcal C)_F
\label{eq:fiberwise-configuration}
\end{align}
Over an evenly covered open set $U\subset \mathcal{X}$ with $d$ sheets, \eqref{eq:fiberwise-product} is the $d$-fold fiber product of $\mathcal C|_U$ over $U$.
Removing the pairwise diagonals gives \eqref{eq:fiberwise-configuration}.
On overlaps, the transition maps of $\mathcal C$ act on each factor and the monodromy of $\mathcal{Y}\to \mathcal{X}$ permutes the factors.
These local descriptions determine the topology of both bundles.
Denote the inclusion by

\[
j_{\mathcal{Y}}:\operatorname{Multi}_{\mathcal{X}}(\mathcal{Y},\mathcal C)
\hookrightarrow\operatorname{Virt}_{\mathcal{X}}(\mathcal{Y},\mathcal C)
\]

A virtual section $s:\mathcal{Y}\to\mathcal C$ corresponds to the section

\[
\alpha_s(F)=\bigl(s(y)\bigr)_{y\in p^{-1}(F)}
\quad\text{of}\quad
\operatorname{Virt}_{\mathcal{X}}(\mathcal{Y},\mathcal C)\longrightarrow \mathcal{X}
\]

It defines a multisection if and only if
\begin{equation*}
s(y)\ne s(y')
\qquad
\bigl(y\ne y',\ p(y)=p(y')\bigr)
\end{equation*}
Equivalently, $\alpha_s$ takes values in the subbundle \eqref{eq:fiberwise-configuration}.
Write $\simeq_{\mathcal{X}}$ for homotopy through virtual sections.
A \emph{multisection realization} of $s$ is a section $\widetilde\alpha$ of the multisection bundle such that
\begin{equation}\label{eq:collision-free-realization}
j_{\mathcal{Y}}\widetilde\alpha\simeq_{\mathcal{X}}\alpha_s
\end{equation}

For an $n$-sheeted cover, forgetting the labels gives a map from the multisection bundle to the unordered configuration bundle

\[
\mathcal U_n=\coprod_{F\in \mathcal{X}}\UConf_n(C_F)\longrightarrow \mathcal{X}
\]

By Lemma~\ref{lem:affine-model}, $\pi_2(\mathcal{X})=\pi_2(\widetilde{\mathcal{X}})=0$.
After a choice of basepoints, the homotopy exact sequence gives the extension
\begin{equation}\label{eq:configuration-extension}
1\longrightarrow B_n(T)\longrightarrow
\pi_1(\mathcal U_n)\longrightarrow\pi_1(\mathcal{X})\longrightarrow1
\end{equation}
For a surjection $q:E\to H$, put

\[
\operatorname{Spl}(q)=
\{s:H\to E:s\text{ is a homomorphism and }q\circ s=\operatorname{id}_H\}
\]

\begin{proposition}[Section--splitting correspondence]
\label{prop:section-splitting}
Let $\mathcal{X}$ be a connected CW complex, and let $E\to \mathcal{X}$ be a Serre fibration of CW type with connected aspherical fiber $F$.
Choose compatible basepoints and assume that the homotopy sequence gives a short exact sequence

\[
1\longrightarrow\pi_1(F)\longrightarrow\pi_1(E)
\longrightarrow\pi_1(\mathcal{X})\longrightarrow1
\]

Then there is a bijection
\begin{equation}\label{eq:section-cohomology}
\pi_0\operatorname{Sect}_{\mathcal{X}}(E)
\cong
\pi_1(F)\backslash
\operatorname{Spl}\bigl(\pi_1(E)\twoheadrightarrow\pi_1(\mathcal{X})\bigr)
\end{equation}
Here $\pi_1(F)$ acts on splittings by conjugation.
After a choice of reference section, Proposition~\ref{prop:splitting-cohomology} gives a cohomological interpretation of this quotient.
The correspondence applies to the virtual-section bundle \eqref{eq:fiberwise-product} and the labeled multisection bundle \eqref{eq:fiberwise-configuration}, whose fiber groups are a free abelian group and a pure torus braid group, respectively.
For the unordered configuration bundle, the homotopy classes of degree-$n$ multisections are parametrized by
\begin{equation*}
B_n(T)\backslash
\operatorname{Spl}\bigl(\pi_1(\mathcal U_n)\twoheadrightarrow\pi_1(\mathcal{X})\bigr)
\end{equation*}
\end{proposition}

\begin{proof}
A section determines a splitting once we choose a path in the fiber from the basepoint of $E$ to the value of the section at the basepoint of $\mathcal{X}$.
A different path conjugates the splitting by an element of $\pi_1(F)$.
Conversely, given a splitting, choose a based section over a maximal tree in the 1-skeleton and extend it over the remaining edges so that the corresponding loops represent the prescribed lifts.
The splitting respects each 2-cell relation, so the image of its attaching loop is trivial in $\pi_1(E)$.
Since $\pi_1(F)\to\pi_1(E)$ is injective, the obstruction in $\pi_1(F)$ vanishes, and the section extends over the 2-cell.
All higher obstructions vanish because $F$ is aspherical.
A homotopy of sections traces a path in $F$ over the basepoint of $\mathcal{X}$.
Together with the chosen paths at its endpoints, this path gives a loop in $F$ that conjugates the two splittings.
Conversely, given such a conjugating loop, the same extension argument for $(\mathcal{X}\times[0,1],\mathcal{X}\times\partial[0,1])$ constructs a homotopy of sections \cite[Chapter VI]{Whitehead}.
For the three bundles above, the fibers $T^P$, $\Emb(P,T)$, and $\UConf_n(T)$ are aspherical, the latter two by the Fadell--Neuwirth fibration.
The vanishing of $\pi_2(\mathcal{X})$ gives the required exact sequences.
\end{proof}

We fix a base cubic and compatible basepoints whenever we take fundamental groups.
The quotient in \eqref{eq:section-cohomology} makes the homotopy classes independent of these choices.

\subsection{Central reduction}

To use the amalgam decomposition of $G=\pi_1(\mathcal{X})/\langle\zeta\rangle$, we descend the extensions to $G$ while preserving the fiber groups and splitting classes.

\begin{proposition}[Central reduction]\label{prop:central-reduction}
The label monodromy of every multisection factors through \(G\).
Let \(P\) be a nonempty finite \(G\)-set and \(\mathcal{Y}_P=\widetilde{\mathcal{X}}\times_G P\to \mathcal{X}\) its associated cover.
Consider the unordered configuration bundle \(\mathcal U_n\), the labeled configuration bundle \(\operatorname{Multi}_{\mathcal{X}}(\mathcal{Y}_P,\mathcal C)\), and the virtual-section bundle \(\operatorname{Virt}_{\mathcal{X}}(\mathcal{Y}_P,\mathcal C)\).
In the fundamental group of each total space, \(\zeta\) has a unique lift of order $3$, and this lift is central.
Quotienting the fundamental groups of the base and total space by the respective order-3 subgroups induces a bijection on splittings compatible with conjugation by the corresponding fiber group \(B_n(T)\), \(PB_P(T)\), or \((\Z^2)^P\).
\end{proposition}

\begin{proof}
The group \(B_n(T)\) is torsion-free, since \(\UConf_n(T)\) is an aspherical finite-dimensional manifold \cite{FadellNeuwirth,Brown}.
A multisection \(\gamma\) pulls back to a map \(f_\gamma:\widetilde{\mathcal{X}}\to\UConf_n(T)\).
Consider the induced homomorphism

\[
(f_\gamma)_*:\pi_1(\widetilde{\mathcal{X}})\cong C_3\longrightarrow B_n(T)
\]

Since the domain is finite and the target is torsion-free, \((f_\gamma)_*\) is trivial.
Its composite with \(B_n(T)\to S_n\) is the label monodromy on \(\widetilde{\mathcal{X}}\), so \(\zeta\) fixes every label.
Hence the label monodromy factors through \(G\), as in \cite[Theorem~3.9]{BanerjeeChen}.

Let \(\mathcal E\to \mathcal{X}\) be any of the three bundles in the statement, with fiber \(Z\) and fiber group \(\Pi=\pi_1(Z)\).
Write \(q:E=\pi_1(\mathcal E)\twoheadrightarrow\pi_1(\mathcal{X})\) for the projection.
Over \(\widetilde{\mathcal{X}}\), the family is trivial and the labels are fixed, so

\[
\begin{aligned}
\mathcal E|_{\widetilde{\mathcal{X}}}&\cong \widetilde{\mathcal{X}}\times Z\\
q^{-1}(\langle\zeta\rangle)&\cong\langle\zeta\rangle\times\Pi
\end{aligned}
\]

The group \(\Pi\) is torsion-free in all three cases, since it is \(B_n(T)\), its subgroup \(PB_P(T)\), or the lattice \((\Z^2)^P\).
The unique lift of \(\zeta\) of order $3$ is \(\widehat\zeta=(\zeta,1)\), since
\begin{equation}\label{eq:central-splitting-torsion}
(\zeta,\beta)^3=1
\quad\Longleftrightarrow\quad\beta^3=1
\quad\Longleftrightarrow\quad\beta=1
\end{equation}
Because \(\zeta\) is central in \(\pi_1(\mathcal{X})\), every conjugate of \(\widehat\zeta\) in \(E\) is also an order-3 lift of \(\zeta\).
Uniqueness therefore implies that \(\widehat\zeta\) is central in \(E\).
Every splitting \(s:\pi_1(\mathcal{X})\to E\) satisfies \(s(\zeta)^3=1\).
Thus \(s(\zeta)=\widehat\zeta\), and \(s\) descends to a splitting over \(G\).

Conversely, put \(\overline E=E/\langle\widehat\zeta\rangle\).
Consider the natural map

\[
E\longrightarrow\pi_1(\mathcal{X})\times_G\overline E,
\qquad e\longmapsto(q(e),[e])
\]

This map is an isomorphism because \(q\) maps \(\langle\widehat\zeta\rangle\) isomorphically onto \(\langle\zeta\rangle\).
Indeed, each class in \(\overline E\) has a unique representative projecting to any prescribed lift of its image in \(G\).
Under this identification, a reduced splitting \(\overline s\) lifts uniquely by

\[
s(\gamma)=\bigl(\gamma,\overline s(\gamma\langle\zeta\rangle)\bigr)
\]

These constructions are inverse and commute with conjugation by the fiber group.
Uniqueness of the central lifts also makes the reduction compatible with the inclusions \(j_{\mathcal{Y}_P}\).
\end{proof}

For the universal cubic, we can describe the reduced extension by lifting paths on the torus to $\R^2$.

\begin{lemma}[Fundamental group extension of the universal family]
\label{lem:ambient-point-extension}
With the choices of Section~\ref{sec:setup}, the reduced fundamental group extension of the universal cubic is
\begin{equation}\label{eq:ambient-point-extension}
\begin{gathered}
1\longrightarrow\Z^2\longrightarrow
(\tfrac13\Z^2)\rtimes\SLtwoZ
\xrightarrow{\ q\ }T[3]\rtimes\SLtwoZ=G
\longrightarrow1\\
q(v,A)=(v+\Z^2,A)
\end{gathered}
\end{equation}
Here $\Z^2$ is the deck group of $\R^2\to T$, embedded as integral translations.
\end{lemma}

\begin{proof}
Take the reference flex as basepoint in the fiber and $0\in\R^2$ as its lift.
Lemma~\ref{lem:affine-model} trivializes the family over $\widetilde{\mathcal{X}}$, whose fundamental group is $\langle\zeta\rangle$.
In this trivialization, a loop in the total space with reduced monodromy $(t,A)$ determines a path on $T$ from $0$ to $t$.
Changing the lifted base path by a loop in $\widetilde{\mathcal{X}}$ changes the class of the loop in the total space only by an element of $\langle\widehat\zeta\rangle$, which vanishes under central reduction.
The lift of the path on $T$ starting at $0\in\R^2$ has endpoint $v$ with $v+\Z^2=t$, so $v\in\tfrac13\Z^2$.
Transporting the second path by the first affine transformation and concatenating gives the product
\begin{equation*}
(v,A)(w,B)=(v+Aw,AB)
\end{equation*}
We therefore obtain a homomorphism of extensions
\begin{equation*}
\Psi:\pi_1(\mathcal C)/\langle\widehat\zeta\rangle
\longrightarrow (\tfrac13\Z^2)\rtimes\SLtwoZ
\end{equation*}
The map $\Psi$ induces the identity on the base $G$ and on the fiber lattice $\Z^2$.
Over each $(t,A)$ it is an equivariant map of $\Z^2$-torsors and hence a bijection.
\end{proof}

\begin{corollary}[Free action of the translation subgroup]
\label{cor:translation-free-labels}
The group $T[3]$ acts freely on the labels of every multisection.
In particular, every multisection degree is divisible by $9$.
\end{corollary}

\begin{proof}
By Proposition~\ref{prop:central-reduction}, the label action factors through $G$.
Let $H\le G$ stabilize a label.
Evaluating the multisection at that label gives a splitting of \eqref{eq:ambient-point-extension} over $H$.
If $H$ contained a nonzero $t\in T[3]$, the splitting would lift $(t,I)$ to an element of order $3$.
Every lift of $(t,I)$ has the form $(v,I)$ with $v+\Z^2=t$ and $v\ne0$.
Such a translation has infinite order in $(\tfrac13\Z^2)\rtimes\SLtwoZ$, a contradiction.
Thus each translation orbit has nine labels.
This recovers Chen's divisibility theorem \cite{Chen2018} and the restriction on stabilizers in \cite[Theorem~3.11]{BanerjeeChen}.
\end{proof}

\subsection{Candidate covers and labeled extensions}

A \emph{candidate label set} is a nonempty finite $G$-set $P$ on which $T[3]$ acts freely.
The associated \emph{candidate cover} is the quotient by the diagonal action of $G$
\begin{equation}\label{eq:associated-label-cover}
\mathcal{Y}_P=\widetilde{\mathcal{X}}\times_G P=(\widetilde{\mathcal{X}}\times P)/G\longrightarrow \mathcal{X}
\end{equation}
Its fiber over the base cubic is $P$.
Proposition~\ref{prop:central-reduction} and Corollary~\ref{cor:translation-free-labels} show that the cover of every multisection is a candidate cover.

Fix a candidate label set $P$ and its cover \eqref{eq:associated-label-cover}.
Identify the base cubic with $T$ and the fiber of $\mathcal{Y}_P$ over it with $P$, and choose a base configuration $x_0\in\Emb(P,T)$.
Write
\begin{align*}
\Pi_P^{\mathrm{ms}}
&=\pi_1\bigl(\operatorname{Multi}_{\mathcal{X}}(\mathcal{Y}_P,\mathcal C),x_0\bigr)
/\langle\widehat\zeta\rangle\\
\Pi_P^{\mathrm{vir}}
&=\pi_1\bigl(\operatorname{Virt}_{\mathcal{X}}(\mathcal{Y}_P,\mathcal C),x_0\bigr)
/\langle\widehat\zeta\rangle
\end{align*}
Proposition~\ref{prop:central-reduction} gives the commutative diagram
\begin{equation}\label{eq:labeled-extension-diagram}
\begin{array}{ccccccccc}
1&\longrightarrow&PB_P(T)&\longrightarrow&\Pi_P^{\mathrm{ms}}
&\longrightarrow&G&\longrightarrow&1\\
&&\downarrow\theta_P&&\downarrow\Phi_P&&\Vert\\
1&\longrightarrow&(\Z^2)^P&\longrightarrow&\Pi_P^{\mathrm{vir}}
&\longrightarrow&G&\longrightarrow&1
\end{array}
\end{equation}
Splittings of the top and bottom rows represent labeled multisections and virtual sections, respectively.
In the labeled configuration bundle, a loop in the fiber returns every label to itself.
Thus the kernel in the top row is the pure braid group $PB_P(T)$ in place of the full braid group in \eqref{eq:configuration-extension}.
Propositions~\ref{prop:section-splitting} and~\ref{prop:central-reduction} identify the homotopy classes of sections with conjugacy classes of splittings
\begin{equation}\label{eq:labeled-section-cohomology}
\begin{aligned}
\pi_0\operatorname{Sect}_{\mathcal{X}}\bigl(
\operatorname{Virt}_{\mathcal{X}}(\mathcal{Y}_P,\mathcal C)\bigr)
&\cong\mathcal V_P\\
\pi_0\operatorname{Sect}_{\mathcal{X}}\bigl(
\operatorname{Multi}_{\mathcal{X}}(\mathcal{Y}_P,\mathcal C)\bigr)
&\cong\mathcal M_P
\end{aligned}
\end{equation}
The two quotients by conjugation are
\begin{equation*}
\begin{aligned}
\mathcal V_P&:=(\Z^2)^P\backslash
\operatorname{Spl}(\Pi_P^{\mathrm{vir}}\twoheadrightarrow G)\\
\mathcal M_P&:=PB_P(T)\backslash
\operatorname{Spl}(\Pi_P^{\mathrm{ms}}\twoheadrightarrow G)
\end{aligned}
\end{equation*}
Section~\ref{sec:splittings} shows that $\mathcal V_P$ is a nonempty $H^1$-torsor.
Subsection~\ref{sec:collisions} describes the fibers of the forgetful map in terms of pure braids.

The restriction of $\Phi_P$ to the fiber group records the homology class of each strand
\begin{equation}\label{eq:strand-homology}
\theta_P:PB_P(T)\longrightarrow(\Z^2)^P,
\qquad
\theta_P(\beta)_p=[\text{the path traced by strand }p]
\end{equation}
The homomorphism $\theta_P$ is surjective, since each strand can trace a loop representing either homology generator while avoiding all the other points.
Define
\begin{equation*}
K_P=\ker\theta_P
\end{equation*}
A pure braid belongs to $K_P$ exactly when each strand is null-homologous in $T$.
The strands can still wind around one another, distinguishing multisections in the same virtual-section class.

\section{Local rigidity and admissible degrees}
\label{sec:local-realization}

Over each of the finite subgroups $G_r$, every multisection class has a constant equivariant representative.
The number of short orbits of the induced cyclic action on $T/T[3]$ restricts the possible degrees.
Classical torsion multisections realize every degree that satisfies these restrictions.
We address the compatibility of the local representatives in Section~\ref{sec:realization}.

\subsection{Restriction to the finite subgroups}

For each $r\in\{2,4,6\}$, we study the restriction to $G_r$ on the $\PGLthree$-orbit of a cubic with stabilizer $G_r$.

For $H\leq G$, let $\Pi_{P,H}^{\mathrm{ms}}$ and $\Pi_{P,H}^{\mathrm{vir}}$ be the preimages of $H$ under the projections to $G$ in the two rows of \eqref{eq:labeled-extension-diagram}.

Write

\[
\operatorname{Aff}^+(T)=T\rtimes\SLtwoZ
\]

Fix the affine action
\begin{equation}\label{eq:fixed-affine-action}
\rho_r:T[3]\rtimes C_r\longrightarrow\operatorname{Aff}^+(T),
\qquad
\rho_r(\bar v,g)(x)=v/3+gx
\end{equation}
Here $v\in\Z^2$ is any lift of $\bar v\in T[3]\cong(\Z/3)^2$.
Changing the lift adds an integral translation, which acts trivially on $T$.
Thus $T[3]$ acts by translations and $C_r$ acts through its standard inclusion in $\SLtwoZ$.
The induced action on $T^P$ and $\Emb(P,T)$ is

\[
(g\cdot x)(p)=\rho_r(g)x(g^{-1}p)
\]

Thus $(T^P)^{G_r}$ and $\Emb(P,T)^{G_r}$ consist of the equivariant maps and equivariant embeddings $P\to T$, respectively.

The local splitting classes are
\begin{align*}
\mathcal V_{P,r}
&= (\Z^2)^P\backslash
\operatorname{Spl}(\Pi_{P,G_r}^{\mathrm{vir}}
\twoheadrightarrow G_r)
\\
\mathcal M_{P,r}
&= PB_P(T)\backslash
\operatorname{Spl}(\Pi_{P,G_r}^{\mathrm{ms}}
\twoheadrightarrow G_r)
\end{align*}
Restriction sends $\sigma\in\mathcal V_P$ to $\sigma|_{G_r}\in\mathcal V_{P,r}$.
The homomorphism $\Phi_P$ induces the forgetful map
\begin{equation*}
\overline\Phi_{P,r}:\mathcal M_{P,r}\longrightarrow\mathcal V_{P,r}
\end{equation*}
Choose smooth plane cubics $F_r$ with $j(F_2)\notin\{0,1728\}$, $j(F_4)=1728$, and $j(F_6)=0$.
Their stabilizers in $\PGLthree$ are isomorphic to $G_2$, $G_4$, and $G_6$, respectively \cite[Corollary~3.10]{BonifantMilnor}.
On each cubic $F_r$, choose a flex origin $O_r$ and an oriented homology basis $\lambda_r$ so that its stabilizer acts by $\rho_r$.
Write

\[
\mathcal{X}_r=\PGLthree\cdot F_r\cong\PGLthree/G_r
\]

Let \(\tau_r\in\mathbb H\) be the period of \((F_r,O_r,\lambda_r)\).
Denote by \(\widetilde{\mathcal{X}}_r\) the component of \(\widetilde{\mathcal{X}}|_{\mathcal{X}_r}\) containing this triple.
By Lemma~\ref{lem:affine-model}, this component is the period fiber

\[
\widetilde{\mathcal{X}}_r=\operatorname{per}^{-1}(\tau_r)\cong\PGLthree
\]

\noindent The identification sends \(h\in\PGLthree\) to \((hF_r,hO_r,h_*\lambda_r)\).
Under this identification, the covering \(\widetilde{\mathcal{X}}_r\to \mathcal{X}_r\) becomes \(\PGLthree\to\PGLthree/G_r\).
The deck group \(G_r\) acts on the left by \(g\cdot h=hg^{-1}\).
The trivialization in Lemma~\ref{lem:affine-model} identifies the restricted cover \(\mathcal{Y}_{P,r}:=\mathcal{Y}_P|_{\mathcal{X}_r}\) with \(\widetilde{\mathcal{X}}_r\times_{G_r}P\) and the restricted family with \(\widetilde{\mathcal{X}}_r\times_{G_r}T\).
The virtual-section and multisection bundles over \(\mathcal{X}_r\) are therefore
\begin{equation}\label{eq:finite-associated-bundles}
\PGLthree\times_{G_r}T^P\longrightarrow \mathcal{X}_r,
\qquad
\PGLthree\times_{G_r}\Emb(P,T)\longrightarrow \mathcal{X}_r
\end{equation}
Write \(\operatorname{Map}_{G_r}\) for the space of continuous \(G_r\)-equivariant maps.
By descent and the section--splitting correspondence, the local splitting classes are equivariant homotopy classes

\[
\begin{aligned}
\mathcal V_{P,r}
&\cong\pi_0\operatorname{Map}_{G_r}(\widetilde{\mathcal{X}}_r,T^P)\\
\mathcal M_{P,r}
&\cong\pi_0\operatorname{Map}_{G_r}(\widetilde{\mathcal{X}}_r,\Emb(P,T))
\end{aligned}
\]

A constant map \(h\mapsto x\in T^P\) is equivariant exactly when \(x\in(T^P)^{G_r}\).
It descends to the virtual section

\[
v_x:\mathcal{Y}_{P,r}\longrightarrow\mathcal C|_{\mathcal{X}_r},
\qquad v_x([h,p])=[h,x(p)]
\]

\noindent The corresponding section of the tuple bundle is \(s_x(hG_r)=[h,x]\).
If \(x\in\Emb(P,T)^{G_r}\), then \(v_x\) is fiberwise injective and the same formula defines a section \(\widetilde s_x\) of the multisection bundle.
The underlying unordered multisection is the descent of the constant configuration \(x(P)\) on \(\widetilde{\mathcal{X}}_r\).

For either \(Z=T^P\) or \(Z=\Emb(P,T)\), we include the fixed points as constant equivariant maps

\[
Z^{G_r}\longrightarrow\operatorname{Map}_{G_r}(\widetilde{\mathcal{X}}_r,Z),
\qquad x\longmapsto\operatorname{const}_x
\]

On path components, these inclusions give the horizontal maps in the diagram
\begin{equation}\label{eq:local-class-maps}
\begin{array}{ccc}
\pi_0\bigl(\Emb(P,T)^{G_r}\bigr)
&\xrightarrow{\ \kappa^{\mathrm{ms}}_{\rho_r}:[x]\mapsto[\widetilde s_x]\ }&
\mathcal M_{P,r}\\
\big\downarrow&&\big\downarrow\overline\Phi_{P,r}\\
\pi_0\bigl((T^P)^{G_r}\bigr)
&\xrightarrow{\ \kappa^{\mathrm{vir}}_{\rho_r}:[x]\mapsto[s_x]\ }&
\mathcal V_{P,r}
\end{array}
\end{equation}
A path in the fixed point set gives a homotopy of sections.
The square commutes because the inclusion \(\Emb(P,T)\hookrightarrow T^P\) forgets the requirement that the points be distinct.
For the corresponding construction with $G$ in place of $G_r$ and unordered configurations in place of embeddings, see Proposition~\ref{prop:classical-constant-multisections}.

We describe the extensions associated to \eqref{eq:finite-associated-bundles} using paths in the fibers.
Once the starting lift is fixed, the endpoint of a lifted path in $(\R^2)^P$ determines the homotopy class of the tuple path relative to its endpoints.
For configurations, one must also keep track of the braid traced by the points.
We write \(\alpha*\beta\) for the path that traverses \(\alpha\) first and then \(\beta\).

\begin{lemma}[Virtual-section paths and affine lifts]
\label{lem:finite-factor-extension}
Fix \(x_0\in T^P\).
The reduced virtual-section extension \(\Pi_{P,G_r}^{\mathrm{vir}}\) is isomorphic to the path group

\[
\begin{aligned}
\mathcal A^{\mathrm{vir}}_{r,P}(x_0)=\{(g,[\alpha]):\;&g\in G_r,\quad
\alpha:[0,1]\to T^P\\
&\alpha(0)=x_0,\quad\alpha(1)=g\cdot x_0\}
\end{aligned}
\]

\noindent Here homotopies fix the endpoints, and the group law is

\[
(g,[\alpha])(h,[\beta])
=(gh,[\alpha*(g\cdot\beta)])
\]

\noindent The projection \((g,[\alpha])\mapsto g\) has kernel \(\pi_1(T^P,x_0)\cong(\Z^2)^P\).
Let \(q:(\R^2)^P\to T^P\) be the quotient map.
Choose \(v_0\in q^{-1}(x_0)\).
Lifting paths from \(v_0\) identifies the path group with the group of affine lifts
\begin{equation}\label{eq:affine-lift-extension}
\begin{split}
\mathcal A^{\mathrm{vir}}_{r,P}(x_0)\cong
\{(g,A):\;&g\in G_r,\quad A\in\operatorname{Aff}((\R^2)^P)\\
&q\circ A=g\cdot q\}
\end{split}
\end{equation}
The group law is \((g,A)(h,B)=(gh,A\circ B)\), and the kernel consists of the deck translations \((\Z^2)^P\).
\end{lemma}

\begin{proof}
A based loop in the first associated bundle in \eqref{eq:finite-associated-bundles} lifts to a path \((h_t,\alpha(t))\) in \(\PGLthree\times T^P\) from \((1,x_0)\) to \((g^{-1},g\cdot x_0)\) for a unique \(g\in G_r\).
By Proposition~\ref{prop:central-reduction}, central reduction amounts to taking the quotient by the classes of loops in \(\PGLthree\) with the tuple fixed.
The resulting class is determined by \(g\) and the homotopy class \([\alpha]\) relative to the endpoints.
When we concatenate two loops, we must apply \(g\) to the second tuple path, which gives the stated multiplication.
The paths with \(g=1\) give the kernel \(\pi_1(T^P,x_0)\).

Choose \(v_0\in q^{-1}(x_0)\), and lift \(\alpha\) to a path \(\widetilde\alpha\) starting at \(v_0\).
Let \(A_\alpha\) be the unique affine lift of the tuple action of \(g\) with \(A_\alpha(v_0)=\widetilde\alpha(1)\).
Each affine lift specifies the endpoint of \(\widetilde\alpha\), and that endpoint determines \([\alpha]\) because \((\R^2)^P\) is simply connected.
Thus \((g,[\alpha])\mapsto(g,A_\alpha)\) is a bijection.
The lift of \(\alpha*(g\cdot\beta)\) is \(\widetilde\alpha*(A_\alpha\circ\widetilde\beta)\), giving \(A_{\alpha*(g\cdot\beta)}=A_\alpha\circ A_\beta\).
A loop whose lift ends at \(v_0+\lambda\) corresponds to the deck translation \(v\mapsto v+\lambda\).
This proves \eqref{eq:affine-lift-extension} and identifies the two descriptions of the kernel.
\end{proof}

For configurations, moving the marked points along a path defines a mapping class of the marked torus.
To recover a splitting from this action, we must also account for the kernel of the point-pushing homomorphism.

\begin{lemma}[Configuration paths and point-pushing]
\label{lem:finite-configuration-paths}
Fix \(x_0\in\Emb(P,T)\).
The reduced multisection extension \(\Pi_{P,G_r}^{\mathrm{ms}}\) is isomorphic to the path group
\begin{equation}\label{eq:finite-configuration-path-group}
\begin{split}
\mathcal A^{\mathrm{ms}}_{r,P}(x_0)=\{(g,[\alpha]):\;&g\in G_r,\quad
\alpha:[0,1]\to\Emb(P,T)\\
&\alpha(0)=x_0,\quad\alpha(1)=g\cdot x_0\}
\end{split}
\end{equation}
Homotopies fix the endpoints, and the group law is
\begin{equation}\label{eq:finite-path-multiplication}
(g,[\alpha])(h,[\beta])
=(gh,[\alpha*(g\cdot\beta)])
\end{equation}
The projection \((g,[\alpha])\mapsto g\) has kernel \(\pi_1(\Emb(P,T),x_0)=PB_P(T)\).
Let $\Mod(T,P)$ denote the mapping class group of the torus with marked set $x_0(P)$.
For each path $\alpha$, choose an ambient isotopy $f_t$ with $f_0=\operatorname{id}$ and $f_t\circ x_0=\alpha(t)$.
These isotopies define a homomorphism
\begin{equation}\label{eq:extended-point-pushing}
\operatorname{Push}_{x_0}:\mathcal A^{\mathrm{ms}}_{r,P}(x_0)\longrightarrow\Mod(T,P),
\qquad(g,[\alpha])\longmapsto[f_1^{-1}\rho_r(g)]
\end{equation}
The mapping class $[f_1^{-1}\rho_r(g)]$ permutes the labels by $g$ and acts on $H_1(T;\Z)$ by $\ell(g)$.
The kernel of the homomorphism is
\begin{equation}\label{eq:point-pushing-diagonal-kernel}
\ker\operatorname{Push}_{x_0}=\Delta_P(\Z^2)
\end{equation}
Here $\Delta_P(v)$ is the braid obtained by translating all points along the loop $t\mapsto tv+\Z^2$.
\end{lemma}

\begin{proof}
As in Lemma~\ref{lem:finite-factor-extension}, a based loop in the second bundle of \eqref{eq:finite-associated-bundles} lifts to a path \((h_t,\alpha(t))\) in \(\PGLthree\times\Emb(P,T)\) from \((1,x_0)\) to \((g^{-1},g\cdot x_0)\) for a unique \(g\in G_r\).
After central reduction (Proposition~\ref{prop:central-reduction}), only \(g\) and the homotopy class \([\alpha]\) relative to the endpoints remain.
Applying \(g\) to the second configuration path gives the product \eqref{eq:finite-path-multiplication}, and the paths with \(g=1\) give the pure braid kernel.

The isotopy extension theorem gives \(f_t\).
At \(t=1\) we have
\begin{equation*}
f_1x_0(p)=\rho_r(g)x_0(g^{-1}p),
\qquad
f_1^{-1}\rho_r(g)x_0(p)=x_0(gp)
\end{equation*}
Thus $f_1^{-1}\rho_r(g)$ preserves the marked set and induces the prescribed label permutation.
Since $f_1$ is isotopic to the identity on $T$, the induced action on homology is $\ell(g)$.
Isotopy extension also shows that the mapping class is independent of the choice of isotopy and of the representative of $[\alpha]$.
For $\alpha*(g\cdot\beta)$ we can choose the ambient isotopy to end at $\rho_r(g)f_1^{\beta}\rho_r(g)^{-1}f_1^{\alpha}$.
Substitution in \eqref{eq:extended-point-pushing} gives the product of the two mapping classes.
Thus $\operatorname{Push}_{x_0}$ is a homomorphism.

If \((g,[\alpha])\in\ker\operatorname{Push}_{x_0}\), then \(\ell(g)=I\) and \(g\) fixes every label.
Thus \(g\in T[3]\), and the free \(T[3]\)-action on \(P\) gives \(g=1\).
Hence \(\ker\operatorname{Push}_{x_0}\subseteq PB_P(T)\).
For the marked torus, the Birman exact sequence \cite[Sections~4.2.3 and~9.1.4]{FarbMargalit} contains the terms
\begin{equation*}
\pi_1\bigl(\operatorname{Homeo}_0(T)\bigr)
\longrightarrow PB_P(T)
\xrightarrow{\operatorname{Push}}\PMod(T,P)
\end{equation*}
Hamstrom's computation gives $\pi_1(\operatorname{Homeo}_0(T))\cong\Z^2$ \cite[Theorem~1.5.2]{Hamstrom}.
For the standard basis $e_1,e_2$ of $\Z^2$, the two generators are represented by the translation loops
\begin{equation*}
t\longmapsto\bigl(x\longmapsto x+te_i\bigr),
\qquad 0\leq t\leq1,\quad i=1,2
\end{equation*}
Indeed, evaluation at any point sends these loops to the basis elements $e_1,e_2$ of $\pi_1(T)$.
Their images in $PB_P(T)$ generate $\Delta_P(\Z^2)$.
Projection to any one strand shows that $\Delta_P$ is injective, and the strand homology map satisfies
\begin{equation*}
\theta_P(\Delta_P(v))=(v)_{p\in P}
\end{equation*}
This proves \eqref{eq:point-pushing-diagonal-kernel}.
\end{proof}

For a common base configuration \(x_0\), the inclusion \(\Emb(P,T)\hookrightarrow T^P\) induces

\[
\mathcal A^{\mathrm{ms}}_{r,P}(x_0)\longrightarrow
\mathcal A^{\mathrm{vir}}_{r,P}(x_0),
\qquad (g,[\alpha])\longmapsto(g,[\alpha])
\]

\noindent In these coordinates, the map is the restriction of \(\Phi_P\) to \(\Pi_{P,G_r}^{\mathrm{ms}}\).
It induces \(\theta_P\) on the kernels.
For a fixed tuple or configuration \(x\), the constant equivariant map defines the splitting \(g\mapsto(g,[\operatorname{const}_x])\) in \(\mathcal A^{\mathrm{vir}}_{r,P}(x)\) or \(\mathcal A^{\mathrm{ms}}_{r,P}(x)\).
Choose a path \(\beta\) from \(x_0\) to \(x\) in the corresponding fiber.
Transporting the splitting to \(x_0\) gives

\[
g\longmapsto\bigl(g,[\beta*(g\cdot\beta)^{-1}]\bigr)
\]

\noindent Its conjugacy class under the fiber group is \(\kappa^{\mathrm{vir}}_{\rho_r}([x])\) or \(\kappa^{\mathrm{ms}}_{\rho_r}([x])\), respectively.

The following proposition reduces the local classification of virtual sections to the path components of the fixed point set.
For multisections, we must show that an equivariant embedding realizes the entire splitting, including the diagonal translations in the kernel of point-pushing.

\begin{proposition}[Local rigidity]\label{prop:local-realization}
Let $r\in\{2,4,6\}$, and let $P$ be a candidate label set, regarded by restriction as a $G_r$-set.
Use the action $\rho_r$ from \eqref{eq:fixed-affine-action}.
\begin{enumerate}[label=\textup{(\alph*)}]
\item The map \(\kappa^{\mathrm{ms}}_{\rho_r}\) is surjective.
Equivalently, every \(G_r\)-equivariant map \(\widetilde{\mathcal{X}}_r\to\Emb(P,T)\) is \(G_r\)-equivariantly homotopic to a constant map.
\item The map \(\kappa^{\mathrm{vir}}_{\rho_r}\) is bijective.
Equivalently, every local virtual-section class has a constant equivariant representative on \(\widetilde{\mathcal{X}}_r\), and two such representatives define the same class exactly when their values lie in the same path component of \((T^P)^{G_r}\).
\end{enumerate}
\end{proposition}

\begin{proof}
For part~(a), choose a splitting $\widetilde s:G_r\to\Pi_{P,G_r}^{\mathrm{ms}}$ representing $\gamma\in\mathcal M_{P,r}$, and identify the extension with $\mathcal A^{\mathrm{ms}}_{r,P}(x_0)$ by Lemma~\ref{lem:finite-configuration-paths}.

\emph{Realizing the action.}
By \eqref{eq:point-pushing-diagonal-kernel}, the composite $\operatorname{Push}_{x_0}\widetilde s$ is injective because $\Delta_P(\Z^2)$ is torsion-free and $G_r$ is finite.
By the Nielsen realization theorem, there is an action $\rho_0$ of $G_r$ on $(T,x_0(P))$ such that $[\rho_0(g)]=\operatorname{Push}_{x_0}(\widetilde s(g))$ for every $g\in G_r$ \cite[Theorem~7.2]{FarbMargalit}.
This action realizes the prescribed permutation of the labels.

Average a smooth metric on the closed torus over the action $\rho_0$ and uniformize the resulting conformal torus.
Use the chosen homology basis to identify the period lattice with $\Z^2$.
The resulting orientation-preserving homeomorphism $h:T\to T$ induces the identity on homology and conjugates $\rho_0$ to an affine action.
Write
\begin{equation*}
\rho_N(g)=h\rho_0(g)h^{-1}\in\operatorname{Aff}^+(T),
\qquad x_N=h\circ x_0
\end{equation*}
The embedding $x_N$ is $\rho_N$-equivariant and the linear part of $\rho_N(g)$ is $\ell(g)$.
Since $h_*=I$, $h$ is isotopic to the identity as a homeomorphism of $T$.
Choose an isotopy $h_t$ from the identity to $h$ and transport the splitting along the path $h_t\circ x_0$ to the path group based at $x_N$.
Conjugation by $h$ identifies $\Mod(T,P)$ with $\Mod(T,x_N(P))$.
Denoting the transported splitting again by $\widetilde s$, we obtain
\begin{equation}\label{eq:action-realization-comparison}
\operatorname{Push}_{x_N}(\widetilde s(g))=[\rho_N(g)]
\quad\text{in }\Mod(T,x_N(P))
\end{equation}
The action defining the path group at $x_N$ is still $\rho_r$.

\emph{Recovering the diagonal translations.}
The two affine actions have the same linear part, so there is a unique $u(g)\in T$ with
\begin{equation*}
\rho_r(g)(x)=\rho_N(g)(x)+u(g),\qquad x\in T
\end{equation*}
Since $x_N$ is $\rho_N$-equivariant, the tuple action of $g$ satisfies $g\cdot x_N=x_N+u(g)$.
Choose a straight path on the torus from \(0\) to \(u(g)\).
Translating \(x_N\) along this path gives a configuration path \(\alpha_u(g)\) from \(x_N\) to \(g\cdot x_N\).
By \eqref{eq:extended-point-pushing} we have

\[
\operatorname{Push}_{x_N}\bigl(g,[\alpha_u(g)]\bigr)
=\bigl[x\mapsto\rho_r(g)(x)-u(g)\bigr]=[\rho_N(g)]
\]

\noindent By \eqref{eq:action-realization-comparison}, the element \(\widetilde s(g)(g,[\alpha_u(g)])^{-1}\) lies in \(\ker\operatorname{Push}_{x_N}\).
Equation~\eqref{eq:point-pushing-diagonal-kernel} identifies it with a unique diagonal translation braid.
Thus a unique homotopy class of paths from \(0\) to \(u(g)\) in \(T\) gives \(\widetilde s(g)\) by translating \(x_N\).
Choose a representative of this class and let $\widetilde u(g)\in\R^2$ be the endpoint of its lift starting at $0$.
By \eqref{eq:finite-path-multiplication} and the multiplicativity of $\widetilde s$, the map $\widetilde u$ is an $\R^2$-valued cocycle lifting $u$
\begin{equation}\label{eq:real-displacement-cocycle}
\widetilde u(g)+\Z^2=u(g),
\qquad
\widetilde u(gk)=\widetilde u(g)+\ell(g)\widetilde u(k)
\end{equation}

\emph{Matching the prescribed affine action.}
Averaging \eqref{eq:real-displacement-cocycle} over $k\in G_r$ gives
\begin{equation*}
b=\frac1{|G_r|}\sum_{k\in G_r}\widetilde u(k),
\qquad \widetilde u(g)=b-\ell(g)b
\end{equation*}
Consequently $x=x_N+(b+\Z^2)$ is $\rho_r$-equivariant.
Translation preserves distinctness, so $x$ is still an embedding.
To check that $x$ represents the original splitting class, put $\beta(t)=x_N+(tb+\Z^2)$.
After transport back to $x_N$, the constant-path splitting at $x$ assigns to $g$ the class of the path
\begin{equation*}
\beta*(g\cdot\beta)^{-1}
\end{equation*}
The corresponding translation path lifts from $0$ to $b-\ell(g)b=\widetilde u(g)$.
By uniqueness, the resulting element of the configuration extension is $\widetilde s(g)$.
Transporting back to $x_0$ gives $\kappa^{\mathrm{ms}}_{\rho_r}([x])=\gamma$ and proves part~(a).

For part~(b), identify \(\Pi_{P,G_r}^{\mathrm{vir}}\) with \(\mathcal A^{\mathrm{vir}}_{r,P}(x_0)\) by Lemma~\ref{lem:finite-factor-extension}.
By \eqref{eq:affine-lift-extension}, a splitting \(s\) representing \(\sigma_r\) defines an affine action \(A_s\) on \((\R^2)^P\) lifting the tuple action.
Averaging any orbit gives a common fixed point $v_0$.
Then $y=v_0+(\Z^2)^P$ is fixed by $G_r$.
For each $g$, the unique affine lift fixing $v_0$ is $A_s(g)$, so $\kappa^{\mathrm{vir}}_{\rho_r}([y])=[s]=\sigma_r$.

For injectivity, consider the nonempty affine subspace

\[
\{v\in(\R^2)^P:A_s(g)v=v\text{ for every }g\in G_r\}
\]

\noindent For any $y\in(T^P)^{G_r}$ and any lift $v\in(\R^2)^P$ of $y$, each $g$ has a unique affine lift fixing $v$.
By uniqueness, these lifts define a splitting $s_v$.
Replacing $v$ by $v+\lambda$ conjugates $s_v$ by $\lambda\in(\Z^2)^P$.
Thus $[s_v]=[s]$ precisely when some lift of $y$ is fixed by $A_s$, so

\[
\{y\in(T^P)^{G_r}:[s_v]=[s]\}
=\{v+(\Z^2)^P:A_s(g)v=v\text{ for every }g\in G_r\}
\]

The right side is the image of the affine subspace above and is therefore path connected.
Thus all fixed tuples representing $[s]$ lie in one path component, proving injectivity.
\end{proof}

\subsection{Affine orbits and degree obstructions}

We count the orbits of the cyclic groups $C_r$ on the quotient of $T$ by $T[3]$.
Put

\[
Q=P/T[3],\qquad \overline T=T/T[3]
\]

Multiplication by $3$ identifies $\overline T$ with $\R^2/\Z^2$.
The $G_r$-actions on $P$ and $T$ induce $C_r$-actions on $Q$ and $\overline T$.

Every $x\in(T^P)^{G_r}$ descends to a $C_r$-equivariant map $\overline x\in(\overline T^{\,Q})^{C_r}$ given by

\[
\overline x(T[3]p)=T[3]x(p)
\]

Since $T[3]$ acts freely on both $P$ and $T$, we have
\begin{equation}\label{eq:quotient-injectivity}
x:P\to T\text{ is injective}
\quad\Longleftrightarrow\quad
\overline x:Q\to\overline T\text{ is injective}
\end{equation}

An orbit of the $C_r$-action on $\overline T$ is called \emph{short} if its length is less than $r$ and \emph{regular} if its length is $r$.
An equivariant injection sends each cycle in $Q$ to an orbit of the same length in $\overline T$ and distinct cycles to distinct orbits.

\begin{lemma}[Affine orbit counts]\label{lem:affine-orbit-counts}
For the fixed affine actions in \eqref{eq:fixed-affine-action}, the numbers of $C_4$-orbits in $\overline T$ of lengths $1$, $2$, and $4$ are
\begin{equation*}
(2,1,\infty)
\end{equation*}
The numbers of $C_6$-orbits of lengths $1$, $2$, $3$, and $6$ are
\begin{equation*}
(1,1,1,\infty)
\end{equation*}
\end{lemma}

\begin{proof}
Write the affine generator as $x\mapsto Ax+t$.
For $A$ of order $4$ or $6$, the map $I-A:\overline T\to\overline T$ is an isogeny.
Choosing a solution of $(I-A)x=t$ as the origin conjugates the generator to $x\mapsto Ax$.
Whenever $A^k$ has no eigenvalue $1$, we have

\[
|\Fix(A^k;\overline T)|=|\det(I-A^k)|
\]

\noindent If $A$ has order $4$, then $A$ fixes two points and $A^2=-I$ fixes four, giving one orbit of length $2$.
If $A$ has order $6$, then $A$ fixes one point, $A^2$ fixes three, and $A^3=-I$ fixes four.
This gives one orbit of length $2$ and one of length $3$.
In both cases there are infinitely many remaining orbits, all of full length.
\end{proof}

The actions of $C_4$ and $C_6$ on $Q$ agree on the involution $-I=A_4^2=A_6^3$ from \eqref{eq:modular-generators}.
We can therefore count its fixed points and transpositions using either action.

Let $P$ be the label set of a degree-$n$ multisection.
Write $n=9d$, so that $|Q|=d$.
Let $f$ and $k$ denote the numbers of fixed points and transpositions of $-I$ on $Q$, respectively.
Thus
\begin{equation}\label{eq:d-f-k}
d=f+2k
\end{equation}

\begin{theorem}[Orbit congruences]\label{thm:orbit-congruences}
Every multisection satisfies

\[
f\in\{0,1,3,4\},\qquad k\equiv0\pmod2,
\qquad k\equiv0\text{ or }1\pmod3
\]

Consequently $d$ satisfies \eqref{eq:residues}.
\end{theorem}

\begin{proof}
By Proposition~\ref{prop:local-realization}\textup{(a)}, the restriction of the multisection to each finite factor has a constant representative given by a $G_r$-equivariant embedding $P\to T$.
By \eqref{eq:quotient-injectivity}, this embedding induces a $C_r$-equivariant injection $Q\to\overline T$.
Lemma~\ref{lem:affine-orbit-counts} therefore bounds the number of short cycles of each length in $Q$.

On each $C_4$-orbit of length $4$, the involution $-I$ acts by two transpositions.
It fixes the orbits of lengths $1$ and $2$ pointwise.
Hence $k$ is even.

The $C_6$-action has at most one orbit of each length $1$, $2$, and $3$.
The involution $-I$ fixes the orbits of lengths $1$ and $3$ pointwise and acts by one transposition on each orbit of length $2$ and by three on each regular orbit.
Let $\varepsilon_i\in\{0,1\}$ count the orbits of length $i$ for $i=1,2,3$, and let $\ell$ count the regular orbits.
Then

\[
f=\varepsilon_1+3\varepsilon_3\in\{0,1,3,4\},
\qquad k=\varepsilon_2+3\ell
\]

Combining the two congruences gives $k\equiv0$ or $4$ modulo $6$.
Equation~\eqref{eq:d-f-k} now yields

\[
d\pmod {12}\in
\{0,1,3,4\}+\{0,8\}
=\{0,1,3,4,8,9,11\}
\]

\end{proof}

\begin{lemma}[Degrees of classical torsion multisections]
\label{lem:classical-torsion-degrees}
A classical torsion multisection of positive degree $n$ exists if and only if $n=9d$ with $d$ satisfying \eqref{eq:residues}.
\end{lemma}

\begin{proof}
The normalized degree $d=n/9$ of a classical torsion multisection is a sum of $J_2(m)$ over distinct positive integers $m$.
We have $J_2(1)=1$, $J_2(2)=3$, $J_2(3)=8$, and $12\mid J_2(m)$ for $m\geq4$.
Indeed, if a prime $p\geq5$ divides $m$, then $p^2-1$ divides $J_2(m)$ and is divisible by $12$.
For $m$ with no such prime divisor, the divisibility follows from multiplicativity and $J_2(p^a)=p^{2a-2}(p^2-1)$ for $p=2,3$.
Thus every such sum has one of the residues in \eqref{eq:residues}.
Conversely, for every integer $t\geq0$ we have

\[
\frac{J_2(2^{t+2})}{12}=2^{2t},
\qquad
\frac{J_2(3\cdot2^{t+1})}{12}=2^{2t+1}
\]

The binary expansion of $k\geq0$ therefore expresses $12k$ as a sum of $J_2(m)$ over distinct indices $m\geq4$.
Adding the sum of a subset of $\{J_2(1),J_2(2),J_2(3)\}=\{1,3,8\}$ gives every positive integer in the residue classes of \eqref{eq:residues}.
\end{proof}

Together with Theorem~\ref{thm:orbit-congruences}, this proves Theorem~\ref{thm:admissible-degrees}\textup{(i)}.

\section{Cover types, virtual-section classes, and multisection classes}\label{sec:splittings}

A connected candidate cover is determined by a finite-index subgroup $\Gamma\le\SLtwoZ$ and a class in $H^1(\Gamma;T[3])$.
On each such cover the homotopy classes of virtual sections form a torsor for $H^1(\Gamma;\Z^2)$.
When a virtual-section class admits a multisection lift, nonabelian cohomology parametrizes all its lifts.
Section~\ref{sec:realization} determines which classes admit lifts.

\subsection{Splittings and the classification of covers}

\begin{proposition}[Splittings and first cohomology]
\label{prop:splitting-cohomology}
Consider a group extension
\begin{equation*}
1\longrightarrow N\longrightarrow E\xrightarrow{q}J\longrightarrow1
\end{equation*}
\begin{enumerate}[label=\textup{(\alph*)}]
\item Fix a splitting $s_0\in\operatorname{Spl}(q)$.
Write $N_{s_0}$ for $N$ with the $J$-action $g\cdot n=s_0(g)ns_0(g)^{-1}$.
The pointed nonabelian cohomology set $H^1(J;N_{s_0})$ consists of equivalence classes of maps $u:J\to N$ satisfying
\begin{equation}\label{eq:nonabelian-one-cocycle}
u(gh)=u(g)\bigl(g\cdot u(h)\bigr)
\end{equation}
Two such maps are equivalent if
\begin{equation}\label{eq:nonabelian-coboundary}
u'(g)=k\,u(g)\bigl(g\cdot k^{-1}\bigr)
\qquad\text{for some }k\in N
\end{equation}
There is a bijection
\begin{equation*}
H^1(J;N_{s_0})\xrightarrow{\sim}
N\backslash\operatorname{Spl}(q),
\qquad [u]\longmapsto[g\mapsto u(g)s_0(g)]
\end{equation*}
Here $N$ acts on splittings by conjugation.
\item If $N$ is abelian, conjugation in $E$ defines a $J$-module structure on $N$ without any choice of splitting.
The extension splits if and only if its class $e(E)\in H^2(J;N)$ vanishes.
In that case, $H^1(J;N)$ acts freely and transitively on $N\backslash\operatorname{Spl}(q)$.
Choosing a splitting $s_0$ identifies this torsor with $H^1(J;N)$.
\end{enumerate}
\end{proposition}

\begin{proof}
Every section of $q$ has a unique expression $g\mapsto u(g)s_0(g)$ once a splitting $s_0$ is fixed.
It is a homomorphism exactly when $u$ satisfies \eqref{eq:nonabelian-one-cocycle}.
Conjugation by $k\in N$ gives \eqref{eq:nonabelian-coboundary}.

For abelian $N$, a set-theoretic section of $q$ determines a factor set in $Z^2(J;N)$ representing $e(E)$ \cite{Brown}.
Changing the section changes the factor set by a coboundary, so one can make it zero exactly when $e(E)=0$.
When the extension splits, two splittings differ by a $1$-cocycle, and they are conjugate under $N$ exactly when this cocycle is a coboundary.
\end{proof}

If $s_1(g)=v(g)s_0(g)$ is another splitting, the two actions satisfy $g\cdot_1n=v(g)(g\cdot_0n)v(g)^{-1}$.
Pointwise multiplication by $v$ identifies the two cohomology sets

\[
H^1(J;N_{s_1})\longrightarrow H^1(J;N_{s_0}),
\qquad [w]\longmapsto[wv]
\]

For a candidate label set $P$, put $Q=P/T[3]$, so $|P|=9|Q|$.
Fix an $\SLtwoZ$-orbit in $Q$ and a point in that orbit with stabilizer $\Gamma$.
The orbit is isomorphic to $\SLtwoZ/\Gamma$, and $\Gamma$ has finite index.
Since $T[3]$ acts freely on $P$, the stabilizer of a label above the chosen point projects isomorphically onto $\Gamma$.
It therefore defines a splitting of $T[3]\rtimes\Gamma\to\Gamma$.
By Proposition~\ref{prop:splitting-cohomology}, the splittings up to conjugation by $T[3]$ correspond to classes
\begin{equation}\label{eq:cover-h1-class}
\xi\in H^1(\Gamma;T[3])
\end{equation}
Choose a cocycle $c$ representing $\xi$, so that
\begin{equation*}
c:\Gamma\longrightarrow T[3],
\qquad c(gh)=c(g)+g c(h)
\end{equation*}
The corresponding stabilizer is the graph subgroup
\begin{equation}\label{eq:graph-subgroup}
H(\Gamma,c)=\{(c(g),g):g\in \Gamma\}\le G
\end{equation}
The transitive label set and its connected cover are
\begin{equation}\label{eq:graph-cover}
P(\Gamma,c)=G/H(\Gamma,c),\qquad
\mathcal{Y}(\Gamma,c)=\mathcal{Y}_{P(\Gamma,c)}\longrightarrow \mathcal{X}
\end{equation}
The degree of this cover is
\begin{equation*}
|P(\Gamma,c)|=9[\SLtwoZ:\Gamma]
\end{equation*}

Each $s\in\SLtwoZ$ induces the map

\[
s_*:H^1(\Gamma;T[3])\longrightarrow H^1(s\Gamma s^{-1};T[3]),
\qquad
[c]\longmapsto[h\mapsto s c(s^{-1}hs)]
\]

Conjugating $H(\Gamma,c)$ by $(t_0,s)\in G$ adds the coboundary $h\mapsto t_0-h t_0$ to this representative of $s_*\xi$.
Thus the isomorphism classes of connected candidate covers correspond to the orbits of pairs $(\Gamma,\xi)$ under $s\cdot(\Gamma,\xi)=(s\Gamma s^{-1},s_*\xi)$.

We identify pairs of residues modulo $3$ with $3$-torsion points of $T$ by

\[
\Z^2/3\Z^2\cong T[3],
\qquad [v]\longmapsto v/3+\Z^2\in T
\]

\begin{lemma}[Fundamental group extension over a connected cover]
\label{lem:graph-point-extension}
Over $\mathcal{Y}(\Gamma,c)$, the reduced fundamental group extension of the universal family is the restriction of \eqref{eq:ambient-point-extension} to $H(\Gamma,c)$.
Identifying $H(\Gamma,c)$ with $\Gamma$ gives
\begin{equation}\label{eq:virtual-extension}
\begin{gathered}
1\longrightarrow\Z^2\longrightarrow\widetilde H_c
\longrightarrow\Gamma\longrightarrow1\\
\widetilde H_c=
\{(v,g)\in(\tfrac13\Z^2)\rtimes\Gamma:
v+\Z^2=c(g)\}
\end{gathered}
\end{equation}
\end{lemma}

\begin{proof}
The fundamental group of the total space over $\mathcal{Y}(\Gamma,c)$ is the inverse image of $\pi_1(\mathcal{Y}(\Gamma,c))$ under $\pi_*:\pi_1(\mathcal C)\to\pi_1(\mathcal{X})$.
The covering projection identifies the central subgroups of order $3$ generated by the lifts of $\zeta$.
After central reduction, Lemma~\ref{lem:ambient-point-extension} identifies the inverse image with $q^{-1}(H(\Gamma,c))=\widetilde H_c$.
\end{proof}

\subsection{Virtual-section torsors}

Fix a connected candidate cover $\mathcal{Y}(\Gamma,c)\to\mathcal{X}$ and write $\xi=[c]\in H^1(\Gamma;T[3])$.
Lemma~\ref{lem:graph-point-extension} and Proposition~\ref{prop:section-splitting} identify homotopy classes of virtual sections on this cover with $\Z^2$-conjugacy classes of splittings of \eqref{eq:virtual-extension}.
A splitting amounts to a $\tfrac13\Z^2$-valued cocycle lifting $c$ under the quotient map in the exact sequence
\begin{equation}\label{eq:one-third-lattice-sequence}
0\longrightarrow\Z^2\longrightarrow\tfrac13\Z^2
\longrightarrow T[3]\longrightarrow0
\end{equation}

\begin{theorem}[Virtual sections on a connected cover]
\label{thm:integral-lifting}
Let $\partial:H^1(\Gamma;T[3])\to H^2(\Gamma;\Z^2)$ be the connecting homomorphism for \eqref{eq:one-third-lattice-sequence}.
The class of the extension \eqref{eq:virtual-extension} is $\partial\xi$, which vanishes for every finite-index subgroup $\Gamma\le\SLtwoZ$.
Thus every connected candidate cover $\mathcal{Y}(\Gamma,c)\to\mathcal{X}$ in \eqref{eq:graph-cover} admits a virtual section.
The homotopy classes of virtual sections on this fixed cover form the $H^1(\Gamma;\Z^2)$-torsor
\begin{equation}\label{eq:virtual-cohomology-torsor}
\mathcal V(\Gamma,\xi):=
\Z^2\backslash\operatorname{Spl}(\widetilde H_c\twoheadrightarrow \Gamma)
\end{equation}
For fixed $\Gamma$, the isomorphism class of this torsor depends only on $\xi$.
Section~\ref{sec:realization} describes the action of cover automorphisms on it.
\end{theorem}

\begin{proof}
Choose a lift $\widetilde c(g)\in\tfrac13\Z^2$ of each $c(g)$.
Both $\partial\xi$ and the extension class of \eqref{eq:virtual-extension} are represented by the $2$-cocycle

\[
\widetilde c(g)+g\widetilde c(h)-\widetilde c(gh)\in\Z^2
\]

Suppose first that $-I\in\Gamma$.
The central subgroup $\langle-I\rangle$ acts by $-1$ on $T[3]$, so it has no nonzero invariants.
Its higher cohomology with these coefficients also vanishes, since multiplication by $2$ is invertible on $T[3]$.
The spectral sequence for $1\to\langle-I\rangle\to\Gamma\to\Gamma/\langle-I\rangle\to1$ gives $H^*(\Gamma;T[3])=0$.
In particular, $\xi=0$.

If $-I\notin\Gamma$, projection embeds $\Gamma$ in $\operatorname{PSL}_2(\Z)\cong C_2*C_3$.
By the Kurosh subgroup theorem, $\Gamma$ is a free product of a free group and conjugates of subgroups of $C_2$ and $C_3$.
A $C_2$ factor cannot occur, since any lift of its generator to $\SLtwoZ$ has square $-I$.
Thus
\begin{equation*}
\Gamma\cong F_r*\mathop{*}_{i=1}^{t}C_3
\end{equation*}
Free groups have cohomological dimension at most $1$.
Each $C_3$ factor fixes no nonzero vector in $\Z^2$, so $H^2(C_3;\Z^2)=0$.
The cohomology formula for free products gives $H^2(\Gamma;\Z^2)=0$ \cite{Brown}.
Hence $\partial\xi=0$ in both cases.

Proposition~\ref{prop:splitting-cohomology}(b) now gives the torsor structure in \eqref{eq:virtual-cohomology-torsor}.
Replacing $c$ by a cohomologous cocycle conjugates $\widetilde H_c$ by a lift of a translation in $T[3]$ and hence gives an isomorphic torsor.
\end{proof}

For a short orbit we need the corresponding torsor on its stabilizer.
For any subgroup $J\le\SLtwoZ$ and class $\eta\in H^1(J;T[3])$ with $\partial\eta=0$, choose a representative $c_J$.
Using the extension defined as in \eqref{eq:virtual-extension}, set
\begin{equation*}
\mathcal V(J,\eta)=
\Z^2\backslash\operatorname{Spl}(\widetilde H_{c_J}\twoheadrightarrow J)
\end{equation*}
By Proposition~\ref{prop:splitting-cohomology}, this is an $H^1(J;\Z^2)$-torsor whose isomorphism class is independent of $c_J$.
For $J\le\Gamma$, any splitting over $\Gamma$ restricts to a splitting over $J$, so $\mathcal V(J,\xi|_J)$ is nonempty.

Every splitting of \eqref{eq:virtual-extension} has the form
\begin{equation*}
g\longmapsto\bigl(b(g)/3,g\bigr),
\qquad
b(gh)=b(g)+g b(h),\quad b(g)\bmod3=c(g)
\end{equation*}
Fix one such cocycle $b_0$.
Every other choice has the form $b=b_0+3z$ for an integral cocycle $z$.
Conjugating the splitting by $u\in\Z^2$ adds the coboundary $g\mapsto u-gu$ to $z$.
The resulting coordinate $[z]=[(b-b_0)/3]\in H^1(\Gamma;\Z^2)$ retains any $3$-torsion in this group.

On a disconnected cover we can choose a virtual section independently on each component.
Write the orbit decomposition of $P$ as
\begin{equation}\label{eq:label-orbit-decomposition}
P\cong\coprod_iG/H_i,
\qquad H_i=H(\Gamma_i,c_i),\qquad \xi_i=[c_i]
\end{equation}
The modular projection $\ell$ defines the action of $G$ on $(\Z^2)^P$ by
\begin{equation*}
(\gamma\cdot v)_p=\ell(\gamma)v_{\gamma^{-1}p}
\end{equation*}
There is an isomorphism of $G$-modules
\begin{equation*}
(\Z^2)^P\cong
\prod_i\operatorname{Coind}_{H_i}^{G}(\Z^2)
\end{equation*}
For every $q\ge0$, Shapiro's lemma \cite{Brown} gives
\begin{equation}\label{eq:explicit-shapiro}
H^q\bigl(G;(\Z^2)^P\bigr)
\xrightarrow{\sim}
\prod_i H^q(H_i;\Z^2)
\xrightarrow{\sim}
\prod_i H^q(\Gamma_i;\Z^2)
\end{equation}
The second map uses the isomorphism $\ell|_{H_i}:H_i\to\Gamma_i$, through which $H_i$ acts on homology.
In degree $1$, take $H_i\in G/H_i$ as base coset.
The $i$th component of the first map sends a class represented by $f:G\to(\Z^2)^P$ to
\begin{equation}\label{eq:shapiro-evaluation}
\left[h\longmapsto f(h)_{H_i}\right]
\in H^1(H_i;\Z^2)
\end{equation}
Repeated isomorphic components contribute repeated factors in \eqref{eq:explicit-shapiro}.

Recall that $\mathcal V_P$ is the set of homotopy classes of virtual sections on the fixed cover $\mathcal{Y}_P\to\mathcal{X}$.
Evaluating at the chosen label of each orbit gives the extension \eqref{eq:virtual-extension} for that component.
Thus \eqref{eq:explicit-shapiro} in degree $2$ sends the extension class of the virtual-section bundle to $(\partial\xi_i)_i$, which vanishes by Theorem~\ref{thm:integral-lifting}.
By the section--splitting correspondence, Proposition~\ref{prop:splitting-cohomology}(b), and \eqref{eq:explicit-shapiro} in degree $1$, we obtain
\begin{equation}\label{eq:virtual-cohomology-parameter}
\mathcal V_P\ \text{is a torsor for}\quad
H^1\bigl(G;(\Z^2)^P\bigr)
\cong\prod_iH^1(\Gamma_i;\Z^2)
\end{equation}
With the chosen labels, restriction to the components gives an isomorphism of torsors
\begin{equation}\label{eq:component-torsor-product}
\mathcal V_P\cong\prod_i\mathcal V(\Gamma_i,\xi_i)
\end{equation}
Each $\Gamma_i$ has finite index in $\SLtwoZ$ and therefore fixes no nonzero vector in $\Z^2$.
Taking $q=0$ in \eqref{eq:explicit-shapiro} gives
\begin{equation}\label{eq:product-invariants-vanish}
\bigl((\Z^2)^P\bigr)^G
\cong\prod_i(\Z^2)^{\Gamma_i}=0
\end{equation}
Thus $(\Z^2)^P$ acts freely by conjugation on the splittings of the virtual-section extension.

\subsection{Integral cohomology groups}

The torsion in $H^1(\Gamma;\Z^2)$ affects which virtual sections can be realized on the finite factors.
We compute this group for finite-index subgroups $\Gamma\le\SLtwoZ$ and specialize to the classical strata.
For $\Sigma_m$, the $T[3]$-orbits of labels correspond to primitive vectors in $(\Z/m)^2$ \cite[Lemma~6.1]{BanerjeeChen}.
The stabilizer of $(1,0)$ is
\begin{equation}\label{eq:gamma1-definition}
\Gamma_1(m)=
\left\{g\in\SLtwoZ:
g\equiv\begin{pmatrix}1&*\\0&1\end{pmatrix}\pmod m\right\}
\end{equation}

\begin{lemma}[Virtual-section cohomology groups]
Let $\Gamma\leq\SLtwoZ$ be a finite-index subgroup.
If $-I\in \Gamma$, then
\begin{equation}\label{eq:h1-minus-I}
H^1(\Gamma;\Z^2)\cong
H^0\bigl(\Gamma/\langle-I\rangle;\Z^2/2\Z^2\bigr)
\end{equation}
If $-I\notin\Gamma$ and $\Gamma\cong F_r*(*_{i=1}^t C_3)$, there is a noncanonical isomorphism
\begin{equation}\label{eq:h1-free-product}
H^1(\Gamma;\Z^2)\cong
\Z^{[\SLtwoZ:\Gamma]/6+2t/3}
\oplus(\mathbb Q^2/\Z^2)^\Gamma
\end{equation}
For the subgroups in \eqref{eq:gamma1-definition}, this gives
\begin{align*}
H^1(\SLtwoZ;\Z^2)&=0,&
H^1(\Gamma_1(2);\Z^2)&\cong C_2\notag\\
H^1(\Gamma_1(3);\Z^2)&\cong\Z^2\oplus C_3,&
H^1(\Gamma_1(m);\Z^2)&\cong
\Z^{J_2(m)/6}\oplus C_m\quad(m\ge4)
\end{align*}
\end{lemma}

\begin{proof}
If $-I\in\Gamma$, then

\[
(\Z^2)^{\langle-I\rangle}=0,
\qquad H^1(\langle-I\rangle;\Z^2)=\Z^2/2\Z^2
\]

Both outer terms of the inflation--restriction sequence vanish because the invariant module is zero.
Restriction therefore identifies $H^1(\Gamma;\Z^2)$ with the $\Gamma/\langle-I\rangle$-invariants of $\Z^2/2\Z^2$, proving \eqref{eq:h1-minus-I}.

Suppose now that $-I\notin\Gamma$ and put $d=[\SLtwoZ:\Gamma]$.
A $\mathbb Q^2$-valued cocycle on $\Gamma\cong F_r*(*_{i=1}^t C_3)$ is determined by its values on the $r$ free generators and the $t$ generators of order $3$.
For each generator $A$ of order $3$, the identity $I+A+A^2=0$ ensures that the relation $A^3=I$ imposes no condition on the cocycle value.
Consequently
\begin{equation*}
\dim_{\mathbb Q}Z^1(\Gamma;\mathbb Q^2)=2r+2t
\end{equation*}
Since $\Gamma$ fixes no nonzero vector in $\mathbb Q^2$, the coboundary map $\mathbb Q^2\to Z^1(\Gamma;\mathbb Q^2)$ is injective.
Hence $\dim_{\mathbb Q}B^1(\Gamma;\mathbb Q^2)=2$, and we obtain
\begin{equation}\label{eq:h1-rank-first-form}
\operatorname{rank}_{\Z}H^1(\Gamma;\Z^2)=2r+2t-2
\end{equation}
Computing the Euler characteristic from the index and from the free product decomposition \cite{Brown} gives
\begin{equation}\label{eq:subgroup-euler-characteristic}
\chi(\Gamma)=d\,\chi(\SLtwoZ)=-\frac d{12}
=1-r-\frac{2t}{3}
\end{equation}
Combining \eqref{eq:h1-rank-first-form} and \eqref{eq:subgroup-euler-characteristic} gives
\begin{equation}\label{eq:h1-rank-explicit}
2r+2t-2=\frac d6+\frac{2t}{3}
\end{equation}
The cohomology sequence of $0\to\Z^2\to\mathbb Q^2\to\mathbb Q^2/\Z^2\to0$ contains the exact segment

\[
0\longrightarrow(\mathbb Q^2/\Z^2)^\Gamma
\longrightarrow H^1(\Gamma;\Z^2)
\longrightarrow H^1(\Gamma;\mathbb Q^2)
\]

Since $\Gamma$ is finitely presented, computing cocycles and coboundaries involves only finitely many generators and relations.
Tensoring with $\mathbb Q$ is exact, so the last map is rationalization.
Its kernel is therefore the torsion subgroup of $H^1(\Gamma;\Z^2)$.
The structure theorem for finitely generated abelian groups gives the noncanonical splitting in \eqref{eq:h1-free-product}.

For the classical strata, $[\SLtwoZ:\Gamma_1(m)]=J_2(m)$.
When $m=1$, the mod-$2$ image $\operatorname{SL}_2(\mathbb F_2)$ fixes no nonzero vector in $(\Z/2)^2$.
Thus $H^1(\SLtwoZ;\Z^2)=0$, in agreement with \cite{CallegaroCohenSalvetti}.
When $m=2$, the mod-$2$ image fixes precisely the line generated by $(1,0)$, giving $C_2$.
For $m=3$, we have $\Gamma_1(3)\cong F_1*C_3$ and $d=J_2(3)=8$, so \eqref{eq:h1-rank-explicit} gives rank $2$.
For $m\ge4$, the group $\Gamma_1(m)$ is torsion-free, so $t=0$ and \eqref{eq:h1-rank-explicit} gives rank $J_2(m)/6$.
For all $m\ge3$, the fixed subgroup of $\mathbb Q^2/\Z^2$ is generated by $(1/m,0)$ and is isomorphic to $C_m$.
\end{proof}

\subsection{From virtual-section classes to multisection classes}
\label{sec:collisions}

For a candidate label set $P$, the map $\Phi_P$ in \eqref{eq:labeled-extension-diagram} restricts on the fiber group to the strand homology map $\theta_P$ with kernel $K_P$.
On splitting classes it induces the forgetful map
\begin{equation}\label{eq:multisection-to-virtual-classes}
\overline\Phi_P:\mathcal M_P\longrightarrow\mathcal V_P
\end{equation}
For $\sigma\in\mathcal V_P$, the set of multisection classes lifting $\sigma$ is
\begin{equation}\label{eq:Lift-definition}
\operatorname{Lift}_P(\sigma)=\overline\Phi_P^{-1}(\sigma)
\end{equation}
Choose a splitting $s:G\to\Pi_P^{\mathrm{vir}}$ representing $\sigma$ and form the pullback
\begin{equation*}
E_s=
\{(g,e)\in G\times\Pi_P^{\mathrm{ms}}:
s(g)=\Phi_P(e)\}
\end{equation*}
Projection to the first coordinate gives
\begin{equation}\label{eq:collision-extension}
1\longrightarrow K_P\longrightarrow E_s
\longrightarrow G\longrightarrow1
\end{equation}

\begin{theorem}[Lifting virtual sections to multisections]\label{thm:collision}
Let $\sigma\in\mathcal V_P$ and choose any splitting $s$ representing $\sigma$.
Then $\operatorname{Lift}_P(\sigma)$ is nonempty if and only if the extension \eqref{eq:collision-extension} splits.
If $\widetilde s_0:G\to\Pi_P^{\mathrm{ms}}$ is a splitting with $\Phi_P\circ\widetilde s_0=s$, let $G$ act on $K_P$ by $g\cdot k=\widetilde s_0(g)k\widetilde s_0(g)^{-1}$.
For this action there is a bijection
\begin{equation}\label{eq:nonabelian-lift-fiber}
\operatorname{Lift}_P(\sigma)
\cong
H^1(G;K_{P,\widetilde s_0})
\end{equation}
Here $H^1$ denotes nonabelian cohomology as in Proposition~\ref{prop:splitting-cohomology}.
\end{theorem}

\begin{proof}
By definition of $E_s$, splittings of $E_s\twoheadrightarrow G$ correspond to splittings $\widetilde s:G\to\Pi_P^{\mathrm{ms}}$ satisfying $\Phi_P\circ\widetilde s=s$.
If $\widetilde s$ represents a class in $\operatorname{Lift}_P(\sigma)$, then $\Phi_P\circ\widetilde s$ is conjugate to $s$ by an element of $(\Z^2)^P$.
Since $\theta_P$ is surjective, we can lift this conjugating element to $PB_P(T)$ and obtain a representative mapping to $s$.
If $\beta\in PB_P(T)$ conjugates two such representatives, then $\theta_P(\beta)$ stabilizes $s$.
By \eqref{eq:product-invariants-vanish}, this forces $\theta_P(\beta)=0$, so $\beta\in K_P$.
Thus
\begin{equation*}
\operatorname{Lift}_P(\sigma)
\cong K_P\backslash\operatorname{Spl}(E_s\twoheadrightarrow G)
\end{equation*}
This proves the equivalence for every choice of $s$.
Proposition~\ref{prop:splitting-cohomology}(a), applied with reference splitting $\widetilde s_0$, gives \eqref{eq:nonabelian-lift-fiber}.
\end{proof}

\section{Local-to-global realization and classification}
\label{sec:realization}

Since $G=G_4*_{G_2}G_6$, a lift in Theorem~\ref{thm:collision} amounts to a pair of local lifts that agree on $G_2$.
On each factor, the virtual-section class determines the images of the short orbits, while the regular orbits can move freely.
We show that whenever both local lifts exist, we can choose them to agree on $G_2$.
A double coset space parametrizes the resulting global lifts.

\subsection{Fixed points and the finite-factor criterion}
Fix a candidate label set $P$, its quotient $Q=P/T[3]$, and a class $\sigma\in\mathcal V_P$.
For $r\in\{2,4,6\}$, Proposition~\ref{prop:local-realization}(b) identifies $\sigma|_{G_r}$ with a component of $(T^P)^{G_r}$, namely

\[
\mathcal E_r(\sigma)=
\{x\in(T^P)^{G_r}:
\kappa^{\mathrm{vir}}_{\rho_r}([x])=\sigma|_{G_r}\}
\]

For $r\in\{4,6\}$, passing to the quotient by $T[3]$ gives the set
\begin{equation}\label{eq:local-product-component}
\mathcal F_r(\sigma)=
\{\overline x:x\in\mathcal E_r(\sigma)\}
\subset(\overline T^{\,Q})^{C_r}
\end{equation}

Choose a representative $q_D$ of each $C_r$-orbit $D\subset Q$.
Evaluation at these representatives gives
\begin{equation*}
(\overline T^{\,Q})^{C_r}
\cong
\prod_{D\in Q/C_r}
\Fix\bigl(A_r^{|D|};\overline T\bigr)
\end{equation*}
If $|D|<r$, the corresponding fixed point set is finite, so the projection of $\mathcal F_r(\sigma)$ to this factor is a single point $x_{\sigma,D}$.
If $|D|=r$, a lift of $q_D$ in $P$ has trivial $G_r$-stabilizer, so its coordinate in $\mathcal E_r(\sigma)$ varies freely in $T$.
These coordinates vary independently, and each ranges over all of $\overline T$ after passage to the quotient.
Thus
\begin{equation}\label{eq:class-component-factors}
\mathcal F_r(\sigma)\cong
\prod_{\substack{D\in Q/C_r\\ |D|<r}}\{x_{\sigma,D}\}
\times
\prod_{\substack{D\in Q/C_r\\ |D|=r}}\overline T
\end{equation}
For each short orbit $D$, the restriction $\sigma|_{G_r}$ prescribes the affine orbit
\begin{equation}\label{eq:short-orbit-assignment}
\omega_{r,\sigma}(D)=C_r x_{\sigma,D}\subset\overline T
\end{equation}
To compute $x_{\sigma,D}$, we restrict the virtual-section class to the stabilizer of a label above $q_D$.

Fix $r\in\{4,6\}$ and a short $C_r$-orbit $D\subset Q$.
Choose $p_D\in P$ above $q_D$ as the reference label in its $G$-orbit.
Write $H_i=\Stab_G(p_D)=H(\Gamma_i,c_i)$ and $\xi_i=[c_i]$.
Under the identification $Gp_D\cong G/H_i$, let $\sigma_i\in\mathcal V(\Gamma_i,\xi_i)$ be the corresponding factor of $\sigma$ in \eqref{eq:component-torsor-product}.

Put $h_D=A_r^{|D|}$ and $J_D=\langle h_D\rangle=\Stab_{C_r}(q_D)$.
Since $h_D$ fixes $q_D$ and $T[3]$ acts freely on $P$, there is a unique $\widehat h_D\in G_r$ with $\ell(\widehat h_D)=h_D$ and $\widehat h_Dp_D=p_D$.
Thus $G_r\cap H_i=\langle\widehat h_D\rangle$, $J_D\le\Gamma_i$, and $\widehat h_D=(c_i(h_D),h_D)$.
Write
\begin{equation*}
F_D=\Fix\bigl(\rho_r(\widehat h_D);T\bigr),
\qquad
q_3:T\longrightarrow\overline T=T/T[3]
\end{equation*}

\begin{lemma}[Cohomology and fixed points]\label{lem:short-orbit-evaluation}
Let $s$ be a splitting of \eqref{eq:virtual-extension} over $J_D$ representing $\beta\in\mathcal V(J_D,\xi_i|_{J_D})$, and write $s(h_D)=(v_D,h_D)$.
Define
\begin{equation}\label{eq:short-orbit-evaluation-formula}
\operatorname{ev}_D(\beta)
=(I-h_D)^{-1}v_D+\Z^2
\end{equation}
This formula gives a bijection
\begin{equation*}
\operatorname{ev}_D:
\mathcal V(J_D,\xi_i|_{J_D})
\xrightarrow{\ \sim\ }F_D
\end{equation*}
For $u\in T^{J_D}$, choose any lift $\widetilde u\in\R^2$.
The connecting homomorphism is
\begin{equation}\label{eq:short-orbit-connecting-map}
\begin{split}
\delta_D:T^{J_D}&\longrightarrow H^1(J_D;\Z^2)\\
u&\longmapsto
\bigl[g\longmapsto g\widetilde u-\widetilde u\bigr]
\end{split}
\end{equation}
This map is an isomorphism, and the torsor action satisfies
\begin{equation}\label{eq:short-orbit-equivariance}
\operatorname{ev}_D(\beta+\nu)
=\operatorname{ev}_D(\beta)-\delta_D^{-1}(\nu)
\qquad\bigl(\nu\in H^1(J_D;\Z^2)\bigr)
\end{equation}
The coordinate in \eqref{eq:class-component-factors} is
\begin{equation}\label{eq:selected-fixed-point}
x_{\sigma,D}=q_3\!\left(
\operatorname{ev}_D(\sigma_i|_{J_D})\right)
\end{equation}
\end{lemma}

\begin{proof}
Since $D$ is short, $J_D$ is nontrivial and $h_D$ has no eigenvalue $1$ on $\R^2$.
Hence $I-h_D$ is invertible on $\R^2$ and surjective on $T$, so $F_D$ is nonempty.
The affine lift $z\mapsto v_D+h_D z$ has the unique fixed point
\begin{equation*}
\widetilde y=(I-h_D)^{-1}v_D
\end{equation*}
Its image $y\in T$ lies in $F_D$.
Conjugating $s$ by an integral translation $\lambda\in\Z^2$ changes $v_D$ to $v_D+(I-h_D)\lambda$ and $\widetilde y$ to $\widetilde y+\lambda$.
Hence \eqref{eq:short-orbit-evaluation-formula} depends only on the splitting class.

Conversely, let $y\in F_D$ and choose a lift $\widetilde y\in\R^2$.
Since $\widehat h_D$ generates the graph subgroup over $J_D$, every element of this subgroup fixes $y$.
Thus
\begin{equation*}
(I-g)\widetilde y+\Z^2=c_i(g)
\qquad(g\in J_D)
\end{equation*}
For each $g\in J_D$, the unique affine lift of $(c_i(g),g)$ fixing $\widetilde y$ therefore belongs to the restricted extension and has the form
\begin{equation*}
s_y(g)=\bigl((I-g)\widetilde y,g\bigr)
\end{equation*}
These lifts form a splitting because
\begin{equation*}
(I-gh)\widetilde y
=(I-g)\widetilde y+g(I-h)\widetilde y
\end{equation*}
Changing $\widetilde y$ by an integral vector conjugates $s_y$ by the corresponding translation.
The map $y\mapsto[s_y]$ is inverse to $\operatorname{ev}_D$.

The group $J_D$ fixes no nonzero vector in $\R^2$, and averaging gives $H^1(J_D;\R^2)=0$.
Consider the coefficient sequence
\begin{equation*}
0\longrightarrow\Z^2\longrightarrow\R^2
\longrightarrow T\longrightarrow0
\end{equation*}
The long exact sequence in cohomology now shows that \eqref{eq:short-orbit-connecting-map} is an isomorphism.
If an integral cocycle $z$ represents $\nu$, adding $\nu$ to $\beta$ replaces $v_D$ by $v_D+z(h_D)$.
The fixed point therefore moves by
\begin{equation*}
u=(I-h_D)^{-1}z(h_D)+\Z^2\in T^{J_D}
\end{equation*}
For this lift of $u$, the cocycle in \eqref{eq:short-orbit-connecting-map} takes the value $-z(h_D)$ at the generator $h_D$.
Thus $\delta_D(u)=-\nu$, which proves \eqref{eq:short-orbit-equivariance}.

Finally, let $x\in\mathcal E_r(\sigma)$.
Restrict the splitting associated to $x$ to $G_r\cap H_i$ and evaluate at $p_D$.
By \eqref{eq:shapiro-evaluation} and Lemma~\ref{lem:finite-factor-extension}, the resulting splitting represents $\sigma_i|_{J_D}$.
Its affine lifts fix a lift of $x(p_D)$, so $\operatorname{ev}_D(\sigma_i|_{J_D})=x(p_D)$.
Applying $q_3$ gives \eqref{eq:selected-fixed-point}.
\end{proof}

Changing the lift $p_D$ of $q_D$ does not affect \eqref{eq:selected-fixed-point}.
Indeed, replacing $p_D$ by $tp_D$ for $t\in T[3]$ conjugates the graph subgroup by $(t,I)$ and sends $y$ to $y+t$, which has the same image in $\overline T$.
Replacing $q_D$ by $A_r^kq_D$ sends $x_{\sigma,D}$ to $A_r^k x_{\sigma,D}$ and hence leaves $\omega_{r,\sigma}(D)$ unchanged.

The same calculation applies to a change of cocycle representative.
Every cocycle cohomologous to $c_i$ has the form $c_i'(g)=c_i(g)+t-gt$ for some $t\in T[3]$.
Conjugation by $(t,I)$ identifies the graph subgroups and their covers.
Conjugation by a lift of $t$ in $\tfrac13\Z^2$ identifies the splitting classes and sends $y$ to $y+t$.
Any two lifts differ by an integral translation, so they induce the same identification of splitting classes.

The exceptional covers in Section~\ref{sec:connected} arise from $C_6$-orbits of length $2$.
The cover class alone determines whether this orbit retains its length in $\overline T$.

\begin{corollary}[Order-3 stabilizers and exact period]
\label{cor:short-two-cycle-period}
If $J_D$ has order $3$, then $q_3\circ\operatorname{ev}_D$ is constant.
Thus, for fixed $P$ and $q_D$, both $x_{\sigma,D}$ and $\omega_{r,\sigma}(D)$ are independent of $\sigma$.

For every $C_6$-orbit $D\subset Q$ of length $2$ and every $\sigma\in\mathcal V_P$, we have
\begin{equation}\label{eq:short-two-cycle-period}
|\omega_{6,\sigma}(D)|=2
\quad\Longleftrightarrow\quad
\xi_i|_{J_D}\ne0
\quad\text{in }H^1(J_D;T[3])
\end{equation}
\end{corollary}

\begin{proof}
If $J_D$ has order $3$, then $I+h_D+h_D^2=0$.
For every $u\in T^{J_D}$ this implies
\begin{equation*}
3u=(I+h_D+h_D^2)u=0
\end{equation*}
Hence $T^{J_D}\subseteq T[3]$, so all displacements in \eqref{eq:short-orbit-equivariance} map to zero under $q_3$.

If $D$ is a $C_6$-orbit of length $2$, then $J_D=\langle A_6^2\rangle$ has order $3$, so all points of $F_D$ have the same image $x_{\sigma,D}$ in $\overline T$.
This image is zero exactly when some $y\in T[3]$ belongs to $F_D$.
The condition on $y$ is
\begin{equation*}
c_i(g)=y-gy
\qquad(g\in J_D)
\end{equation*}
Such a $y$ exists if and only if $\xi_i|_{J_D}=0$.
By Lemma~\ref{lem:affine-orbit-counts}, the action in \eqref{eq:fixed-affine-action} has a unique $C_6$-fixed point in $\overline T$, namely $0$.
The two nonzero points fixed by $A_6^2$ form the unique orbit of length $2$.
This proves \eqref{eq:short-two-cycle-period}.
\end{proof}

For $r\in\{2,4,6\}$, set
\begin{equation*}
\mathcal E_r^\circ(\sigma)=
\mathcal E_r(\sigma)\cap\Emb(P,T)
\end{equation*}

An equivariant embedding must preserve the lengths of the short orbits and send distinct short orbits to distinct orbits.
These conditions suffice because there are infinitely many regular affine orbits by Lemma~\ref{lem:affine-orbit-counts}.

\begin{proposition}[Finite-factor criterion]\label{prop:finite-factor}
For $r\in\{4,6\}$, we have the following equivalences
\begin{equation}\label{eq:local-criterion}
\begin{gathered}
\sigma|_{G_r}\in\overline\Phi_{P,r}(\mathcal M_{P,r})
\quad\Longleftrightarrow\quad
\mathcal E_r^\circ(\sigma)\ne\varnothing\\[2mm]
\mathcal E_r^\circ(\sigma)\ne\varnothing
\quad\Longleftrightarrow\quad
\begin{cases}
|\omega_{r,\sigma}(D)|=|D|,
&D\subset Q\text{ a short $C_r$-orbit}\\
\omega_{r,\sigma}(D)\ne\omega_{r,\sigma}(D'),
&D\ne D'\text{ short}
\end{cases}
\end{gathered}
\end{equation}
\end{proposition}

\begin{proof}
If $x\in\mathcal E_r^\circ(\sigma)$, then $x$ defines $\gamma\in\mathcal M_{P,r}$ with $\overline\Phi_{P,r}(\gamma)=\sigma|_{G_r}$.
Conversely, suppose such a $\gamma$ exists.
By Proposition~\ref{prop:local-realization}(a), $\gamma$ has a representative $x$ that is an equivariant embedding for the action $\rho_r$.
The commutative square \eqref{eq:local-class-maps} gives $\kappa^{\mathrm{vir}}_{\rho_r}([x])=\sigma|_{G_r}$, so $x\in\mathcal E_r^\circ(\sigma)$.

If $x\in\mathcal E_r^\circ(\sigma)$, then its quotient $\overline x\in\mathcal F_r(\sigma)$ is injective by \eqref{eq:quotient-injectivity}.
Thus $\overline x$ preserves orbit lengths and sends distinct orbits to distinct orbits.
Conversely, the two conditions in \eqref{eq:local-criterion} ensure that the prescribed coordinates define an injection on the union of the short orbits.
By Lemma~\ref{lem:affine-orbit-counts}, we can map the remaining orbits equivariantly onto distinct regular orbits.
The resulting injection $y$ belongs to $\mathcal F_r(\sigma)$ by \eqref{eq:class-component-factors}.
Choose $x\in\mathcal E_r(\sigma)$ descending to $y$.
Then \eqref{eq:quotient-injectivity} gives $x\in\mathcal E_r^\circ(\sigma)$.
\end{proof}

\subsection{Collision-free gluing}

To make the two local lifts agree over $G_2$, we first join their configurations by a collision-free path.
A loop of equivariant embeddings then allows us to cancel the strand homology of the resulting braid.

\begin{lemma}[Topology of collision-free fixed components]\label{lem:fixed-component-topology}
For $r\in\{2,4,6\}$ and $\sigma_r\in\mathcal V_{P,r}$, let $\mathcal E_r(\sigma_r)$ be the corresponding component of $(T^P)^{G_r}$ and $\mathcal E_r^\circ(\sigma_r)$ its subspace of embeddings.
If $x\in\mathcal E_r^\circ(\sigma_r)$, then
\begin{equation}\label{eq:edge-connectivity}
\pi_0\bigl(\mathcal E_r^\circ(\sigma_r)\bigr)=\{*\}
\end{equation}
Moreover, inclusion induces a surjection
\begin{equation}\label{eq:edge-pi1-surjection}
\pi_1\bigl(\mathcal E_r^\circ(\sigma_r),x\bigr)
\twoheadrightarrow
\pi_1\bigl(\mathcal E_r(\sigma_r),x\bigr)
\cong\bigl((\Z^2)^P\bigr)^{G_r}
\end{equation}
\end{lemma}

\begin{proof}
Choose a lift $\widetilde x\in(\R^2)^P$ of $x$.
By Lemma~\ref{lem:finite-factor-extension}, the corresponding virtual splitting consists of the affine lifts fixing $\widetilde x$.
Their common fixed set is the translate by $\widetilde x$ of the invariant subspace for the linear action, namely

\[
\widetilde x+\bigl((\R^2)^P\bigr)^{G_r}
\]

By Proposition~\ref{prop:local-realization}(b), this affine space projects onto $\mathcal E_r(\sigma_r)$.
Two points have the same image precisely when their difference lies in $\bigl((\Z^2)^P\bigr)^{G_r}$.
The invariant subspace is defined by integral linear equations, so these translations form a full lattice in it.
Thus the affine space is the universal cover of $\mathcal E_r(\sigma_r)$, with the stated deck group.
The inclusion into $T^P$ identifies the deck translation of a loop with its strand homology.

Each free $G_r$-orbit of labels contributes one torus coordinate.
On a nonfree orbit, the stabilizer projects injectively onto a nontrivial finite rotation group, so the coordinate is fixed throughout the component.
Collisions between two free orbits occur along affine diagonals, and a collision with a fixed point prescribes one free coordinate.
Within a free orbit, two labels collide only if a nonidentity element of $G_r$ fixes the coordinate.
A nonzero translation has no fixed points, and every other nonidentity element of $G_r$ acts by a rotation with finitely many fixed points.
The fixed coordinates are pairwise distinct because $x$ is an embedding.
The collision locus is therefore a finite union of translated subtori of real codimension $2$.
General position for paths and based loops proves \eqref{eq:edge-connectivity} and the surjection in \eqref{eq:edge-pi1-surjection}.
\end{proof}

\begin{remark}[General position and collision meridians]
\label{rem:codimension-two-paths}
In Lemma~\ref{lem:fixed-component-topology}, general position allows us to perturb paths and loops away from the collision locus while fixing their endpoints.
A $2$-dimensional null-homotopy can meet this locus in isolated points, so the surjection in \eqref{eq:edge-pi1-surjection} can have a nontrivial kernel.
The linking invariants in Section~\ref{sec:flexibility} detect elements of this kernel represented by meridians around the collision locus.
\end{remark}

\begin{corollary}[Local uniqueness]\label{cor:local-uniqueness-centralizers}
For $r\in\{2,4,6\}$, the map $\kappa^{\mathrm{ms}}_{\rho_r}$ in \eqref{eq:local-class-maps} is bijective and $\overline\Phi_{P,r}$ is injective.
Moreover, local lifts inducing the same virtual splitting are $K_P$-conjugate.
\end{corollary}

\begin{proof}
Proposition~\ref{prop:local-realization}(a) gives surjectivity of $\kappa^{\mathrm{ms}}_{\rho_r}$.
By Proposition~\ref{prop:local-realization}(b), equivariant embeddings inducing the same virtual class lie in the same fixed component.
A path of equivariant embeddings therefore joins them by \eqref{eq:edge-connectivity}.
The commutative square \eqref{eq:local-class-maps} therefore gives injectivity of both maps.

Suppose an equivariant embedding induces the splitting $\widetilde s_r$.
Loops of equivariant embeddings give pure braids centralizing $\widetilde s_r(G_r)$.
Thus \eqref{eq:edge-pi1-surjection} yields a surjection
\begin{equation}\label{eq:edge-centralizer-surjection}
\theta_P:
C_{PB_P(T)}\bigl(\widetilde s_r(G_r)\bigr)
\twoheadrightarrow\bigl((\Z^2)^P\bigr)^{G_r}
\end{equation}
Conjugation by a pure braid preserves strand homology, so the surjection holds for every representative of the splitting class.
If two local lifts induce the same virtual splitting, injectivity of $\overline\Phi_{P,r}$ gives a pure braid $b$ conjugating the first lift to the second.
Since the virtual splitting is unchanged, $\theta_P(b)$ is $G_r$-invariant.
By \eqref{eq:edge-centralizer-surjection}, we can choose $c$ in the centralizer of the first lift with $\theta_P(c)=\theta_P(b)$.
Then $bc^{-1}\in K_P$ conjugates the first lift to the second.
\end{proof}

Fix a global lift and conjugate its restriction to $G_6$ by an element of $K_P$ that centralizes the restriction to $G_2$.
This preserves agreement with the lift on $G_4$.
If the conjugating element centralizes the lift on either factor, the global class remains unchanged.

\begin{theorem}[Local-to-global realization]\label{thm:local-to-global}
For every candidate label set $P$,
\begin{equation}\label{eq:image-of-configuration-classes}
\overline\Phi_P(\mathcal M_P)=
\{\sigma\in\mathcal V_P:
\mathcal E_4^\circ(\sigma)\ne\varnothing\text{ and }
\mathcal E_6^\circ(\sigma)\ne\varnothing\}
\end{equation}
Equivalently, a virtual-section class is realizable precisely when \eqref{eq:local-criterion} holds for $r=4,6$.
For $\sigma$ in this image, let $s:G\to\Pi_P^{\mathrm{vir}}$ be a splitting representing $\sigma$.
The restrictions of $s$ to the two factors admit lifts

\[
\widetilde s_4:G_4\longrightarrow\Pi_{P,G_4}^{\mathrm{ms}},
\qquad
\widetilde s_6:G_6\longrightarrow\Pi_{P,G_6}^{\mathrm{ms}}
\]

\noindent These lifts satisfy

\[
\Phi_P\circ\widetilde s_r=s|_{G_r}
\qquad (r=4,6)
\]

\noindent We can choose the lifts to agree on the common subgroup
\begin{equation}\label{eq:common-restriction-agreement}
\widetilde s_4|_{G_2}=\widetilde s_6|_{G_2}
\end{equation}
By \eqref{eq:amalgam}, they then glue to a splitting $\widetilde s:G\to\Pi_P^{\mathrm{ms}}$ with $\Phi_P\circ\widetilde s=s$.
Each such lift determines a bijection
\begin{equation}\label{eq:lift-centralizer-double-coset}
\operatorname{Lift}_P(\sigma)\cong
\mathscr C_4(\widetilde s)
\backslash \mathscr C_2(\widetilde s)
/\mathscr C_6(\widetilde s)
\end{equation}
Here $\mathscr C_r(\widetilde s)$ is the centralizer of $\widetilde s(G_r)$ in $K_P$.
\end{theorem}

\begin{proof}
If $\sigma$ comes from a global multisection, then its restrictions to $G_4$ and $G_6$ satisfy \eqref{eq:local-criterion} by Proposition~\ref{prop:finite-factor}.
This gives the inclusion from left to right in \eqref{eq:image-of-configuration-classes}.
Conversely, choose an embedding in each of $\mathcal E_4^\circ(\sigma)$ and $\mathcal E_6^\circ(\sigma)$ and let $\widetilde s_4$ and $\widetilde s_6$ be the induced splittings.
Since \eqref{eq:strand-homology} is surjective, we may conjugate these splittings by pure braids so that $\Phi_P\circ\widetilde s_r=s|_{G_r}$.
Both embeddings lie in $\mathcal E_2^\circ(\sigma)$, where Lemma~\ref{lem:fixed-component-topology} gives a path between them.
Combining this path with the chosen conjugations gives $b\in PB_P(T)$ such that
\begin{equation}\label{eq:edge-path-conjugacy}
\widetilde s_6|_{G_2}=b(\widetilde s_4|_{G_2})b^{-1}
\end{equation}
Applying $\Phi_P$ to \eqref{eq:edge-path-conjugacy} shows that $\theta_P(b)\in((\Z^2)^P)^{G_2}$.
By \eqref{eq:edge-centralizer-surjection}, choose

\[
c\in C_{PB_P(T)}\bigl((\widetilde s_4|_{G_2})(G_2)\bigr),
\qquad \theta_P(c)=\theta_P(b)
\]

Then $k=bc^{-1}\in K_P$ conjugates $\widetilde s_4|_{G_2}$ to $\widetilde s_6|_{G_2}$.
Conjugating $\widetilde s_4$ by $k$ gives \eqref{eq:common-restriction-agreement} without changing its image under $\Phi_P$.
The universal property of the amalgam now gives a global lift.
Propositions~\ref{prop:central-reduction} and~\ref{prop:section-splitting} realize it as a labeled multisection, proving \eqref{eq:image-of-configuration-classes}.

Theorem~\ref{thm:collision} identifies $\operatorname{Lift}_P(\sigma)$ with the $K_P$-conjugacy classes of global splittings projecting to $s$.
By Corollary~\ref{cor:local-uniqueness-centralizers}, we may conjugate any such splitting by an element of $K_P$ so that it agrees with $\widetilde s$ on $G_4$.
By the same corollary, its restriction to $G_6$ is $k(\widetilde s|_{G_6})k^{-1}$ for some $k\in K_P$.
The restrictions agree on $G_2$ exactly when $k\in\mathscr C_2(\widetilde s)$.
A conjugator $a\in K_P$ between the normalized splittings for $k$ and $k'$ must lie in $\mathscr C_4(\widetilde s)$ because both splittings equal $\widetilde s$ on $G_4$.
On $G_6$ the conjugacy condition is

\[
k'^{-1}ak\in\mathscr C_6(\widetilde s)
\]

Thus the two splittings are $K_P$-conjugate exactly when $k'\in\mathscr C_4(\widetilde s)k\mathscr C_6(\widetilde s)$, proving \eqref{eq:lift-centralizer-double-coset}.
\end{proof}

\subsection{Relabeling and classification}
To forget the labeling, we take orbits under the group of cover automorphisms.
On the lifts of a fixed virtual-section class, we take orbits under its stabilizer.

Set
\begin{equation*}
\Aut_G(P)=
\{\varphi\in\operatorname{Sym}(P):
\varphi(gp)=g\varphi(p)\text{ for all }g\in G,\ p\in P\}
\end{equation*}
For each $\varphi\in\Aut_G(P)$, precomposition with $\varphi^{-1}$ defines an automorphism of each bundle in \eqref{eq:fiberwise-product}--\eqref{eq:fiberwise-configuration}.
The induced actions on $\mathcal M_P$ and $\mathcal V_P$ make \eqref{eq:multisection-to-virtual-classes} equivariant.
The action on $\mathcal V_P$ is affine.
In particular, $\Stab_{\Aut_G(P)}(\sigma)$ acts on $\operatorname{Lift}_P(\sigma)$.

Let $\mathcal P_n$ contain one representative of each isomorphism class of $n$-element $G$-sets on which $T[3]$ acts freely.

\begin{theorem}[Classification of multisections]\label{thm:classification-of-multisections}
The homotopy classes of degree-$n$ multisections are parametrized by either side of the following bijection
\begin{equation}\label{eq:all-classes-formula}
\begin{aligned}
&\coprod_{P\in\mathcal P_n}
\Aut_G(P)\backslash\mathcal M_P\\
&\qquad\cong\coprod_{P\in\mathcal P_n}
\coprod_{[\sigma]\in
\Aut_G(P)\backslash\overline\Phi_P(\mathcal M_P)}
\Stab_{\Aut_G(P)}(\sigma)\backslash
\operatorname{Lift}_P(\sigma)
\end{aligned}
\end{equation}
Equations \eqref{eq:label-orbit-decomposition} and \eqref{eq:component-torsor-product} describe the covers and their virtual-section torsors.
For each $\sigma\in\overline\Phi_P(\mathcal M_P)$, a choice of reference lift $\widetilde s:G\to\Pi_P^{\mathrm{ms}}$ gives
\begin{equation*}
\begin{aligned}
\operatorname{Lift}_P(\sigma)
&\cong H^1(G;K_{P,\widetilde s})\\
&\cong \mathscr C_4(\widetilde s)
\backslash \mathscr C_2(\widetilde s)
/\mathscr C_6(\widetilde s)
\end{aligned}
\end{equation*}
The finite group $\Aut_G(P)$ includes deck transformations of the components and permutations of isomorphic components.
The stabilizer of $\sigma$ acts on both descriptions of $\operatorname{Lift}_P(\sigma)$ via the displayed bijections.
\end{theorem}

\begin{proof}
By Propositions~\ref{prop:section-splitting} and~\ref{prop:central-reduction}, $\mathcal M_P$ parametrizes homotopy classes of multisections labeled by $P$.
Any two labelings of the same cover by $P$ differ by an element of $\Aut_G(P)$.
A homotopy of unordered multisections determines a cover of $\mathcal{X}\times[0,1]$.
Since $[0,1]$ is contractible, an identification of the cover at one endpoint with $\mathcal{Y}_P$ extends over the interval.
We thus obtain a homotopy of multisections labeled by $P$.
It follows that the left-hand side of \eqref{eq:all-classes-formula} parametrizes unordered multisections up to homotopy.

Since $\overline\Phi_P$ is equivariant, each $\Aut_G(P)$-orbit in $\mathcal M_P$ that meets $\overline\Phi_P^{-1}(\sigma)$ does so in a single $\Stab_{\Aut_G(P)}(\sigma)$-orbit.
It follows that

\[
\Aut_G(P)\backslash\mathcal M_P
\cong
\coprod_{[\sigma]\in
\Aut_G(P)\backslash\overline\Phi_P(\mathcal M_P)}
\Stab_{\Aut_G(P)}(\sigma)\backslash
\overline\Phi_P^{-1}(\sigma)
\]

\noindent By the definition of $\operatorname{Lift}_P(\sigma)$, this proves \eqref{eq:all-classes-formula}.
Equations \eqref{eq:component-torsor-product} and \eqref{eq:nonabelian-lift-fiber} give the cohomological descriptions.
The double coset description follows from Theorem~\ref{thm:local-to-global}.
\end{proof}

\section{Rigidity in degrees \texorpdfstring{$9$, $27$, and $36$}{9, 27, and 36}}
\label{sec:low-degree}

For $n=9d\le36$, the four fixed points of $-I$ on $\overline T$ determine the realizable cover types and virtual-section classes.
We prove that each such class has a unique braid lift by computing the centralizer in \eqref{eq:lift-centralizer-double-coset}.

We describe the actions of $A_4$ and $A_6$ on $Q$ by listing their cycle lengths on consecutive blocks in a common ordering of $Q$.
For instance, $(1^2 2,3\,1)$ represents $((1)(2)(34),(123)(4))$, whereas $(1^2 2,1\,3)$ gives the disconnected action with orbits of sizes $1$ and $3$.
For a realizable cover with $d\le4$, Theorem~\ref{thm:orbit-congruences} forces $k=0$, so $-I$ fixes $Q$ pointwise.
Hence $A_4$ has cycles of lengths $1$ and $2$ only, and $A_6$ has cycles of lengths $1$ and $3$ only.
Distinct cycles of either generator must occupy distinct affine orbits.
Lemma~\ref{lem:affine-orbit-counts} therefore allows at most one cycle of each length for $A_6$ and at most two fixed points and one transposition for $A_4$.
For a connected cover, transitivity leaves three candidates up to relabeling, namely $(1,1)$ for $d=1$, $(1\,2,3)$ for $d=3$, and $(1^2 2,3\,1)$ for $d=4$.

In each case the stabilizer $\Gamma$ contains $-I$, so $H^1(\Gamma;T[3])=0$ by Theorem~\ref{thm:integral-lifting}.
Thus the only cover class modulo $3$ is the zero class.
For $d=3$ the action is equivalent to the action on the three nonzero vectors of $(\Z/2)^2$.
Write $\Gamma_4$ for a point stabilizer in the transitive action on the four elements of $Q$.
By \eqref{eq:h1-minus-I}, the pairs $(\Gamma,H^1(\Gamma;\Z^2))$ for $d=1,3,4$ are respectively $(\SLtwoZ,0)$, $(\Gamma_1(2),C_2)$, and $(\Gamma_4,0)$.
Indeed, if $\Gamma_4$ fixed a nonzero vector modulo $2$, it would lie in a subgroup of index $3$ in $\SLtwoZ$, which is impossible since $[\SLtwoZ:\Gamma_4]=4$.

Let $e_1,e_2$ be the oriented basis fixed in Section~\ref{sec:setup}.
Since $-I$ fixes $Q$ pointwise, each quotient coordinate must lie in the set
\begin{equation}\label{eq:branch-points}
\overline T[2]=
\left\{0,\frac{e_1}{2},\frac{e_2}{2},
\frac{e_1+e_2}{2}\right\}
\end{equation}
For a point of $Q$, choose a label in $P$ above it, apply the Shapiro map \eqref{eq:shapiro-evaluation} in degree $1$ at this label, and restrict the resulting class to $\langle-I\rangle$.
Lemma~\ref{lem:short-orbit-evaluation} gives the coordinate of this point, and $\SLtwoZ$-equivariance determines the others.
The map $q_3$ induces a bijection on 2-torsion.
Thus the zero class sends every element of $Q$ to $0$, whereas the nonzero class for $\Gamma_1(2)$ sends the three elements of $Q$ to the three nonzero points in \eqref{eq:branch-points}.

Proposition~\ref{prop:finite-factor} requires these coordinates to be distinct.
\begin{itemize}
\item For $d=1$, the coordinate $0$ gives the flex multisection.
\item For $d=3$, only the nonzero class separates the three elements of $Q$.
It gives the sextatic multisection.
\item For the connected cover with $d=4$, all four elements of $Q$ map to $0$, so no class is realizable.
\end{itemize}
Each component of a realizable cover is itself realizable.
Two flex components would require two distinct fixed points of $A_6$, which has only one.
Thus the only disconnected possibility for $d\le4$ is $d=1+3$.
The flex and sextatic multisections together occupy all four points of \eqref{eq:branch-points}, so their disjoint union realizes this cover.

To prove uniqueness of the braid lift, it suffices by \eqref{eq:lift-centralizer-double-coset} to show that the centralizer $\mathscr C_2(\widetilde s_2)$ in $K_P$ is trivial.
Each of the three configurations is the full inverse image of a subset of $\overline T[2]$.
Taking the quotient first by $T[3]$ and then by $-I$ reduces the calculation to the mapping class group of a sphere with four marked points.

\begin{lemma}[The centralizer in low degrees]
\label{lem:low-centralizer}
Let $P$ be the full inverse image in $T$ of a nonempty subset of $\overline T[2]$, and let $\widetilde s_2$ be the standard affine splitting over $T[3]\rtimes\langle-I\rangle$, in which $T[3]$ acts by translation and $-I$ acts linearly.
Then
\begin{equation}\label{eq:centralizer-zero}
\mathscr C_2(\widetilde s_2)=1
\end{equation}
\end{lemma}

\begin{proof}
Identify $Q=P/T[3]$ with $q_3(P)\subset\overline T$ and let $\beta\in\mathscr C_2(\widetilde s_2)$.
By equivariance of the point-pushing map $\operatorname{Push}:PB_P(T)\to\PMod(T,P)$, the class $f=\operatorname{Push}(\beta)$ centralizes $T[3]\rtimes\langle-I\rangle$.
As a point-pushing class, $f$ acts trivially on $H_1(T;\Z)$.
The regular unbranched cover $q_3:T\setminus P\to\overline T\setminus Q$ has $\chi(T\setminus P)=-9|Q|<0$.
The Birman--Hilden theorem \cite[Theorem~2.1 and Section~3]{MargalitWinarski} therefore gives a homomorphism
\begin{equation*}
d_3:N_{\Mod(T,P)}(T[3])\longrightarrow\Mod(\overline T,Q),
\qquad [h]\longmapsto[\overline h]
\end{equation*}
The representatives satisfy $q_3\circ h=\overline h\circ q_3$, and $\ker d_3=T[3]$.
No nonidentity translation in $T[3]$ fixes $P$ pointwise, so $d_3$ is injective on $C_{\PMod(T,P)}(T[3])$.
Put $\overline f=d_3(f)$.
The class $\overline f$ fixes $Q$ pointwise and commutes with the involution induced by $-I$.
It also acts trivially on $H_1(\overline T;\Z)$, since $(q_3)_*=3I$ in the fixed coordinates.

Let $q_2:\overline T\to S^2=\overline T/\langle-I\rangle$ and $B=q_2(\overline T[2])$.
Since $Q\subset\overline T[2]$, the map $q_2$ sends $Q$ bijectively to $q_2(Q)\subset B$.
Removing $Q$ gives the double cover
\begin{equation*}
q_2|_{\overline T\setminus Q}:\overline T\setminus Q
\longrightarrow S^2\setminus q_2(Q)
\end{equation*}
Its punctures on the sphere are the points of $q_2(Q)$, and its branch points are the remaining points of $B$.
Since $Q$ is nonempty, $\chi(\overline T\setminus Q)=-|Q|<0$.
For $Q=\varnothing$, the double cover of the sphere by the closed torus fails the Birman--Hilden property \cite[Section~2]{MargalitWinarski}.
For the punctured torus the Birman--Hilden theorem gives a homomorphism
\begin{equation*}
d_2:C_{\PMod(\overline T,Q)}(-I)\longrightarrow\Mod(S^2,B),
\qquad [h]\longmapsto[u]
\end{equation*}
Choose representatives satisfying $q_2\circ h=u\circ q_2$.
Since $h$ fixes $Q$ pointwise, $u$ fixes $q_2(Q)$ pointwise and preserves the remaining branch set, so $[u]\in\Mod(S^2,B)$.
The kernel of $d_2$ is the deck group $\langle-I\rangle$.

For $[u]\in\Mod(S^2,B)$, choose a lift $\widehat u:\overline T\to\overline T$ with $q_2\circ\widehat u=u\circ q_2$.
The other lift is $(-I)\circ\widehat u$, so the assignment $[u]\mapsto\widehat u_*\{\pm I\}$ defines a homomorphism to $\operatorname{SL}_2(\Z)/\{\pm I\}$.
By \cite[Proposition~2.7]{FarbMargalit}, its kernel consists of the four classes induced by translations by elements of $\overline T[2]$.
The class $d_2(\overline f)$ lies in this kernel because its lift $\overline f$ acts trivially on homology.
Every nonzero translation in $\overline T[2]$ acts without fixed points on $\overline T[2]$ and hence on $B$, since $q_2$ is injective on $\overline T[2]$.
But $d_2(\overline f)$ fixes the nonempty set $q_2(Q)$ pointwise, so $d_2(\overline f)=1$.
It follows that $\overline f\in\langle-I\rangle$.
Since $\overline f$ acts trivially on homology, $\overline f=1$.
Injectivity of $d_3$ on $C_{\PMod(T,P)}(T[3])$ now gives $f=1$.

Thus $\beta\in\ker\operatorname{Push}$, which the Birman exact sequence identifies with $\Delta_P(\Z^2)$ in \eqref{eq:point-pushing-diagonal-kernel}.
Writing $\beta=\Delta_P(v)$ for $v\in\Z^2$, we have $\theta_P(\beta)=(v)_{p\in P}$.
Since $\beta\in K_P$, this tuple vanishes, so $v=0$ and $\beta=1$.
\end{proof}

\begin{theorem}[Low-degree rigidity]\label{thm:low-rigidity}
Each of the degrees $9$, $27$, and $36$ admits exactly one homotopy class of multisections.
The flex multisection, the sextatic multisection, and their disjoint union represent these classes, respectively.
There is no connected degree-$36$ multisection.
\end{theorem}

\begin{proof}
The fixed-point calculation gives exactly one realizable virtual-section class in each degree, and the degree-$36$ cover is disconnected.
For each standard affine lift, the middle centralizer in \eqref{eq:lift-centralizer-double-coset} is trivial by \eqref{eq:centralizer-zero}.
Thus each of these virtual-section classes has a unique multisection lift up to homotopy.
\end{proof}

\section{Connected covers and component factorization}\label{sec:connected}

We first determine which connected covers are realizable.
For a disjoint union of such covers, the remaining condition is that distinct components use disjoint short orbits.

\subsection{Admissible degrees and realizability}
\label{sec:connected-spectrum-proof}

For a connected realizable cover, $\SLtwoZ$ acts transitively on the set $Q=P/T[3]$ of translation orbits.
Since $-I$ is central, its fixed set is invariant, so it fixes either every element of $Q$ or none.
In the first case Lemma~\ref{lem:affine-orbit-counts} leaves only $d=1,3,4$, and Theorem~\ref{thm:low-rigidity} rules out $d=4$.
In the second case Theorem~\ref{thm:orbit-congruences} with $f=0$ gives

\[
d=2k\equiv0\text{ or }8\pmod {12}
\]

When $d>4$, the only possible short cycle is a single 2-cycle of $A_6$.
By Corollary~\ref{cor:short-two-cycle-period}, the period of its image depends only on the cover class modulo $3$.

\begin{proposition}[Connected-cover criterion]
\label{prop:connected-cover-criterion}
Let $P=P(\Gamma,c)$ be a connected candidate label set of normalized degree $d>4$, and put $\xi=[c]$.
Realizability requires $-I\notin\Gamma$.
Under this assumption, write the Kurosh decomposition as

\[
\Gamma\cong F_r*\mathop{*}_{j=1}^{t}C_3
\]

Then $P$ is realizable if and only if $t=0$, or $t=1$ and $\xi$ restricts nontrivially to the order-3 factor.
Whenever $P$ is realizable, so is every virtual-section class on the cover.
The possible values of $d$, $\Gamma$, and $t$ are

\[
\begin{array}{c|c|c}
d&\Gamma&t\\\hline
12k&F_{k+1}&0\\
12k+8&F_{k+1}*C_3&1
\end{array}
\]

Here $k\geq1$ in the first row and $k\geq0$ in the second.
\end{proposition}

\begin{proof}
If $-I\in\Gamma$, then $-I$ fixes every element of $Q=\SLtwoZ/\Gamma$.
Realizability would force $d\leq4$ by Lemma~\ref{lem:affine-orbit-counts}.
Suppose now that $-I\notin\Gamma$, so that $-I$ acts freely on $Q$.
Let $\overline\Gamma$ be the image of $\Gamma$ in $\operatorname{PSL}_2(\Z)$.
The orbits of $-I$ form the coset space

\[
Q/\langle-I\rangle
\cong\operatorname{PSL}_2(\Z)/\overline\Gamma,
\qquad |Q/\langle-I\rangle|=d/2
\]

The action on this set factors through $\operatorname{PSL}_2(\Z)=C_2*C_3$.
The image of $A_4$ acts freely because $A_4^2=-I$ fixes no element of $Q$.
By the Kurosh subgroup theorem, the fixed points of the image of $A_6$ correspond to the conjugacy classes of order-3 factors in $\overline\Gamma\cong\Gamma$.
Since $A_6^3=-I$, these fixed points correspond precisely to the 2-cycles of $A_6$ on $Q$.
All other cycles of $A_6$ and all cycles of $A_4$ are regular.

There is only one affine orbit of length $2$ for $A_6$, so realizability requires $t\leq1$.
If $t=1$, Corollary~\ref{cor:short-two-cycle-period} gives exact period $2$ for the image of the short cycle precisely when $\xi$ restricts nontrivially to its order-3 stabilizer.
By Theorem~\ref{thm:local-to-global}, a virtual-section class is realizable precisely under these conditions, which depend only on the cover.
The Euler characteristic formula \eqref{eq:subgroup-euler-characteristic} gives $d=12(r-1)+8t$, yielding the two rows of the table.
\end{proof}

The flex and sextatic covers realize $d=1$ and $d=3$.
To construct connected covers in the two remaining families, we use transitive actions of $\operatorname{PSL}_2(\Z)=C_2*C_3$ on the half-edges of connected graphs.
The order-2 generator interchanges the two half-edges of each edge.
Choose a cyclic order on the half-edges at every trivalent vertex.
The order-3 generator permutes these half-edges cyclically and fixes the half-edge at any univalent vertex.
The action is transitive because the graph is connected.

For $d=12k$ with $k\ge1$, take a connected trivalent multigraph with $2k$ vertices.
Start with two vertices joined by three edges.
To add two vertices, subdivide an edge at two points and join the new vertices by a second edge.
This preserves connectedness and trivalence.
Both generators act freely on the $6k$ half-edges, so a point stabilizer $\overline\Gamma$ is torsion-free and hence free.
Let $\widetilde\Gamma$ be its full inverse image in $\SLtwoZ$.
Since $\overline\Gamma$ is free, the central extension $1\to\langle-I\rangle\to\widetilde\Gamma\to\overline\Gamma\to1$ splits.
Choose a complement $\Gamma$ to $\langle-I\rangle$.
It has index $2[\operatorname{PSL}_2(\Z):\overline\Gamma]=12k$ in $\SLtwoZ$.
Take the point of $\mathcal V(\Gamma,0)$ corresponding to the zero class in $H^1(\Gamma;\Z^2)$.

For $d=12k+8$ with $k\ge0$, take a connected multigraph with one univalent vertex and $2k+1$ trivalent vertices, allowing loops.
For $k=0$, join a univalent vertex to a vertex bearing a loop.
The same subdivision and doubling procedure gives the graphs for all larger $k$.
On the $6k+4$ half-edges, the order-2 generator acts freely and the order-3 generator fixes only the half-edge at the univalent vertex.
Thus a point stabilizer $\overline\Gamma$ has one order-3 factor in its Kurosh decomposition $F_r*C_3$.
The identity $\chi(\overline\Gamma)=-(6k+4)/6=\chi(F_r*C_3)=1/3-r$ gives $r=k+1$.
To split the central extension, lift the free generators arbitrarily and lift the generator of $C_3$ to the order-3 subgroup of its inverse image $C_6$.
By the universal property of the free product, these lifts generate a complement $\Gamma\cong F_{k+1}*C_3$ of index $2(6k+4)=12k+8$ in $\SLtwoZ$.

Choose a cocycle $b\in Z^1(\Gamma;\Z^2)$ that vanishes on the free generators and whose restriction to the order-3 factor generates $H^1(C_3;\Z^2)$.
If $h$ is the order-3 matrix on this factor, then $I+h+h^2=0$ and $h-I$ has Smith normal form $\operatorname{diag}(1,3)$.
Consequently reduction modulo $3$ induces an isomorphism
\begin{equation*}
H^1(C_3;\Z^2)\cong C_3
\longrightarrow H^1(C_3;T[3])\cong C_3
\end{equation*}
Thus $\xi=[b\bmod3]\in H^1(\Gamma;T[3])$ has nonzero restriction to the order-3 factor and $b/3$ defines a point of $\mathcal V(\Gamma,\xi)$.

In both constructions every $G_2$-orbit of labels and every $C_4$-cycle on $Q$ is regular.
For $d=12k$, all $C_6$-cycles are regular as well.
For $d=12k+8$, the unique short $C_6$-cycle has length $2$, and its image has exact period $2$ by Corollary~\ref{cor:short-two-cycle-period} since $\xi$ restricts nontrivially to its stabilizer.
Thus both constructions satisfy Proposition~\ref{prop:finite-factor} for $r=4,6$.
Theorem~\ref{thm:local-to-global} realizes each chosen virtual-section class by a multisection, which is connected because the label action is transitive.
This proves Theorem~\ref{thm:admissible-degrees}\textup{(ii)}.

\subsection{Components and realizable virtual-section classes}

A connected realizable cover of degree $9d>36$ is called \emph{large}.
It is \emph{ordinary} if $d=12k$ and \emph{exceptional} if $d=12k+8$.
For an ordinary component, all cycles of $A_4$ and $A_6$ on $Q=P/T[3]$ are regular.
For an exceptional component, the modular stabilizer has one order-3 factor, and the only short cycle is a 2-cycle of $A_6$.

\begin{theorem}[Component factorization]
\label{thm:component-factorization}
Let $P$ be a nonempty finite disjoint union of connected realizable covers.
Then $P$ is realizable if and only if it contains at most one flex cover, at most one sextatic cover, and at most one exceptional component.
Ordinary components may occur with arbitrary multiplicities.

If $P$ is realizable, a virtual-section class on $P$ is realizable exactly when its restriction to each low-degree component is the unique realizable class on that component.
The classes on the large components vary independently over their full virtual-section torsors.
In particular,

\[
\overline\Phi_P(\mathcal M_P)=\mathcal V_P
\quad\Longleftrightarrow\quad
P\text{ has no sextatic component}
\]

If $P$ has a sextatic component, its realizable classes form a single orbit under an index-2 subgroup of the translation group of $\mathcal V_P$.
\end{theorem}

\begin{proof}
By Theorems~\ref{thm:admissible-degrees} and~\ref{thm:low-rigidity}, every component is a flex cover, a sextatic cover, or a large cover.
The flex cover uses the unique fixed point of $A_6$, the sextatic cover its unique 3-point orbit, and each exceptional component its unique 2-point orbit.
Repeating any of these three types would force a collision.

Conversely, under the stated multiplicity restrictions the short $A_6$-orbits are disjoint because their lengths are distinct.
For $A_4$, the flex and sextatic components occupy disjoint subsets of $\overline T[2]$, and all cycles on large components are regular.
For each generator we can assign the regular cycles to distinct regular affine orbits, since there are infinitely many such orbits.
The finite-factor criterion and Theorem~\ref{thm:local-to-global} now give a multisection on the union.

By Proposition~\ref{prop:connected-cover-criterion}, the short orbits of large components are independent of their integral virtual-section classes.
The flex cover has a single virtual-section class.
Of the two classes on the sextatic cover, only the nonzero class is realizable, as shown in Section~\ref{sec:low-degree}.
The product decomposition \eqref{eq:component-torsor-product} therefore gives the asserted description.
When a sextatic component occurs, fixing its coordinate restricts the translation group to the kernel of the projection onto $C_2$, a subgroup of index $2$.
\end{proof}

\begin{theorem}[Rank of the virtual-section torsor]
\label{thm:universal-rank}
For every realizable cover of degree $n=9d$, the translation group of its realizable virtual-section torsor has free rank

\[
2\left\lfloor\frac{d+4}{12}\right\rfloor
=2\left\lfloor\frac{n+36}{108}\right\rfloor
\]

The full virtual-section torsor has the same free rank.
\end{theorem}

\begin{proof}
Let $a,b,\epsilon\in\{0,1\}$ indicate the presence of a flex, sextatic, or exceptional component, respectively.
Let $K$ be the sum of the parameters $k$ over all large components.
Then

\[
d=12K+a+3b+8\epsilon
\]

By \eqref{eq:h1-free-product}, a component of normalized degree $12k$ contributes free rank $2k$, and one of normalized degree $12k+8$ contributes $2k+2$.
The low-degree components contribute no free rank.
Thus the total free rank is $2K+2\epsilon$ for both torsors.
Since $0\leq a+3b\leq4$, this equals $2\lfloor(d+4)/12\rfloor$.
\end{proof}

\section{Collision graphs and quantitative flexibility}
\label{sec:flexibility}

Theorem~\ref{thm:classification-of-multisections} identifies the lifts of a realizable virtual-section class with double cosets of centralizers in $K_P$.
Changing the representative of a double coset can change the linking numbers of its strands.
We construct a graph in which these changes are coboundaries, so the linking numbers define a class in the first integral cohomology of the graph.
Loops around collisions realize a finite-index sublattice of this group, giving independent integer parameters for lifts of the same virtual-section class.

\subsection{Linking and equivariant collision meridians}

Fix a realizable cover $P$ and a class $\sigma\in\overline\Phi_P(\mathcal M_P)$.
Choose a reference lift represented by a splitting $\widetilde s$ and write
\begin{equation*}
\mathscr C_r(\widetilde s)=C_{K_P}\bigl(\widetilde s(G_r)\bigr)
\qquad(r=2,4,6)
\end{equation*}
Let $P_{\mathrm{lg}}\subseteq P$ be the union of the large connected components and $d_{\mathrm{lg}}=|P_{\mathrm{lg}}|/9$ their total normalized degree.
Every $G_2$-orbit in $P_{\mathrm{lg}}$ is regular and contains $18$ labels, so $|P_{\mathrm{lg}}/G_2|=d_{\mathrm{lg}}/2$.
The low-degree components have no regular $G_2$-orbits.
To form $P_{\mathrm{lg}}/G_2$, we first take translation orbits and then divide by the central involution.
We use the same symbols $A_4$ and $A_6$ for the induced permutations of $P_{\mathrm{lg}}/G_2$.
Let $\epsilon$ be the number of exceptional components, which is at most one by Theorem~\ref{thm:component-factorization}.
The two permutations have cycle types
\begin{equation*}
A_4:\ 2^{d_{\mathrm{lg}}/4},\qquad
A_6:\ 3^{(d_{\mathrm{lg}}-2\epsilon)/6}1^\epsilon,
\qquad \epsilon\in\{0,1\}
\end{equation*}
If there is an exceptional component, its unique short $C_6$-cycle on $P/T[3]$ has length $2$ and gives the unique fixed point of $A_6$ on $P_{\mathrm{lg}}/G_2$.
Set $\Omega=\binom{P_{\mathrm{lg}}/G_2}{2}$.
We use the basis of $\Z[\Omega]$ indexed by unordered pairs $\{O,O'\}$ of distinct regular $G_2$-orbits.

\begin{lemma}[Linking numbers on $K_P$]
\label{lem:null-homology-linking}
For distinct labels $p,q\in P$, there is a homomorphism
\begin{equation}\label{eq:two-strand-linking}
\operatorname{lk}_{p,q}:K_P\longrightarrow\Z
\end{equation}
This homomorphism has the following properties.
\begin{enumerate}[label=\textup{(\alph*)}]
\item $\operatorname{lk}_{p,q}=\operatorname{lk}_{q,p}$.
\item For $u\in PB_P(T)$ and $\beta\in K_P$,

\[
\operatorname{lk}_{p,q}(u\beta u^{-1})
=\operatorname{lk}_{p,q}(\beta)
\]

The same identity holds for a change of basepoint along a path of labeled configurations.
\item If an orientation-preserving affine automorphism $f$ transports the labels by a permutation $\varphi$, then

\[
\operatorname{lk}_{\varphi p,\varphi q}(f\beta f^{-1})
=\operatorname{lk}_{p,q}(\beta)
\]

\item A small positive meridian about the collision of strands $p$ and $q$ has linking number $1$, and the reverse meridian has linking number $-1$.
\end{enumerate}
\end{lemma}

\begin{proof}
For $\beta\in K_P$, the $p$- and $q$-strands are null-homologous in $T$, so they lift to closed loops $\widetilde p,\widetilde q$ in $\R^2$.
The difference loop $\widetilde p-\widetilde q$ avoids $\Z^2$.
Define
\begin{equation*}
\operatorname{lk}_{p,q}(\beta)=
\sum_{v\in\Z^2}
\operatorname{wind}(\widetilde p-\widetilde q,v)
\end{equation*}
Only finitely many terms are nonzero.
Changing either lift reindexes the sum.
Additivity of winding number under concatenation proves that \eqref{eq:two-strand-linking} is a homomorphism.
Interchanging the strands sends the difference loop to its negative.
Since $x\mapsto-x$ preserves orientation and permutes $\Z^2$, this proves (a).

For (b), let $\delta$ be the difference of planar lifts of the $p$- and $q$-strands of $u$.
It is a path in $\R^2\setminus\Z^2$ from a point $d$ to $d+w$ for some $w\in\Z^2$.
Choose the difference loop for $\beta$ to start at $d$.
The difference loop for $u\beta u^{-1}$ follows $\delta$, then the translate by $w$ of the difference loop for $\beta$, and finally $\delta$ in reverse.
The two traversals of $\delta$ make opposite contributions to the winding about each lattice point, and translation by $w$ reindexes the sum.
The same cancellation proves invariance under a change of basepoint along a labeled path.

For (c), the translation part of $f$ cancels in the difference of the two strands.
Its linear part belongs to $\SLtwoZ$, so it preserves orientation and permutes the lattice.
Part (b) accounts for any change of basepoint.
For (d), the difference loop of a positive meridian goes once counterclockwise around a single lattice point.
\end{proof}

Summing the linking numbers for each pair of distinct regular $G_2$-orbits gives a homomorphism $\operatorname{Link}:K_P\to\Z[\Omega]$ defined by
\begin{equation}\label{eq:orbit-linking}
\operatorname{Link}(\beta)=
\sum_{\{O,O'\}\in\Omega}
\left(\sum_{p\in O,\ q\in O'}
\operatorname{lk}_{p,q}(\beta)\right)e_{O,O'}
\qquad(\beta\in K_P)
\end{equation}

Each pair of orbits gives a meridian in $\mathscr C_2(\widetilde s)$.
The factor $18$ in \eqref{eq:meridian-braid} counts the strand pairs that collide simultaneously.

\begin{lemma}[Centralizers and collision meridians]
\label{lem:collision-meridians}
The homomorphism \eqref{eq:orbit-linking} satisfies
\begin{equation}\label{eq:linking-centralizer-images}
\operatorname{Link}(\mathscr C_4(\widetilde s))\subseteq \Z[\Omega]^{A_4},
\qquad
\operatorname{Link}(\mathscr C_6(\widetilde s))\subseteq \Z[\Omega]^{A_6}
\end{equation}
For every $\{O,O'\}\in\Omega$ there is a braid satisfying
\begin{equation}\label{eq:meridian-braid}
k_{O,O'}\in\mathscr C_2(\widetilde s),
\qquad \operatorname{Link}(k_{O,O'})=18e_{O,O'}
\end{equation}
If $O$ and $O'$ lie in different connected components of $P$, the restriction of $k_{O,O'}$ to any single component is null-homotopic.
\end{lemma}

\begin{proof}
By Proposition~\ref{prop:local-realization}, we may represent the restrictions of $\widetilde s$ to the finite factors by the affine actions $\rho_r$ after conjugating by pure braids and changing the configuration basepoint.
By Lemma~\ref{lem:null-homology-linking}(b) and (c), these changes preserve linking, and the affine actions permute its coordinates.
For $r=4,6$, if $\beta$ centralizes $\widetilde s(A_r)$, the coefficients of $\operatorname{Link}(\beta)$ at $e_{O,O'}$ and $e_{A_r O,A_r O'}$ therefore agree.
This proves \eqref{eq:linking-centralizer-images}.

To construct the meridian, represent $\widetilde s|_{G_2}$ by an equivariant embedding in $\mathcal E_2^\circ(\sigma)$.
Choose $p\in O$ and $q\in O'$ and denote the corresponding coordinates on $\mathcal E_2(\sigma)$ by $x,y\in T$.
For each $g\in G_2$, the labels $p$ and $gq$ collide on the locus
\begin{equation*}
D_g=\{x=\rho_2(g)y\}
\end{equation*}
These loci are distinct because the affine $G_2$-action is faithful.
Several pairs of labels may define the same collision locus.
Every collision locus other than $D_g$ is disjoint from $D_g$ or meets it in a finite union of translates of proper subtori of $D_g$.
Choose a point of $D_g$ outside all these intersections and a small normal disk meeting the collision locus only at that point.
Join the reference configuration to a point on the boundary of the disk by a path in $\mathcal E_2^\circ(\sigma)$, which is path connected by Lemma~\ref{lem:fixed-component-topology}.

Follow this path, traverse the boundary once, and return along the same path.
The resulting loop is $G_2$-equivariant, so its braid centralizes $\widetilde s(G_2)$.
The disk lies in $\mathcal E_2(\sigma)\subset T^P$, so each strand is null-homologous in $T$.
The braid therefore belongs to $\mathscr C_2(\widetilde s)$.
At the center of the disk, the colliding pairs are precisely $\{hp,hgq\}$ for $h\in G_2$.
Since $O$ and $O'$ are free and distinct, these are $|G_2|=18$ distinct unordered pairs.
All have the same local linking sign because the affine actions preserve orientation.
Every other pair has linking number zero.
Choosing the orientation of the disk to give positive linking proves \eqref{eq:meridian-braid}.

If $O$ and $O'$ lie in different connected components, the disk becomes collision-free upon restriction to any single component.
The restricted loop is therefore null-homotopic.
\end{proof}

\subsection{The collision-graph lattice}
Multiplying a representative of a double coset on the left by an element of $\mathscr C_4(\widetilde s)$ adds an $A_4$-invariant vector to its linking vector.
Right multiplication by an element of $\mathscr C_6(\widetilde s)$ adds an $A_6$-invariant vector.
We take the quotient by the sum of these invariant subgroups and interpret the resulting group as the first cohomology of a graph.

Let $\mathcal D_P$ be the bipartite multigraph with vertex sets $\Omega/\langle A_4\rangle$ and $\Omega/\langle A_6\rangle$.
Each element of $\Omega$ gives an edge joining the two orbits containing it.
Two edges lie in the same connected component precisely when they belong to the same $\langle A_4,A_6\rangle$-orbit.
Thus the number of connected components is
\begin{equation*}
b_0(\mathcal D_P)=|\Omega/\langle A_4,A_6\rangle|
\end{equation*}

\begin{theorem}[Integral collision-graph invariant]
\label{thm:collision-graph}
There is an isomorphism
\begin{equation}\label{eq:collision-graph-lattice}
\frac{\Z[\Omega]}{\Z[\Omega]^{A_4}+\Z[\Omega]^{A_6}}
\cong H^1(\mathcal D_P;\Z)
\end{equation}
This group is free abelian of rank
\begin{equation}\label{eq:collision-graph-rank}
b_1(\mathcal D_P)=\frac{d_{\mathrm{lg}}(d_{\mathrm{lg}}-8)}{48}+b_0(\mathcal D_P)
\end{equation}
The reference lift determines an invariant
\begin{equation}\label{eq:collision-invariant}
\Lambda_\sigma:\operatorname{Lift}_P(\sigma)\longrightarrow H^1(\mathcal D_P;\Z)
\quad\text{with}\quad
18H^1(\mathcal D_P;\Z)\subseteq\operatorname{im}\Lambda_\sigma
\end{equation}
In particular, $\operatorname{Lift}_P(\sigma)$ contains a family of distinct labeled multisection homotopy classes parametrized by $\Z^{b_1(\mathcal D_P)}$.
For a connected cover of normalized degree $d>4$,
\begin{equation}\label{eq:connected-braid-rank}
b_1(\mathcal D_P)=\frac{d(d-8)}{48}+b_0(\mathcal D_P)
\geq\frac{d(d-8)}{48}+1
\end{equation}
\end{theorem}

\begin{proof}
Orient each edge from its $A_4$-vertex to its $A_6$-vertex.
The coboundaries of the vertex basis elements are signed orbit sums, so they generate $\Z[\Omega]^{A_4}+\Z[\Omega]^{A_6}$.
This proves \eqref{eq:collision-graph-lattice}, and the first integral cohomology of a graph is free abelian.

The permutation $A_4$ fixes precisely the $d_{\mathrm{lg}}/4$ unordered pairs in $\Omega$ whose two elements it interchanges.
If $A_6$ preserved an unordered pair, it would fix both elements since $A_6^3$ acts trivially on $P_{\mathrm{lg}}/G_2$.
But $A_6$ has at most one fixed point there.
The two vertex counts are therefore

\[
\begin{aligned}
|\Omega/\langle A_4\rangle|
&=\frac12\left(\binom{d_{\mathrm{lg}}/2}{2}
+\frac{d_{\mathrm{lg}}}{4}\right)
=\frac{d_{\mathrm{lg}}^2}{16}\\
|\Omega/\langle A_6\rangle|
&=\frac13\binom{d_{\mathrm{lg}}/2}{2}
\end{aligned}
\]

Substituting into the identity $b_1=|\text{edges}|-|\text{vertices}|+b_0$ gives

\[
b_1(\mathcal D_P)
=\binom{d_{\mathrm{lg}}/2}{2}-\frac{d_{\mathrm{lg}}^2}{16}
-\frac13\binom{d_{\mathrm{lg}}/2}{2}+b_0(\mathcal D_P)
\]

This simplifies to \eqref{eq:collision-graph-rank}.

Theorem~\ref{thm:local-to-global} identifies $\operatorname{Lift}_P(\sigma)$ with $\mathscr C_4(\widetilde s)\backslash\mathscr C_2(\widetilde s)/\mathscr C_6(\widetilde s)$.
By \eqref{eq:linking-centralizer-images}, the image of $\operatorname{Link}(k)$ in $H^1(\mathcal D_P;\Z)$ is constant on each double coset.
This defines $\Lambda_\sigma$ in \eqref{eq:collision-invariant}.
The meridians of Lemma~\ref{lem:collision-meridians} have linking vectors $18e_{O,O'}$, one for each edge, so their images generate $18H^1(\mathcal D_P;\Z)$.

Choose a spanning forest in $\mathcal D_P$.
By subtracting a coboundary, we can make any cochain vanish on the forest.
The resulting representative is unique because a vertex function with zero coboundary on the forest is constant on each connected component.
Thus the cochains dual to the edges outside the forest represent an integral basis of $H^1(\mathcal D_P;\Z)$.
Take products of integer powers of the corresponding meridians in a fixed order.
In this basis the coordinates of $\Lambda_\sigma$ are $18$ times the exponents, so distinct exponent vectors give distinct double cosets.
If $P$ is large and connected, then $d_{\mathrm{lg}}=d$ and $b_0(\mathcal D_P)\geq1$, which gives \eqref{eq:connected-braid-rank}.
\end{proof}

\begin{corollary}[Braiding between components]
\label{cor:mixed-braiding}
Let $P_1$ and $P_2$ be two large connected components of $P$ of degrees $9d_1$ and $9d_2$, respectively.
Their quotients $P_1/G_2$ and $P_2/G_2$ have sizes $d_1/2$ and $d_2/2$.
Set
\begin{equation*}
t_{12}=|((P_1/G_2)\times(P_2/G_2))/\langle A_4,A_6\rangle|
\end{equation*}
Every labeled multisection homotopy class on $P$ belongs to a family of distinct such classes parametrized by
\begin{equation}\label{eq:mixed-braid-rank}
\Z^{\,d_1d_2/24+t_{12}}
\end{equation}
All members have the same virtual-section class and restrict to the same multisection homotopy class on each connected component.
The parameters for different pairs of large connected components vary independently.
\end{corollary}

\begin{proof}
Consider the subgraph of $\mathcal D_P$ consisting of the edges in $(P_1/G_2)\times(P_2/G_2)$ and their endpoints.
The permutation $A_4$ fixes no such edge.
An edge fixed by $A_6$ would require both components to be exceptional, which Theorem~\ref{thm:component-factorization} excludes.
The subgraph has $d_1d_2/4$ edges, $d_1d_2/8$ vertices on one side, $d_1d_2/12$ on the other, and $t_{12}$ connected components.
Its first Betti number is therefore $d_1d_2/24+t_{12}$.

Use the given multisection as the reference lift and take the meridians for edges outside a spanning forest of this subgraph.
By Lemma~\ref{lem:collision-meridians}, each meridian becomes null-homotopic upon restriction to any single component.
The resulting twists preserve the splitting class on each component, while $\Lambda_\sigma$ distinguishes the classes on $P$.
The edge sets for different pairs of components are disjoint and invariant under both permutations, so their subgraphs are disjoint unions of connected components of $\mathcal D_P$.
Their cohomology groups therefore form a direct sum, so the twists can be chosen independently.
\end{proof}

\subsection{Flexibility in every admissible degree above 36}
\label{sec:uniform-flexibility-proof}
Fix a realizable cover $P$ of degree $n=9d>36$.
Since $d\geq8$, Theorem~\ref{thm:universal-rank} gives positive free rank for the torsor of realizable virtual-section classes.
It follows that
\begin{equation}\label{eq:infinitely-many-realizable-virtual}
|\overline\Phi_P(\mathcal M_P)|=\infty
\end{equation}
If $P$ is connected, every virtual-section class on it is realizable by Proposition~\ref{prop:connected-cover-criterion}.

By Theorem~\ref{thm:component-factorization}, $P$ has at least one large component.
Thus $d_{\mathrm{lg}}\geq8$ and $b_0(\mathcal D_P)\geq1$, so \eqref{eq:collision-graph-rank} gives $b_1(\mathcal D_P)>0$.
Theorem~\ref{thm:collision-graph} now gives
\begin{equation}\label{eq:every-lift-fiber-infinite}
|\operatorname{Lift}_P(\sigma)|=\infty
\qquad(\sigma\in\overline\Phi_P(\mathcal M_P))
\end{equation}
Both sets remain infinite after taking the quotients by the finite relabeling groups in Theorem~\ref{thm:classification-of-multisections}.
This proves Theorem~\ref{thm:uniform-flexibility}.

Since $J_2(m)$ tends to infinity, only finitely many unions of classical torsion strata have any given degree.
Hence every admissible degree above $36$ admits infinitely many multisection classes with no classical representative.
Together with Theorem~\ref{thm:low-rigidity}, this proves Theorem~\ref{thm:rigidity-intro}.

\section{Enumeration and growth of realizable cover types}
\label{sec:enumeration}

For $d\geq1$, let $N_d$ count the realizable cover types of degree $9d$ and let $M_d$ count those that are connected.
Set $M_0=N_0=1$ by convention.
The flex and sextatic covers give $M_1=M_3=1$.
By Proposition~\ref{prop:connected-cover-criterion}, the only other values of $d$ for which $M_d>0$ are $12k$ and $12k+8$.

We first weight each cover type by the reciprocal of the order of its deck group.
The resulting sums for connected covers reduce to counts of transitive $\operatorname{PSL}_2(\Z)$-actions, lifts of point stabilizers to $\SLtwoZ$, and cocycles with values in $T[3]$.
We then compute the contribution of nontrivial deck groups to the unweighted counts and use Theorem~\ref{thm:component-factorization} to count disconnected covers.

\subsection{Exact automorphism-weighted masses}
\label{sec:cover-masses}

The mass of connected realizable covers of degree $9d$ is

\[
\mu_d=\sum_{\substack{[P]\text{ connected, realizable}\\ |P|=9d}}
\frac1{|\Aut_G(P)|}
\]

Let $\nu_d$ be the corresponding mass of all realizable covers of degree $9d$, with $\nu_0=1$.
Define the formal power series

\[
A(z)=\sum_{k\geq0}
\frac{(6k)!}{2^{3k}(3k)!\,3^{2k}(2k)!}\,z^k,
\qquad
B(z)=A(z)+6zA'(z)
\]

\begin{theorem}[Exact cover masses]
\label{thm:cover-masses}
The masses of ordinary and exceptional connected covers satisfy
\begin{equation}\label{eq:connected-cover-masses}
\sum_{k\geq1}\mu_{12k}z^k=\log A(18z),
\qquad
\sum_{k\geq0}\mu_{12k+8}z^k
=6\frac{B(18z)}{A(18z)}
\end{equation}
In particular, we have

\[
\mu_8=6,\qquad
\mu_{12k+8}=36k\,\mu_{12k}\quad(k\geq1)
\]

The mass of all realizable covers satisfies
\begin{equation}\label{eq:all-cover-masses}
\sum_{d\geq0}\nu_dx^d
=(1+x)(1+x^3)
\bigl(A(18x^{12})+6x^8B(18x^{12})\bigr)
\end{equation}
\end{theorem}

\begin{proof}
Let $P=P(\Gamma,c)$ be a connected realizable cover of normalized degree $d>4$ and set $Q=P/T[3]$.
By Proposition~\ref{prop:connected-cover-criterion}, the group $C_2*C_3$ acts transitively on $Q/\langle-I\rangle$.
The permutations $\alpha$ and $\beta$ induced by $A_4$ and $A_6$ have cycle types $(2^{3k},3^{2k})$ in the ordinary case and $(2^{3k+2},1\,3^{2k+1})$ in the exceptional case.
For each family, count all labeled pairs of the indicated cycle types, including intransitive pairs, and divide by the factorial of the number of labels.
The resulting masses are

\[
\begin{aligned}
a_k&=\frac{(6k)!}{2^{3k}(3k)!\,3^{2k}(2k)!}=[z^k]A(z)\\
b_k&=\frac{(6k+4)!}{2^{3k+2}(3k+2)!\,3^{2k+1}(2k+1)!}
=(6k+1)a_k=[z^k]B(z)
\end{aligned}
\]

Let $t_k^{(0)}$ and $t_k^{(1)}$ denote the masses of the transitive pairs in the two families, respectively.
In the first family, each orbit has size divisible by both $2$ and $3$.
Grouping pairs by the number $m_j$ of orbits of each size $6j$ gives

\[
\begin{aligned}
a_k&=\sum_{\substack{m_1,m_2,\ldots\geq0\\\sum_{j\geq1}jm_j=k}}
\prod_{j\geq1}\frac{(t_j^{(0)})^{m_j}}{m_j!}\\
A(z)&=\prod_{j\geq1}\left(\sum_{m\geq0}
\frac{(t_j^{(0)}z^j)^m}{m!}\right)
=\exp\left(\sum_{j\geq1}t_j^{(0)}z^j\right)
\end{aligned}
\]

Each block of size $6j$ admits $(6j)!\,t_j^{(0)}$ transitive pairs, so the factor $(6j)!$ cancels the corresponding denominator in the number of partitions of the labels.
The factor $m_j!$ in the denominator accounts for permutations of orbits of the same size.

In the second family, the orbit containing the unique fixed point of $\beta$ has size $6j+4$ for some $0\leq j\leq k$.
The action on its complement belongs to the first family.
Choosing the labels of this orbit and canceling factorials gives

\[
b_k=\sum_{j=0}^k t_j^{(1)}a_{k-j},
\qquad
\frac{B(z)}{A(z)}=\sum_{j\geq0}t_j^{(1)}z^j
\]

By Proposition~\ref{prop:connected-cover-criterion}, a point stabilizer $\overline\Gamma\leq C_2*C_3$ is isomorphic to $F_{k+1}$ in the ordinary case and to $F_{k+1}*C_3$ in the exceptional case.
In either case the central extension of $\overline\Gamma$ in $\SLtwoZ$ splits.
We may lift the free generators arbitrarily and the $C_3$ factor, when present, to a conjugate of the order-3 subgroup of $C_6$.
Once we choose a splitting, the complements $\Gamma$ to $\langle-I\rangle$ correspond to the $2^{k+1}$ elements of $\operatorname{Hom}(\overline\Gamma,C_2)$.
For each complement, a cocycle $c$ may take any of the $9$ values in $T[3]$ on each free generator.
In the exceptional case, all $9$ values on an order-3 generator $h$ satisfy the norm relation, but only $6$ give a nonzero class modulo $(I-h)T[3]$.
Thus $9^{k+1}$ cocycles give realizable covers in the ordinary case and $6\cdot9^{k+1}$ in the exceptional case.

For any finite-index subgroup $L\leq J$, we have

\[
\frac1{|\Aut_J(J/L)|}=\frac{[J:N_J(L)]}{[J:L]}
\]

Thus the mass of a transitive action is the number of conjugates of its point stabilizer divided by the index of that stabilizer.
Each pair $(\Gamma,c)$ determines a distinct graph subgroup of index $[G:H(\Gamma,c)]=18[C_2*C_3:\overline\Gamma]$.
Multiplying the transitive masses by the number of choices of $(\Gamma,c)$ over each $\overline\Gamma$ and dividing by $18$ gives

\[
\begin{aligned}
\mu_{12k}&=\frac{2^{k+1}9^{k+1}}{18}\,t_k^{(0)}
=18^k t_k^{(0)}\\
\mu_{12k+8}&=\frac{2^{k+1}6\cdot9^{k+1}}{18}\,t_k^{(1)}
=6\cdot18^k t_k^{(1)}
\end{aligned}
\]

Substituting the series for $t_k^{(0)}$ and $t_k^{(1)}$ proves \eqref{eq:connected-cover-masses}.
The identity $B=A+6zA'$ gives the relation between $\mu_{12k}$ and $\mu_{12k+8}$.

The flex and sextatic covers have trivial deck groups.
Indeed, the induced actions on $Q$ are the action on a singleton and the natural $S_3$-action on three points, both with trivial centralizer.
Their respective point stabilizers $\SLtwoZ$ and $\Gamma_1(2)$ contain $-I$, so neither fixes a nonzero translation in $T[3]$.
The disjoint union of $m$ copies of a connected cover $P$ has $m!\,|\Aut_G(P)|^m$ automorphisms.
Theorem~\ref{thm:component-factorization} therefore gives

\[
\sum_{d\geq0}\nu_dx^d
=(1+x)(1+x^3)
\exp\left(\sum_{k\geq1}\mu_{12k}x^{12k}\right)
\left(1+\sum_{k\geq0}\mu_{12k+8}x^{12k+8}\right)
\]

Substituting \eqref{eq:connected-cover-masses} yields \eqref{eq:all-cover-masses}.
\end{proof}

The coefficient $6k[z^k]\log A(z)$ counts free subgroups of index $6k$ in $C_2*C_3$.
This agrees with the enumeration of Ciobanu and Kolpakov for $p=2$ and $q=3$ \cite[Section~4 and Example~5.2]{CiobanuKolpakov}.

The first four masses of ordinary connected covers are

\[
\mu_{12}=15,\quad \mu_{24}=1620,\quad \mu_{36}=358020,\quad \mu_{48}=118622880
\]

For $k\geq2$, the masses satisfy the recurrence

\[
\mu_{12k}=108(k-1)\mu_{12(k-1)}
+\frac{108}{k}\sum_{j=1}^{k-2}j(k-1-j)\mu_{12j} \mu_{12(k-1-j)}
\qquad(k\geq2)
\]

The formula for the coefficients of $A$ gives the differential identity

\[
z\frac{\mathrm{d}}{\mathrm{d}z}A(18z)
=108z\left(z\frac{\mathrm{d}}{\mathrm{d}z}+\frac16\right)
\left(z\frac{\mathrm{d}}{\mathrm{d}z}+\frac56\right)A(18z)
\]

Substituting $A(18z)=\exp(\sum_{j\geq1}\mu_{12j}z^j)$ and dividing by $A(18z)$ gives

\[
\sum_{k\geq1}k\mu_{12k}z^k
=108z\left(\frac5{36}
+\sum_{j\geq1}j(j+1)\mu_{12j}z^j
+\left(\sum_{j\geq1}j\mu_{12j}z^j\right)^2\right)
\]

The coefficient of $z$ gives $\mu_{12}=15$.
For $k\geq2$, comparing coefficients of $z^k$ and dividing by $k$ gives the recurrence.

\subsection{From masses to unweighted counts}
\label{sec:unweighted}

Let $M_{d,r}$ count the connected realizable cover types of degree $9d$ whose deck group has order $r$.
Then
\begin{equation}\label{eq:deck-order-counts}
\mu_d=\sum_r\frac{M_{d,r}}r,
\qquad M_d=\sum_r M_{d,r}
\end{equation}
A cover with a nontrivial deck group contributes less than $1$ to $\mu_d$, so the mass alone need not determine $M_d$.
To count each cover type once, we fix the modular subgroup $\Gamma$ up to conjugacy and apply Burnside's lemma to the action of its normalizer on the realizable classes in $H^1(\Gamma;T[3])$.

For an index-$d$ subgroup $\Gamma\leq\SLtwoZ$, define
\begin{equation}\label{eq:counting-normalizer-data}
R_\Gamma=N_{\SLtwoZ}(\Gamma)/\Gamma,
\qquad \mathcal H_\Gamma=H^1(\Gamma;T[3])
\end{equation}
Let $\mathcal H_\Gamma^{\mathrm{real}}\subseteq\mathcal H_\Gamma$ consist of the classes that give realizable connected covers.
For $d>4$, Proposition~\ref{prop:connected-cover-criterion} gives $\mathcal H_\Gamma^{\mathrm{real}}=\mathcal H_\Gamma$ in the ordinary case.
In the exceptional case a class is realizable precisely when its restriction to the unique order-3 free factor is nonzero.
For all other subgroups of index $d>4$, the subset is empty.
Write $M(\Gamma)$ and $\mu(\Gamma)$ for the number and mass of connected realizable cover types whose modular subgroup is conjugate to $\Gamma$.

\begin{theorem}[Cover counts by normalizer orbits]
\label{thm:normalizer-burnside}
For $\xi=[c]\in\mathcal H_\Gamma^{\mathrm{real}}$, the cover $\mathcal{Y}(\Gamma,c)\to\mathcal{X}$ determines an exact sequence
\begin{equation}\label{eq:deck-normalizer-sequence}
1\longrightarrow T[3]^\Gamma
\longrightarrow N_G(H(\Gamma,c))/H(\Gamma,c)
\longrightarrow\Stab_{R_\Gamma}(\xi)
\longrightarrow1
\end{equation}
The middle group has the same order as the deck group of $P(\Gamma,c)$.
The count and mass are given by
\begin{equation}\label{eq:gamma-count-and-mass}
M(\Gamma)=\frac1{|R_\Gamma|}\sum_{r\in R_\Gamma}|(\mathcal H_\Gamma^{\mathrm{real}})^r|,
\qquad
\mu(\Gamma)=\frac{|\mathcal H_\Gamma^{\mathrm{real}}|}{|T[3]^\Gamma|\,|R_\Gamma|}
\end{equation}
Separating the contribution of the identity gives
\begin{equation}\label{eq:mass-symmetry-correction}
M(\Gamma)=|T[3]^\Gamma|\mu(\Gamma)
+\frac1{|R_\Gamma|}\sum_{1\ne r\in R_\Gamma}|(\mathcal H_\Gamma^{\mathrm{real}})^r|
\end{equation}
Summing \eqref{eq:gamma-count-and-mass} over conjugacy classes of index-$d$ subgroups of $\SLtwoZ$ gives $M_d$ and $\mu_d$.
\end{theorem}

\begin{proof}
By the classification of graph subgroups, the cover types counted by $M(\Gamma)$ correspond to the orbits of $R_\Gamma$ on $\mathcal H_\Gamma^{\mathrm{real}}$.
The projection $G\to\SLtwoZ$ maps $N_G(H(\Gamma,c))$ into $N_{\SLtwoZ}(\Gamma)$.
An element of $N_{\SLtwoZ}(\Gamma)$ lifts to $N_G(H(\Gamma,c))$ precisely when it carries $c$ to a cocycle differing from $c$ by a coboundary.
The induced map on the quotients therefore has image $\Stab_{R_\Gamma}(\xi)$.
Multiplying a representative of a kernel element by a suitable element of $H(\Gamma,c)$ gives a translation.
A translation normalizes $H(\Gamma,c)$ precisely when it lies in $T[3]^\Gamma$.
This proves \eqref{eq:deck-normalizer-sequence}.
The deck group of the left coset action is the opposite group of the normalizer quotient.

Burnside's lemma gives the first formula in \eqref{eq:gamma-count-and-mass}.
By \eqref{eq:deck-normalizer-sequence}, the cover corresponding to the orbit of $\xi$ has mass $1/(|T[3]^\Gamma|\,|\Stab_{R_\Gamma}(\xi)|)$.
Summing over orbits and applying the orbit--stabilizer theorem gives the second formula

\[
\begin{aligned}
\mu(\Gamma)
&=\frac1{|T[3]^\Gamma|}
\sum_{[\xi]\in\mathcal H_\Gamma^{\mathrm{real}}/R_\Gamma}
\frac1{|\Stab_{R_\Gamma}(\xi)|}\\
&=\frac1{|T[3]^\Gamma|\,|R_\Gamma|}
\sum_{[\xi]\in\mathcal H_\Gamma^{\mathrm{real}}/R_\Gamma}
|R_\Gamma\xi|
=\frac{|\mathcal H_\Gamma^{\mathrm{real}}|}
{|T[3]^\Gamma|\,|R_\Gamma|}
\end{aligned}
\]

The identity term in Burnside's sum is $|T[3]^\Gamma|\mu(\Gamma)$, which proves \eqref{eq:mass-symmetry-correction}.
\end{proof}

For ordinary covers, every class is realizable, so each fixed set in Burnside's sum is a vector space over $\F_3$.

\begin{corollary}[Ordinary counts by finite-field linear algebra]
\label{cor:ordinary-burnside}
For $d=12k$ with $k\geq1$, let $[\Gamma]$ range over the conjugacy classes of index-$12k$ subgroups of $\SLtwoZ$ that do not contain $-I$ and have no order-3 free factor.
Then
\begin{equation}\label{eq:ordinary-unweighted-count}
M_{12k}=\sum_{[\Gamma]}\frac1{|R_\Gamma|}
\sum_{r\in R_\Gamma}
3^{\dim_{\F_3}\ker(r_*-I\mid \mathcal H_\Gamma)}
\end{equation}
If $v_\Gamma=\dim_{\F_3}T[3]^\Gamma$, then
\begin{equation}\label{eq:ordinary-cover-cohomology-dimension}
\dim_{\F_3}\mathcal H_\Gamma=2k+v_\Gamma
\end{equation}
\end{corollary}

\begin{proof}
Since $\Gamma\cong F_{k+1}$, we can specify a cocycle freely on the $k+1$ generators.
The $9^{k+1}$ cocycles form a space of dimension $2(k+1)$ over $\F_3$, and the subspace of coboundaries has dimension $2-v_\Gamma$.
Subtracting these dimensions gives \eqref{eq:ordinary-cover-cohomology-dimension}.
By Proposition~\ref{prop:connected-cover-criterion}, every class is realizable, so the fixed set of $r$ in Theorem~\ref{thm:normalizer-burnside} is $\ker(r_*-I\mid\mathcal H_\Gamma)$.
This gives \eqref{eq:ordinary-unweighted-count}.
\end{proof}

Theorem~\ref{thm:normalizer-burnside} gives a finite procedure for computing $M_d$.
We have $M_1=M_3=1$ and $M_d=0$ whenever no connected multisection of degree $9d$ exists.
It remains to consider $d=12k$ or $d=12k+8$ with $d>4$.

For each such $d$, enumerate transitive pairs $(\alpha,\beta)$ on $d/2$ labels up to simultaneous conjugacy.
Require $\alpha$ to be a fixed-point-free involution and $\beta$ to satisfy $\beta^3=1$ with at most one fixed point.
These pairs describe the actions of $\operatorname{PSL}_2(\Z)$ on $Q/\langle-I\rangle$ allowed by Proposition~\ref{prop:connected-cover-criterion}.
Each point stabilizer is a free group or the free product of a free group with $C_3$.
As in the proof of Theorem~\ref{thm:cover-masses}, the inverse image of each stabilizer in $\SLtwoZ$ contains finitely many complements to $\langle-I\rangle$.
Enumerate the complements, keeping one representative $\Gamma$ of each $\SLtwoZ$-conjugacy class.

For each $\Gamma$, compute the cocycles and coboundaries from a finite presentation by linear algebra over $\F_3$.
The centralizer of the permutation action on $\SLtwoZ/\Gamma$ determines $R_\Gamma$.
For each $r\in R_\Gamma$, compute its fixed subspace in $\mathcal H_\Gamma$.
In the exceptional case, exclude the classes in this subspace that restrict trivially to the order-3 free factor, as required by Proposition~\ref{prop:connected-cover-criterion}.
The resulting counts give the Burnside sum in Theorem~\ref{thm:normalizer-burnside}.

Alternatively, enumerate transitive $\SLtwoZ$-actions on the $d$ elements of $Q$ directly, using pairs of permutations $(a,b)$ satisfying $a^4=b^6=1$ and $a^2=b^3$.
Apply the same criterion and cohomology calculation to their point stabilizers.

\subsection{The exceptional symmetry correction}
\label{sec:exceptional-counts}

For an exceptional cover, the unique fixed point of $\beta$ on $Q/\langle-I\rangle$ determines the normalizer quotient $R_\Gamma$.
Only covers with nonzero invariant translations contribute to the difference between the count and the mass.

\begin{lemma}[Exceptional deck groups]\label{lem:exceptional-decks}
The deck group of a connected realizable cover of normalized degree $d=12k+8$ satisfies
\begin{equation}\label{eq:exceptional-deck-group}
\Aut_G P(\Gamma,c)\cong T[3]^\Gamma\in\{1,C_3\}
\end{equation}
If $k$ is odd, the deck group is trivial.
\end{lemma}

\begin{proof}
The permutation $\beta$ has a unique fixed point on $Q/\langle-I\rangle$.
Every $\operatorname{PSL}_2(\Z)$-equivariant automorphism fixes this point and hence, by transitivity, is the identity.
Thus a point stabilizer $\overline\Gamma$ is self-normalizing in $\operatorname{PSL}_2(\Z)$.
Its inverse image in $\SLtwoZ$ contains $\Gamma$ as a normal subgroup of index $2$, so
\begin{equation*}
R_\Gamma=\langle-I\rangle\cong C_2
\end{equation*}
The nonidentity element sends each $\xi\in\mathcal H_\Gamma$ to $-\xi$.
Every realizable class restricts nontrivially to the unique order-3 free factor, so none is fixed by negation.
By \eqref{eq:deck-normalizer-sequence}, the deck group is isomorphic to $T[3]^\Gamma$.

For an order-3 matrix $h\in\SLtwoZ$, the Smith normal form of $h-I$ is $\operatorname{diag}(1,3)$.
Thus $h$ fixes a 1-dimensional subspace modulo $3$, so $T[3]^\Gamma$ is either trivial or isomorphic to $C_3$.
In the latter case $\Gamma$ fixes a nonzero vector modulo $3$ and hence lies in a conjugate of $\Gamma_1(3)$, which has index $8$ in $\SLtwoZ$.
It follows that $8\mid 12k+8$, so $k$ is even.
\end{proof}

Each cover type with deck group $C_3$ contributes $1/3$ to the mass and $1$ to the count.
To compute the correction of $2/3$ per such cover type, we count the possible modular subgroups inside $\Gamma_1(3)$ using the series
\begin{equation}\label{eq:exceptional-correction-series}
F(t)=\sum_{\ell\geq0}f_\ell t^\ell,
\qquad f_\ell=\frac{(3\ell)!}{3^\ell\ell!},
\qquad
\mathsf E(t)=\frac{F(t)+3tF'(t)}{F(t)}=\sum_{\ell\geq0}e_\ell t^\ell
\end{equation}

As in the calculation of $B/A$, division by $F$ isolates the orbit containing the unique fixed point of the order-3 generator.

\begin{theorem}[Exact exceptional unweighted counts]
\label{thm:exceptional-unweighted}
Let $s_k$ count the connected realizable cover types of normalized degree $12k+8$ whose deck group has order $3$.
Then
\begin{equation}\label{eq:exceptional-symmetric-count}
s_{2\ell}=9^{2\ell+1}e_\ell,
\qquad s_{2\ell+1}=0
\end{equation}
Consequently,
\begin{equation}\label{eq:exceptional-unweighted-correction}
M_{12k+8}=\mu_{12k+8}+
\begin{cases}
6\cdot81^{k/2}e_{k/2},&k\text{ even}\\
0,&k\text{ odd}
\end{cases}
\end{equation}
Equivalently, the generating function for the exceptional counts is
\begin{equation}\label{eq:exceptional-unweighted-series}
\sum_{k\geq0}M_{12k+8}z^k
=6\frac{B(18z)}{A(18z)}+6\mathsf E(81z^2)
\end{equation}
The coefficients of $\mathsf E$ satisfy the recurrence
\begin{equation}\label{eq:q-recurrence}
e_0=1,\qquad
e_\ell=(3\ell+1)f_\ell-
\sum_{j=1}^\ell f_je_{\ell-j}
\end{equation}
\end{theorem}

\begin{proof}
By Lemma~\ref{lem:exceptional-decks}, the only weights are $1$ and $1/3$, so \eqref{eq:deck-order-counts} gives
\begin{equation}\label{eq:exceptional-mass-to-count}
M_{12k+8}=\mu_{12k+8}+\frac23s_k
\end{equation}
The lemma also gives $s_k=0$ for odd $k$.
Suppose $k=2\ell$.
Then $T[3]^\Gamma$ is nontrivial precisely when a conjugate of $\Gamma$ lies in $\Gamma_1(3)$.
After replacing $\Gamma$ by this conjugate, we have
\begin{equation*}
\Gamma_1(3)\cong\Z*C_3,
\qquad [\Gamma_1(3):\Gamma]=3\ell+1
\end{equation*}
Indeed, projection identifies $\Gamma_1(3)$ with a point stabilizer for the action of $\operatorname{PSL}_2(\Z)$ on $\mathbb P^1(\F_3)$.
The images of $A_4$ and $A_6$ on these four points have cycle types $2^2$ and $1\,3$, respectively.
The Kurosh decomposition therefore has a single finite factor $C_3$, and $\chi(\Gamma_1(3))=-2/3$ gives free rank $1$.
The index is $(12k+8)/8=3\ell+1$.

An index-$(3\ell+1)$ subgroup of $\Gamma_1(3)$ has exactly one order-3 free factor if and only if its coset action is given by a transitive pair $(u,v)$ with $u$ arbitrary and $v$ of cycle type $1\,3^\ell$.
Any permutation commuting with both generators fixes the unique fixed point of $v$ and hence, by transitivity, is the identity.
The mass of these transitive actions therefore equals their unweighted count.

Allowing intransitive actions on $3\ell$ labels gives $(3\ell)!$ choices for $u$ and $(3\ell)!/(3^\ell\ell!)$ choices for $v$ of cycle type $3^\ell$.
Dividing the product by $(3\ell)!$ gives $f_\ell$.
On $3\ell+1$ labels the same calculation with $v$ of cycle type $1\,3^\ell$ gives $(3\ell+1)f_\ell$.

The orbit containing the unique fixed point of $v$ has size $3j+1$ for some $0\leq j\leq\ell$.
The mass of all actions on the remaining $3(\ell-j)$ labels with $v$ fixed-point-free is $f_{\ell-j}$.
As in the proof of Theorem~\ref{thm:cover-masses}, choosing the labels for the distinguished orbit contributes a binomial coefficient.
Dividing by $(3\ell+1)!$ leaves the two factorial denominators for the orbit and its complement.
The masses $e_j$ of transitive actions on the distinguished orbit therefore satisfy

\[
(3\ell+1)f_\ell=\sum_{j=0}^{\ell}e_jf_{\ell-j},
\qquad
F(t)+3tF'(t)=\mathsf E(t)F(t)
\]

Since $f_0=1$, the convolution determines the masses recursively and identifies them with the coefficients in \eqref{eq:exceptional-correction-series}.
Each transitive pair has trivial centralizer, so $e_\ell$ counts the required subgroups up to conjugacy in $\Gamma_1(3)$.

These conjugacy classes remain distinct in $\SLtwoZ$.
Indeed, the image of each such subgroup modulo $3$ lies in the upper triangular unipotent subgroup of $\operatorname{SL}_2(\F_3)$.
The order-3 free factor has nontrivial image and hence maps onto this unipotent subgroup of order $3$.
Any element conjugating two such subgroups must therefore lie in the inverse image of the normalizer of this unipotent subgroup, namely
\begin{equation*}
\Gamma_0(3)=\Gamma_1(3)\times\langle-I\rangle
\end{equation*}
Since $-I$ is central, conjugation by an element of $\Gamma_0(3)$ has the same effect as conjugation by an element of $\Gamma_1(3)$.

For each of these subgroups, $|T[3]^\Gamma|=3$ and $\Gamma\cong F_{k+1}*C_3$.
A cocycle may take arbitrary values on the $k+1$ free generators and on a generator $h$ of the order-3 free factor, since $I+h+h^2=0$ on $T[3]$.
The coboundaries form a 1-dimensional subspace, so
\begin{equation*}
\dim_{\F_3}\mathcal H_\Gamma=2k+3
\end{equation*}
Restriction to the order-3 free factor is surjective onto a 1-dimensional space.
Thus $2\cdot3^{2k+2}$ classes have nonzero restriction and are realizable.
Negation pairs them without fixed points, giving $3^{2k+2}=9^{k+1}$ cover types, all with deck group $C_3$.
Multiplying by $e_\ell$ proves \eqref{eq:exceptional-symmetric-count}.
Substitution in \eqref{eq:exceptional-mass-to-count} gives \eqref{eq:exceptional-unweighted-correction} and \eqref{eq:exceptional-unweighted-series}.
Comparing coefficients in $F\mathsf E=F+3tF'$ gives \eqref{eq:q-recurrence}.
\end{proof}

\subsection{Examples of the counting formulas}
We use $d$ for the normalized degree and $n=9d$ for the degree of the cover.

\begin{example}[Ordinary connected covers]\label{ex:ordinary-counts}
\label{ex:degree108}\label{ex:degree216}
For $d=12$ and $d=24$, the counts and masses are
\begin{equation*}
M_{12}=23,\qquad \mu_{12}=15,\qquad
M_{24}=1858,\qquad \mu_{24}=1620
\end{equation*}

\emph{Degree $108$.}
The following table groups the $23$ cover types by the order of their deck groups.
\begin{equation}\label{eq:degree108-deck-distribution}
\begin{array}{c|rrrrr}
\text{deck-group order}&1&2&3&4&12\\\hline
\text{number of cover types}&12&1&4&4&2
\end{array}
\end{equation}

Identify $Q/\langle-I\rangle$ with $\{1,\ldots,6\}$ and fix $\beta=(1\,2\,3)(4\,5\,6)$.
The centralizer of $\beta$ has three orbits on the perfect matchings, represented by
\begin{equation*}
\alpha_1=(1\,2)(3\,4)(5\,6),\qquad
\alpha_2=(1\,4)(2\,5)(3\,6),\qquad
\alpha_3=(1\,4)(2\,6)(3\,5)
\end{equation*}
The simultaneous centralizers of $(\alpha_i,\beta)$ have orders $2$, $6$, and $6$, respectively, so the three orbits of matchings have sizes $9$, $3$, and $3$.
In each case the stabilizer $\overline\Gamma$ of a point of $Q/\langle-I\rangle$ is free of rank $2$.
Its inverse image in $\SLtwoZ$ therefore has four complements to $\langle-I\rangle$.
To describe the lifts to $Q$, identify $Q$ with $\{1,\ldots,6\}\times\F_2$ and write the permutations induced by $A_4$ and $A_6$ as
\begin{equation*}
a(i,s)=(\alpha(i),s+\varepsilon_i),\qquad
b(i,s)=(\beta(i),s+\delta_i)
\end{equation*}
The relations $A_4^2=A_6^3=-I$ give
\begin{equation*}
\varepsilon_i+\varepsilon_{\alpha(i)}=1,\qquad
\delta_i+\delta_{\beta(i)}+\delta_{\beta^2(i)}=1
\end{equation*}
Changing the origin in each fiber by $t_i\in\F_2$ adds $t_i+t_{\alpha(i)}$ to $\varepsilon_i$ and $t_i+t_{\beta(i)}$ to $\delta_i$.
Modulo these changes, the three simultaneous centralizers act on the four complements with orbit sizes $(1,1,2)$, $(1,3)$, and $(1,3)$, respectively.
For each complement $\Gamma$, the order of $R_\Gamma$ is twice the order of the stabilizer of $\Gamma$ in the corresponding centralizer.
Thus there is one conjugacy class of subgroups $\Gamma\leq\SLtwoZ$ with $|R_\Gamma|=2$, four with $|R_\Gamma|=4$, and two with $|R_\Gamma|=12$.

For all seven classes, $T[3]^\Gamma=0$.
Indeed, if $\Gamma$ fixed a nonzero vector modulo $3$, it would lie in a conjugate of $\Gamma_1(3)$, whose index $8$ does not divide $12$.
Corollary~\ref{cor:ordinary-burnside} gives $\dim_{\F_3}\mathcal H_\Gamma=2$.
The central involution acts on this space by $-I$.
When $|R_\Gamma|=4$, the normalizer of $\Gamma$ has index $3$ in $\SLtwoZ$.
Since the normalizer contains $-I$, the action of $A_4$ on the three cosets has order dividing $2$ and hence fixes a coset.
Thus the normalizer contains a conjugate of $A_4$.
The image of this conjugate in $R_\Gamma$ squares to the central involution and therefore generates $R_\Gamma$.
It follows that no nonidentity element of $R_\Gamma$ fixes a nonzero vector in $\mathcal H_\Gamma$.

When $|R_\Gamma|=12$, the normalizer is $\SLtwoZ$.
The quotient of $R_\Gamma$ by the central involution is $C_6$ for $\alpha_2$ and $S_3$ for $\alpha_3$.
In either case, $R_\Gamma$ has a normal subgroup of order $3$, and the image of $A_4$ squares to the central involution.
If the subgroup of order $3$ acted nontrivially on $\mathcal H_\Gamma$, its fixed space would be a line over $\F_3$ invariant under $R_\Gamma$.
No operator whose square is $-I$ preserves such a line.
Thus the subgroup acts trivially, and the quotient of order $4$ acts freely on the eight nonzero vectors.

The next table groups the elements of $R_\Gamma$ by the dimension of their fixed space in $\mathcal H_\Gamma$.
No element has a 1-dimensional fixed space.
\begin{equation}\label{eq:degree108-burnside-table}
\begin{array}{c|c|rr|c|c}
|R_\Gamma|&\text{multiplicity}&\dim=0&\dim=2&M(\Gamma)&\mu(\Gamma)\\\hline
2&1&1&1&5&9/2\\
4&4&3&1&3&9/4\\
12&2&9&3&3&3/4
\end{array}
\end{equation}
Summing the last two columns with the indicated multiplicities gives
\begin{equation*}
M_{12}=5+4\cdot3+2\cdot3=23,\qquad
\mu_{12}=\frac92+4\frac94+2\frac34=15
\end{equation*}
The zero vector has stabilizer $R_\Gamma$ in each row.
The nonzero vectors form four free orbits in the first row and two free orbits in the second.
In the third row they form two orbits, each with stabilizer of order $3$.
Since $T[3]^\Gamma=0$, the exact sequence~\eqref{eq:deck-normalizer-sequence} gives the distribution in~\eqref{eq:degree108-deck-distribution}.

\emph{Degree $216$.}
Here $d=24$, so $Q/\langle-I\rangle$ has $12$ elements and every modular stabilizer $\Gamma$ is free of rank $3$.
Fix
\begin{equation*}
\beta=(1\,2\,3)(4\,5\,6)(7\,8\,9)(10\,11\,12)
\end{equation*}
Of the $10\,395$ perfect matchings $\alpha$, exactly $9720$ give a transitive pair $(\alpha,\beta)$.
The centralizer of $\beta$ partitions these $9720$ matchings into $11$ orbits.
These orbits correspond to $11$ conjugacy classes of point stabilizers in $\operatorname{PSL}_2(\Z)$.
The inverse image of each stabilizer in $\SLtwoZ$ has eight complements to $\langle-I\rangle$, parametrized by $\operatorname{Hom}(F_3,C_2)$.
Grouping the $60$ conjugacy classes of complements in $\SLtwoZ$ by the order of $R_\Gamma$ gives
\begin{equation*}
\begin{array}{c|rrrrr}
|R_\Gamma|&2&4&6&8&24\\\hline
\text{number of subgroup classes}&28&16&4&10&2
\end{array}
\end{equation*}

For $v_\Gamma=\dim_{\F_3}T[3]^\Gamma$, Corollary~\ref{cor:ordinary-burnside} gives $\dim_{\F_3}\mathcal H_\Gamma=4+v_\Gamma$.
To record the dimensions of the fixed spaces, form the polynomial
\begin{equation*}
\sum_{r\in R_\Gamma}t^{\dim_{\F_3}\Fix_{\mathcal H_\Gamma}(r)}
\end{equation*}
By Burnside's lemma, evaluating this polynomial at $t=3$ and dividing by $|R_\Gamma|$ gives $M(\Gamma)$.
To compute the fixed spaces, apply Shapiro's lemma to identify $\mathcal H_\Gamma$ with $H^1(\SLtwoZ;W)$, where $W=\operatorname{Map}(\SLtwoZ/\Gamma,\F_3^2)$ and $(g f)(q)=g f(g^{-1}q)$.
We use $A_4$ and $A_6$ for the induced operators on $W$ as well.
The cocycles correspond to pairs $(u,v)\in W^2$ satisfying
\begin{equation*}
\begin{gathered}
(I+A_4+A_4^2+A_4^3)u=0,\qquad
(I+A_6+\cdots+A_6^5)v=0\\
(I+A_4)u=(I+A_6+A_6^2)v
\end{gathered}
\end{equation*}
The coboundaries are the pairs $((A_4-I)w,(A_6-I)w)$ with $w\in W$.
The centralizer of the $\SLtwoZ$-action on $Q$ acts on $W$ by permuting coordinates.
For each such permutation, we solve for the cocycles it fixes modulo coboundaries.
Subtracting the dimension of the space of coboundaries gives the dimension of the fixed space in $\mathcal H_\Gamma$.

\Needspace{16\baselineskip}
Row reduction over $\F_3$ gives the table below.
The multiplicities count conjugacy classes of subgroups.
\begin{equation}\label{eq:degree216-burnside-table}
\begin{array}{c|c|r|l|r}
|R_\Gamma|&v_\Gamma&\text{multiplicity}&\substack{\text{fixed-space}\\\text{polynomial}}&M(\Gamma)\\\hline
2&0&27&t^4+1&41\\
2&1&1&t^5+1&122\\
4&0&14&t^4+3&21\\
4&0&2&t^4+2t^2+1&25\\
6&0&2&t^4+2t^2+3&17\\
6&1&2&t^5+2t^2+3&44\\
8&0&5&t^4+7&11\\
8&0&4&t^4+2t^2+5&13\\
8&0&1&t^4+4t^2+3&15\\
24&0&1&t^4+8t^2+15&7\\
24&2&1&t^6+8t^2+15&34
\end{array}
\end{equation}
Summing the contributions gives
\begin{equation}\label{eq:degree216-count}
\begin{split}
M_{24}={}&27\cdot41+122+14\cdot21+2\cdot25+2\cdot17+2\cdot44\\
&\quad+5\cdot11+4\cdot13+15+7+34=1858
\end{split}
\end{equation}
Each conjugacy class of subgroups contributes $81/|R_\Gamma|$ to the mass, independently of $v_\Gamma$.
Thus
\begin{equation*}
\mu_{24}=81\left(\frac{28}{2}+\frac{16}{4}+\frac4{6}
+\frac{10}{8}+\frac2{24}\right)=1620
\end{equation*}
Separating the two contributions to the symmetry correction in~\eqref{eq:mass-symmetry-correction} gives
\begin{equation*}
M_{24}=\underbrace{1620}_{\text{mass}}
+\underbrace{162}_{\text{invariant translations}}
+\underbrace{76}_{\text{nonidentity normalizer terms}}
\end{equation*}
For the $60$ representatives $\Gamma$, the spaces $\mathcal H_\Gamma$ contain $5994$ classes in total.
A direct count of the $G$-equivariant automorphisms of $P(\Gamma,c)$ for every class $[c]$ provides an independent check.
The exact sequence \eqref{eq:deck-normalizer-sequence} gives the stabilizer orders for the action of $R_\Gamma$ on $\mathcal H_\Gamma$.
The orbit--stabilizer theorem then recovers the same count and mass for each $\Gamma$.
\end{example}

\begin{example}[Exceptional connected covers]\label{ex:exceptional-counts}
\label{ex:degree72}
Since $e_0=1$, Theorem~\ref{thm:exceptional-unweighted} gives $s_0=9$ and $M_8=\mu_8+\frac23s_0=6+6=12$.
Thus in degree $72$ there are nine connected cover types with deck group $C_3$ and three with trivial deck group.

The recurrence~\eqref{eq:q-recurrence} gives
\begin{equation*}
e_0=1,\qquad e_1=6,\qquad e_2=228,\qquad e_3=19\,464
\end{equation*}
For $d=32$, there are $9^3\cdot6=4374$ connected cover types with deck group $C_3$, so
\begin{equation*}
M_{32}=116\,640+\frac23\cdot4374=119\,556
\end{equation*}
The table lists the first five exceptional counts.

\begin{table}[htbp]
\centering
\small
\begin{tabular}{rrrrr}
\toprule
$n$&$d$&Mass $\mu_d$&$C_3$-deck types&Count $M_d$\\
\midrule
72&8&6&9&12\\
180&20&540&0&540\\
288&32&116\,640&4374&119\,556\\
396&44&38\,666\,160&0&38\,666\,160\\
504&56&17\,081\,694\,720&13\,463\,172&17\,090\,670\,168\\
\bottomrule
\end{tabular}
\end{table}
\end{example}
\FloatBarrier

\subsection{Disconnected cover counts}
\label{sec:disconnected-counts}

To count all realizable covers, we combine the connected types according to Theorem~\ref{thm:component-factorization}.

\begin{corollary}[Unweighted component product]
\label{cor:unweighted-component-product}
The generating series for all realizable cover types is
\begin{equation*}
\sum_{d\geq0}N_dx^d=(1+x)(1+x^3)
\left(1+\sum_{k\geq0}M_{12k+8}x^{12k+8}\right)
\cdot\prod_{k\geq1}(1-x^{12k})^{-M_{12k}}
\end{equation*}
In particular,
\begin{equation*}
N_{12}=35,\qquad N_{24}=2950,\qquad N_{32}=157\,584
\end{equation*}
Theorem~\ref{thm:enumeration-intro} lists the values of $N_d$ for $1\leq d\leq32$.
\end{corollary}

\begin{proof}
Every finite $G$-set decomposes uniquely into a multiset of transitive $G$-sets.
By Theorem~\ref{thm:component-factorization}, a realizable cover contains at most one flex component, one sextatic component, and one exceptional component.
These choices give the first three factors.
Each ordinary type of normalized degree $12k$ can occur with arbitrary multiplicity and hence contributes a factor $(1-x^{12k})^{-1}$.
The product over all ordinary types begins
\begin{equation*}
\begin{split}
\prod_{k\geq1}(1-x^{12k})^{-M_{12k}}
&=1+M_{12}x^{12}
+\left(M_{24}+\binom{M_{12}+1}{2}\right)x^{24}+O(x^{36})\\
&=1+23x^{12}+2134x^{24}+O(x^{36})
\end{split}
\end{equation*}
The binomial coefficient counts unordered pairs of ordinary degree-$108$ cover types, allowing repetition.
The exceptional factor begins $1+12x^8+540x^{20}+119\,556x^{32}+O(x^{44})$.
Multiplying these two series by $(1+x)(1+x^3)$ gives the counts in Theorem~\ref{thm:enumeration-intro}.
In particular,
\begin{equation*}
\begin{split}
N_{12}&=M_{12}+M_8=23+12=35\\
N_{24}&=M_{24}+\binom{M_{12}+1}{2}+M_{20}+M_{12}M_8\\
&=1858+276+540+276=2950\\
N_{32}&=M_{32}+M_{12}M_{20}
+M_8\left(M_{24}+\binom{M_{12}+1}{2}\right)\\
&=119\,556+12\,420+25\,608=157\,584\qedhere
\end{split}
\end{equation*}
\end{proof}

The automorphism group of $m$ copies of a connected type $P$ is the wreath product $\Aut_G(P)\wr S_m$, of order $m!\,|\Aut_G(P)|^m$.
Weighting each multiplicity by the reciprocal of this order replaces the geometric series for each ordinary type by an exponential series, as in Theorem~\ref{thm:cover-masses}.

\subsection{Asymptotic cover growth}
\label{sec:cover-growth}

We first estimate the connected masses $\mu_d$ and then use bounds on deck group orders to estimate $M_d$.
For exceptional covers, the explicit correction in Theorem~\ref{thm:exceptional-unweighted} gives the leading term of $M_d$.

\begin{theorem}[Factorial cover growth]
\label{thm:factorial-growth}
Let $\Gamma(\,\cdot\,)$ denote Euler's gamma function.
As $k\to\infty$,

\[
\mu_{12k}\sim\frac{108^k}{2\pi}\,\Gamma(k),
\qquad
\mu_{12k+8}\sim\frac{18}{\pi}\,108^k\Gamma(k+1)
\]

As $d\to\infty$ through the residue classes $0$ and $8$ modulo $12$, the number of connected realizable cover types satisfies

\[
\log M_d=\frac d{12}\bigl(\log(9d)-1\bigr)+O(\log d)
\]

Equivalently, along these progressions the number of connected realizable cover types of degree $n=9d$ is $(n/e)^{n/108}$ up to a factor bounded above and below by fixed powers of $n$.
\end{theorem}

\begin{proof}
Write $\widehat a_k=18^ka_k$.
The factorial formula for $a_k$ and the identity $\Gamma(1/6)\Gamma(5/6)=2\pi$ give

\[
\widehat a_k=\frac{108^k\Gamma(k+1/6)\Gamma(k+5/6)}
{2\pi\,\Gamma(k+1)}
\sim\frac{108^k}{2\pi}\Gamma(k)
\]

By~\eqref{eq:connected-cover-masses}, $A(18z)=\exp(\sum_{j\geq1}\mu_{12j}z^j)$, so $0<\mu_{12k}\leq\widehat a_k$ for $k\geq1$.
Differentiate the identity, bound $\mu_{12j}$ by $\widehat a_j$, and pair the terms indexed by $j$ and $k-j$ to obtain

\[
0\leq \widehat a_k-\mu_{12k}
=\sum_{j=1}^{k-1}\frac jk\,\mu_{12j} \widehat a_{k-j}
\leq\frac12\sum_{j=1}^{k-1}\widehat a_j \widehat a_{k-j}
\]

The ratios $\widehat a_j/(108^j(j-1)!)$ are bounded above and below by positive constants for $j\geq1$.
Hence the last sum divided by $\widehat a_k$ is bounded by a constant times

\[
\sum_{j=1}^{k-1}\frac{(j-1)!(k-j-1)!}{(k-1)!}
=\frac1{k-1}\sum_{j=0}^{k-2}\binom{k-2}{j}^{-1}
\leq\frac3{k-1}\qquad(k\geq2)
\]

Indeed, for $n=k-2\geq2$, the two end terms of the sum of reciprocal binomial coefficients contribute $2$ and each of the $n-1$ interior terms is at most $1/n$.
For $n=0$ and $n=1$, the sums are $1$ and $2$, respectively.
Thus $\mu_{12k}/\widehat a_k=1+O(k^{-1})$.
The second mass estimate follows from $\mu_{12k+8}=36k\mu_{12k}$.

An equivariant automorphism of a transitive finite $G$-set is determined by the image of a single label.
Each connected cover of degree $9d$ therefore has at most $9d$ deck transformations, so

\[
\mu_d\leq M_d\leq9d\,\mu_d
\]

Applying Stirling's formula to the two mass estimates yields the stated asymptotic for $\log M_d$.
\end{proof}

Among exceptional covers, only those with deck group $C_3$ contribute to $M_d-\mu_d$.
The recurrence for $e_\ell$ gives an exponentially small relative error.

\begin{corollary}[Exceptional symmetries are asymptotically negligible]
\label{cor:exceptional-unweighted-asymptotic}
As $k\to\infty$,
\begin{equation*}
M_{12k+8}\sim\frac{18}{\pi}\,108^k\Gamma(k+1)
\end{equation*}
For odd $k$, $M_{12k+8}=\mu_{12k+8}$.
For $k=2\ell$, we have
\begin{equation}\label{eq:exceptional-relative-error}
\frac{M_{24\ell+8}}{\mu_{24\ell+8}}
=1+O(\sqrt\ell\,64^{-\ell})
\end{equation}
\end{corollary}

\begin{proof}
The combinatorial interpretation and recurrence in Theorem~\ref{thm:exceptional-unweighted} give $0\leq e_\ell\leq(3\ell+1)f_\ell$.
Combining this bound with~\eqref{eq:exceptional-unweighted-correction} and Theorem~\ref{thm:factorial-growth} gives
\begin{equation*}
0\leq\frac{M_{24\ell+8}-\mu_{24\ell+8}}{\mu_{24\ell+8}}
\leq C(\ell+1)\frac{27^\ell}{108^{2\ell}}
\binom{3\ell}{\ell}
=O(\sqrt\ell\,64^{-\ell})
\end{equation*}
For the last estimate we use Stirling's approximation for the binomial coefficient and simplify the exponential factor

\[
\binom{3\ell}{\ell}
\sim\sqrt{\frac3{4\pi\ell}}\left(\frac{27}{4}\right)^\ell,
\qquad
\frac{27}{108^2}\cdot\frac{27}{4}=\frac1{64}
\]

For odd $k$, Lemma~\ref{lem:exceptional-decks} gives $M_{12k+8}=\mu_{12k+8}$.
\end{proof}

\begin{corollary}[Weighted asymptotic connectedness]
\label{cor:weighted-connectedness}
Weight each realizable cover type $P$ by $1/|\Aut_G(P)|$.
As $k\to\infty$, the weighted proportions of connected covers satisfy

\[
\frac{\mu_{12k}}{\nu_{12k}}\longrightarrow\frac34,
\qquad
\frac{\mu_{12k+8}}{\nu_{12k+8}}\longrightarrow1
\]

\end{corollary}

\begin{proof}
Extracting coefficients in~\eqref{eq:all-cover-masses} gives

\[
\nu_{12k}=\widehat a_k+6(6k-5)\widehat a_{k-1}
=\frac{8k-1}{6k-1}\widehat a_k,
\qquad
\nu_{12k+8}=6(6k+1)\widehat a_k
\]

The limits follow from $\mu_{12k}\sim\widehat a_k$ and $\mu_{12k+8}=36k\mu_{12k}$.
\end{proof}

\begin{corollary}[Classical cover types are sparse]
\label{cor:classical-sparse}
Let $N_d^{\mathrm{cl}}$ count the realizable cover types of degree $9d$ that admit a classical torsion representative.
As $d\to\infty$ through integers for which $9d$ is admissible,

\[
\frac{N_d^{\mathrm{cl}}}{N_d}
\leq\exp\left(-\frac d{12}\bigl(\log(9d)-1\bigr)
+O(d^{1/3})\right)
\]

In particular, the proportion of such cover types tends to zero.
\end{corollary}

\begin{proof}
Each classical torsion multisection of degree $9d$ is indexed by a finite set $I$ of positive integers with $\sum_{m\in I}J_2(m)=d$.
The Euler product gives $J_2(m)\geq6m^2/\pi^2>m^2/2$.
For any $t>0$, the number of such sets is therefore at most

\[
e^{td}\prod_{m\geq1}(1+e^{-tJ_2(m)})
\leq\exp\left(td+\sum_{m\geq1}e^{-tm^2/2}\right)
\leq\exp\bigl(td+O(t^{-1/2})\bigr)
\]

Taking $t=d^{-2/3}$ bounds $N_d^{\mathrm{cl}}$ by $\exp(O(d^{1/3}))$.
For every sufficiently large admissible degree $9d$, choose $h\in\{0,1,3,4\}$ so that $d-h$ is congruent to $0$ or $8$ modulo $12$.
To each connected realizable cover of degree $9(d-h)$, adjoin the flex cover if $h\in\{1,4\}$ and the sextatic cover if $h\in\{3,4\}$.
By Theorem~\ref{thm:component-factorization}, this gives an injection on cover types, so $N_d\geq M_{d-h}$.
Theorem~\ref{thm:factorial-growth} now gives the claimed bound.
\end{proof}

This proves the growth and sparsity assertions of Theorem~\ref{thm:enumeration-intro}.


\clearpage
\begin{thebibliography}{99}

\bibitem{ArtebaniDolgachev}
M.~Artebani and I.~V. Dolgachev, \emph{The Hesse pencil of plane cubic curves}, Enseign. Math. (2) \textbf{55} (2009), 235--273.

\bibitem{Cayley}
A.~Cayley, \emph{On the sextactic points of a plane curve}, Philos. Trans. R. Soc. Lond. \textbf{155} (1865), 545--578.

\bibitem{Farb2023}
\begingroup
\raggedright
B.~Farb, \emph{Rigidity of moduli spaces and algebro-geometric constructions}, \href{https://arxiv.org/abs/2302.06369}{arXiv:2302.06369}, 2023.
\par
\endgroup

\bibitem{BanerjeeChen}
I.~Banerjee and W.~Chen, \emph{Choosing points on cubic plane curves: rigidity and flexibility}, Adv. Math. \textbf{418} (2023), 108959.
The numbered statements discussed here also appear in \href{https://arxiv.org/abs/2101.03824v3}{arXiv:2101.03824v3}.

\bibitem{Gattazzo}
R.~Gattazzo, \emph{Punti di tipo 9 di una cubica ellittica}, Rend. Sem. Mat. Univ. Padova \textbf{61} (1979), 285--301.

\bibitem{Chen2018}
W.~Chen, \emph{Obstructions to choosing distinct points on cubic plane curves}, Adv. Math. \textbf{340} (2018), 211--220.

\bibitem{Yao}
\begingroup
\raggedright
J.~Yao, \emph{Rigidity of multisections to the universal cubic plane curve}, \href{https://arxiv.org/abs/2607.14128v2}{arXiv:2607.14128v2}, 2026.
\par
\endgroup

\bibitem{FadellNeuwirth}
E.~Fadell and L.~Neuwirth, \emph{Configuration spaces}, Math. Scand. \textbf{10} (1962), 111--118.

\bibitem{DolgachevLibgober}
I.~Dolgachev and A.~Libgober, \emph{On the fundamental group of the complement to a discriminant variety}, in \emph{Algebraic Geometry (Chicago, Ill., 1980)}, Lecture Notes in Mathematics, vol.~862, Springer, Berlin--New York, 1981, pp.~1--25.

\bibitem{Brown}
K.~S. Brown, \emph{Cohomology of Groups}, Graduate Texts in Mathematics, vol.~87, Springer-Verlag, New York, 1982.

\bibitem{Whitehead}
G.~W. Whitehead, \emph{Elements of Homotopy Theory}, Graduate Texts in Mathematics, vol.~61, Springer-Verlag, New York, 1978.

\bibitem{CallegaroCohenSalvetti}
F.~Callegaro, F.~R. Cohen, and M.~Salvetti, \emph{The cohomology of the braid group $B_3$ and of $\operatorname{SL}_2(\Z)$ with coefficients in a geometric representation}, Q. J. Math. \textbf{64} (2013), 847--889.

\bibitem{BonifantMilnor}
A.~Bonifant and J.~Milnor, \emph{On real and complex cubic curves}, Enseign. Math. (2) \textbf{63} (2017), 21--61.

\bibitem{FarbMargalit}
B.~Farb and D.~Margalit, \emph{A Primer on Mapping Class Groups}, Princeton Mathematical Series, vol.~49, Princeton University Press, Princeton, NJ, 2012.

\bibitem{Hamstrom}
M.-E.~Hamstrom, \emph{Homotopy in homeomorphism spaces, TOP and PL}, Bull. Amer. Math. Soc. \textbf{80} (1974), 207--230.

\bibitem{MargalitWinarski}
D.~Margalit and R.~R. Winarski, \emph{Braid groups and mapping class groups: the Birman--Hilden theory}, Bull. Lond. Math. Soc. \textbf{53} (2021), 643--659.

\bibitem{CiobanuKolpakov}
\begingroup
\raggedright
L.~Ciobanu and A.~Kolpakov, \emph{Free subgroups of free products and combinatorial hypermaps}, Discrete Math. \textbf{342} (2019), 1415--1433, \href{https://doi.org/10.1016/j.disc.2019.01.014}{doi:10.1016/j.disc.2019.01.014}.
Also available as \href{https://arxiv.org/abs/1708.03842v4}{arXiv:1708.03842v4}.
\par
\endgroup

\end{thebibliography}
\end{document}